\documentclass[11pt]{article}
\usepackage[T1]{fontenc}
\usepackage[utf8]{inputenc}
\usepackage{lmodern,amsmath,amssymb,amsthm,mathtools,mathrsfs}
\usepackage[margin=27mm]{geometry}
\usepackage{microtype,booktabs,longtable,array,enumitem,ragged2e,tocloft}
\usepackage{xcolor}
\usepackage{tikz}
\usetikzlibrary{arrows.meta}
\usepackage[colorlinks=true,linkcolor=blue!45!black,citecolor=blue!45!black,urlcolor=blue!45!black]{hyperref}
\hypersetup{pdftitle={Homogenization in a Partially Perforated Domain with a Curved Stokes-Darcy Interface},
            pdfauthor={Qingqing Mi and Zhongwei Shen}}
\usepackage{fancyhdr}
\usepackage{appendix}

\numberwithin{equation}{section}
\newtheorem{theorem}{Theorem}[section]
\newtheorem{proposition}[theorem]{Proposition}
\newtheorem{lemma}[theorem]{Lemma}
\newtheorem{corollary}[theorem]{Corollary}
\theoremstyle{definition}
\newtheorem{definition}[theorem]{Definition}

\theoremstyle{remark}
\newtheorem{remark}[theorem]{Remark}

\newcommand{\eps}{\varepsilon}
\newcommand{\R}{\mathbb R}
\newcommand{\Z}{\mathbb Z}
\newcommand{\T}{\mathbb T}
\newcommand{\Cyl}{\mathcal C}
\newcommand{\En}{\mathcal E}
\newcommand{\Veps}{\mathcal V_\eps}
\newcommand{\Heps}{\mathcal H}
\newcommand{\Res}{\mathscr R}
\newcommand{\Lift}{\mathscr L}
\newcommand{\Mat}{\mathsf T}
\newcommand{\Fcal}{\mathcal F}
\newcommand{\Ncal}{\mathcal N}
\newcommand{\Sop}{S}

\newcommand{\norm}[1]{\left\|#1\right\|}

\newcommand{\dd}{\,d}
\newcommand{\diver}{\operatorname{div}}
\newcommand{\supp}{\operatorname{supp}}
\newcommand{\dist}{\operatorname{dist}}
\newcommand{\weak}{\rightharpoonup}
\newcommand{\twoweak}{\mathrel{\mathop{\rightharpoonup}\limits^{2}}}
\newcommand{\twostrong}{\mathrel{\mathop{\longrightarrow}\limits^{2}}}
\newcommand{\ind}{\mathbf1}
\title{\textbf{Effective Boundary Conditions \\ for
a Curved Stokes--Darcy Interface}}

\author{Qingqing Mi  \qquad  Zhongwei Shen}

  \date{\ }

\begin{document}

\maketitle

\begin{abstract}

We study a stationary Stokes flow across a smooth interface $\Gamma$ of finite
type separating a porous inclusion $P$ from a free fluid in $D$. 
The body force is $f_p$ in the pores $P_\eps$ and $\eps^\gamma f_f$ in $D$, 
where $\eps$ is the period of the porous medium.
For $\gamma=2$ and smooth porous data, $\eps^{-2}u_\eps$ converges
strongly in $L^2(D)$ to a Stokes velocity $U_0$ and weakly in $L^2(P)$
to the Darcy velocity. The interface law
$U_0=\Mat(n)G$ maps the Darcy driving field $G$ to the free-fluid trace
and preserves the normal flux.
For $\gamma=0$, the leading Stokes traction determines
the Darcy pressure on $\Gamma$. Shear induces a first-order slip and a
tangential surface term  in the limit of
$\eps^{-2}u_\eps$ in $(H^1(P)^d)'$. 
In particular,  the Beavers-Joseph-Saffman law is justified rigorously for a curved interface.

We construct the interface matrices by variational problems on
$\T^d\times\R$, prove their continuity in the normal $n$ and identify
the traces by surface two-scale convergence.
By superposition, the two cases yield the interface law for all
$\gamma\ge0$.
To our knowledge, this work gives the first rigorous derivation of a
Stokes–Darcy interface law for a genuinely curved interface cutting across a fixed periodic
lattice.

\end{abstract}
 

 % \tableofcontents
 % \newpage

\section{Introduction}\label{sec:intro}

In this paper we study the homogenization of the stationary Stokes equations in a partially perforated domain
$\Omega_\eps$, where $\eps$ is the period of perforations.
%  $\Omega_\eps = D \cup \Gamma \cup P_\eps$
% and $P_\eps$ is a periodically perforated subdomain. 
 It is well known that a
periodic porous medium has a Darcy description in its interior, but a boundary separating it from
an unobstructed fluid produces a microscopic transition layer.
Our aim is to determine the effective conditions on the curved interface between the
two regions.
%We study the stationary Stokes equations in a domain consisting of a
%periodically perforated inclusion and a surrounding free fluid. 
Assume that the body force is $f_p$ in the pores and $\eps^\gamma f_f$ in the free
fluid. We will show that 
for $\gamma=2$,  the Darcy flow in the inclusion 
prescribes the interface velocity for the limiting Stokes problem, and 
interface conditions are given by \eqref{L-2}.
If $\gamma=0$,  the leading Stokes flow
determines the boundary pressure for Darcy's law, and its shear
 induces  a first-order slip and a
tangential surface term on the interface.  The interface conditions are given by the Beavers-Joseph-Saffman law \eqref{BJ}
and \eqref{eq:intro-zero-data};
also see \eqref{RC}.
By linearity, these two cases yield the
interface laws for every $\gamma\ge0$.

Throughout the paper, $\Omega$ is a bounded smooth domain in $\R^d$,
$d\ge 2$, and $P\Subset\Omega$ is a smooth domain with boundary
$\Gamma=\partial P$. Let $n$ denote the outward unit normal to $P$.
We assume that $D=\Omega\setminus\overline P$ is
connected and that $\Gamma$ is of finite type in the following sense
\cite{Zhuge18}. 
There is an integer $M\ge2$ such that,
at each $s\in\Gamma$, one can choose orthonormal coordinates centered at $s$
in which the tangent plane is $x_d=0$ and $\Gamma$ is locally the graph
$x_d=\varphi_s(x')$, with
\begin{equation}\label{eq:interface-type}
 \varphi_s(0)=0,\quad \nabla\varphi_s(0)=0,\quad
 \partial_e^j\varphi_s(0)\ne0
 \quad\text{for some }e\in S^{d-2} \text{ and }  2\le j\le M,
\end{equation}
where $\partial_e$ denotes differentiation in the tangent coordinate
direction $e$. Both $e$ and $j$ may depend on $s$. 
Note that smooth uniformly
convex interfaces satisfy \eqref{eq:interface-type} with $M=2$.

\begin{figure}[!htb]
\centering
\begingroup
\definecolor{domainInk}{HTML}{263A49}
\definecolor{domainFree}{HTML}{F3F6F8}
\definecolor{domainPore}{HTML}{D8EEEA}
\definecolor{domainEdge}{HTML}{126963}
\definecolor{domainGrid}{HTML}{A6B6BC}
\definecolor{domainCut}{HTML}{9A5228}
% Lengths in each panel are multiples of epsilon before scaling.
% Origin is the inclusion center and the center of a cell in the z=0 layer.
% A cube centered at (i,j,0) is retained iff its farthest corner is in P.
\newcommand{\drawsectionsolids}{%
  \foreach \i in {-3,...,3} {
    \foreach \j in {-3,...,3} {
      \pgfmathtruncatemacro{\keepcell}
        {((abs(\i)+0.5)^2+(abs(\j)+0.5)^2+0.25)<3.2^2}
      \ifnum\keepcell=1
        \begin{scope}[shift={(\i,\j)}]
          \begin{scope}[shift={(.055,-.035)},rotate=29]
            \fill[domainInk] (0,0) ellipse (.30cm and .15cm);
          \end{scope}
        \end{scope}
      \fi
    }
  }}
\begin{tikzpicture}[
  font=\small, text=domainInk,
  outline/.style={draw=domainInk,line width=.75pt},
  interface/.style={draw=domainEdge,line width=1.05pt},
  lattice/.style={draw=domainGrid,line width=.32pt},
  leader/.style={draw=domainInk,line width=.45pt},
  panel/.style={anchor=west,font=\small\bfseries,inner sep=0pt}]
  \node[panel] at (.05,5.63) {(a) Partially perforated domain};
  \node[panel] at (7.95,5.63) {(b) Cells at the interface};
  \begin{scope}[shift={(3.62,2.70)},scale=.56]
    \filldraw[fill=domainFree,outline] (0,0) ellipse (6cm and 4.6cm);
    \fill[domainPore] (0,0) circle[radius=3.2cm];
    \drawsectionsolids
    \draw[interface] (0,0) circle[radius=3.2cm];
    \draw[domainInk,densely dotted,line width=.85pt]
         (.32,1.25) rectangle (3.5,3.55);
    \node[anchor=north east,inner sep=1.5pt,font=\footnotesize]
         at (3.5,3.55) {(b)};
    \node at (-3.87,1.77) {$D$};
    \node[anchor=east,inner sep=1pt] (porelabel) at (-3.52,-.46)
         {$P_\eps$};
    \draw[leader] (porelabel.east) -- (-2.40,-.46);
    \node[anchor=west,inner sep=1pt] (gammalabel) at (1.28,-3.70)
         {$\Gamma$};
    \draw[leader] (gammalabel.west) -- (1.01,-3.0364);
    \node[anchor=east,inner sep=1pt] (outerlabel) at (-4.15,-3.80)
         {$\partial\Omega$};
    \draw[leader] (outerlabel.east) -- (-3.60,-3.68);
  \end{scope}
  % The window below reproduces the dotted rectangle in the left panel.
  \begin{scope}[shift={(7.95,.38)}]
    \begin{scope}[scale=2.05,shift={(-.32,-1.25)}]
      \begin{scope}
        \clip (.32,1.25) rectangle (3.5,3.55);
        \fill[domainFree] (.32,1.25) rectangle (3.5,3.55);
        \fill[domainPore] (0,0) circle[radius=3.2cm];
        \foreach \u in {.5,1.5,2.5,3.5}{
          \draw[lattice] (\u,1.25) -- (\u,3.55);
        }
        \foreach \v in {1.5,2.5,3.5}{
          \draw[lattice] (.32,\v) -- (3.5,\v);
        }
        \drawsectionsolids
        \draw[draw=domainEdge,line width=.90pt]
             (.5,1.5) rectangle (1.5,2.5);
        \draw[draw=domainCut,dash pattern=on 3pt off 2pt,line width=.95pt]
             (1.5,1.5) rectangle (2.5,2.5);
        \draw[interface] (0,0) circle[radius=3.2cm];
        \draw[domainInk,line width=.8pt,-{Stealth[length=5pt]}]
             (58:3.2) -- (58:3.77) node[above right,inner sep=1pt] {$n$};
        \node at (3.16,3.10) {$D$};
      \end{scope}
      \draw[draw=domainGrid,line width=.55pt] (.32,1.25) rectangle (3.5,3.55);
      \draw[leader] (.5,1.22) -- (.5,1.06) (1.5,1.22) -- (1.5,1.06);
      \draw[leader,{Stealth[length=4pt]}-{Stealth[length=4pt]}]
           (.5,1.12) -- (1.5,1.12) node[midway,below,inner sep=1pt] {$\eps$};
    \end{scope}
  \end{scope}
\end{tikzpicture}
\endgroup
\caption{
The dark ellipses are the removed solids $S_\eps$.
The dotted window in (a) is enlarged in (b), where the solid outline
marks a retained cell and the dashed outline marks a cell cut by $\Gamma$.}
\label{fig:perforated-domain}
\end{figure}
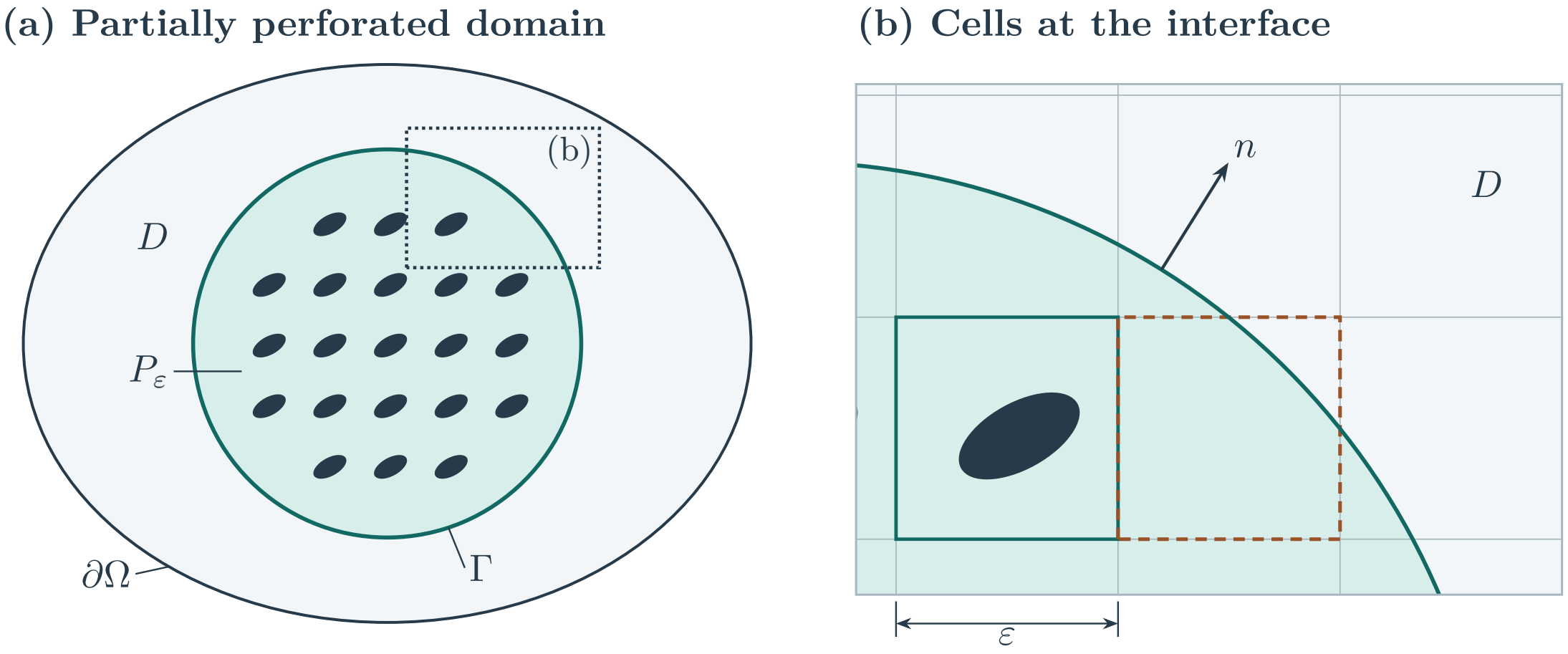

Let $Y=(0,1)^d$ and $\T^d=\R^d/\Z^d$.
% We sum over repeated coordinate indices. 
To describe
$\Omega_\eps$, we fix a nonempty open set $B\Subset Y$ with
 connected smooth boundary.
For $\eps\in (0, 1)$, define
\begin{equation}\label{eq:geometry}
 I_\eps=\Big\{k\in\Z^d:\eps(k+Y)\subset P\Big\},\quad
 S_\eps=\bigcup_{k\in I_\eps}\eps(k+\overline B),\quad
 P_\eps=P\setminus S_\eps,\quad \Omega_\eps=\Omega\setminus S_\eps.
\end{equation}
Figure~\ref{fig:perforated-domain} illustrates the complete-cell  rule used  in
\eqref{eq:geometry}.
Note that  $\Omega_\eps= D \cup \Gamma \cup P_\eps$ and
$\partial \Omega_\eps=  \partial\Omega\cup\partial S_\eps$.

\medskip

Let $\gamma\ge0$.  Consider the Dirichlet problem for the stationary
Stokes equations in $\Omega_\eps$,
\begin{equation}\label{eq:micro}
 \begin{cases}
 -\Delta u_\eps+\nabla p_\eps=f_p\ind_{P_\eps}
                     +\eps^\gamma f_f\ind_D &\text{in }\Omega_\eps,\\
 \diver u_\eps=0 &\text{in }\Omega_\eps,\\
 u_\eps=0 &\text{on }\partial\Omega_\eps.
 \end{cases}
\end{equation}
For each fixed $\eps$, there exists a unique  weak solution
$u_\eps$ in $H^1_0(\Omega_\eps)^d$ with $p_\eps\in L^2(\Omega_\eps)$
defined up to an
 additive constant, if $f_p \in L^2(P)^d$ and $f_f \in L^2(D)^d$. Extending $u_\eps$ by zero
through $S_\eps$ gives a divergence-free field in $H^1_0(\Omega)^d$.
We fix $\eta\in C_c^\infty(D)$, $\eta\ge0$, with $\int_D\eta=1$,
and normalize $p_\eps$ by $\int_D\eta p_\eps=0$. For $h\in L^2(P_\eps)$,
let $\widetilde h$ denote its cell-average extension to $P$; in each retained solid, 
 $\widetilde h$ equal to the average of $h$ over the fluid part
of the same cell. 

We first introduce the cell problem that determines the Darcy velocity.
For $1\le j\le d$, the periodic cell velocity $W^j$ and pressure $\pi^j$ solve
\begin{equation}\label{eq:cell}
 -\Delta_y W^j+\nabla_y\pi^j=e_j,\qquad
 \diver_y W^j=0\quad\hbox{in }Y_f\qquad \text{ and } \qquad 
 W^j=0\quad\hbox{on }\partial B, 
\end{equation}
where $Y_f=Y\setminus\overline B$ and $\int_{Y_f}\pi^j\,dy=0$.
Extend $W^j$ by zero in $B$,
and define
\[
 W=(W^1,\ldots,W^d)\qquad \text{and}\qquad K_{ij}=\int_Y W_i^j(y)\,dy.
\]
Testing the $j$th cell problem with $W^i$ gives
$K_{ji}=\int_{Y_f}\nabla W^j:\nabla W^i$, so the permeability matrix $K=(K_{ij})$ is symmetric.
It is also not hard to show that  $K$ is positive definite. 
%Indeed, if $\xi\cdot K\xi=0$,
%then $W\xi=0$ by the energy identity and the no-slip condition.
%The cell equations give $\nabla_y(\sum_{j=1}^d\pi^j\xi_j)=\xi$. Integrating
%along a periodic line in the fluid parallel to each coordinate axis
%gives $\xi=0$, since $\overline B\Subset Y$.

\subsection{Infiltration for \texorpdfstring{$\gamma=2$}{gamma = 2}}\label{intro:two}

The permeability of the inclusion is of order $\eps^2$. With free-fluid
force $\eps^2 f_f$, the velocities in the two regions are therefore
on the same scale. 

Let $P_0\in H^1_0(P)$ solve the Dirichlet Darcy problem
\begin{equation}\label{eq:Darcy}
 G=f_p-\nabla P_0 \quad \text{ and } \quad  \diver(KG)=0\quad\hbox{in }P.
\end{equation}
In this subsection we shall assume that $f_p$ is sufficiently smooth so that $P_0\in W^{3,\infty}(P)$ and
\begin{equation}\label{eq:data}
 \Ncal := \norm G_{W^{2,\infty}(P)}+\norm{f_f}_{L^2(D)}< \infty.
\end{equation}
The Darcy velocity is $KG$. To determine the velocity on the free side
of $\Gamma$, we construct an infiltration matrix $\Mat(n)$ from the
reference obstacle $B$ and the normal $n$ in
Sections~\ref{sec:energy}--\ref{sec:frozen}.

\begin{theorem}[The interface law]\label{thm:hom}
Let $\Omega$ be a bounded smooth domain in $\R^d$ and $P\Subset \Omega$ 
a smooth domain whose boundary $\Gamma$ satisfies
\eqref{eq:interface-type}. Assume that $D=\Omega\setminus\overline P$ is connected,
$P_0\in W^{3,\infty}(P)$ and \eqref{eq:geometry}--\eqref{eq:data} hold with
$\gamma=2$. Let $h(s)=\Mat(n(s))G(s)$ for $s\in\Gamma$ and $U_0$ solve
\begin{equation}\label{eq:effective}
 -\Delta U_0+\nabla Q_0=f_f,\quad \diver U_0=0\ \hbox{in }D \quad \text{ and }
 \quad U_0=h\ \hbox{on }\Gamma,\quad U_0=0\ \hbox{on }\partial\Omega.
\end{equation}
Then, as  $\eps\to 0$,
\begin{equation}\label{eq:mainlimits}
 \eps^{-2}u_\eps|_\Gamma\weak h\quad\hbox{in }L^2(\Gamma)^d
 \qquad \text{ and } \qquad
  \eps^{-2}u_\eps\longrightarrow U_0\quad\hbox{in }L^2(D)^d.
\end{equation}
In the porous region,
\begin{equation}\label{eq:porousrate}
 \norm{\eps^{-2}u_\eps-W(x/\eps)G}_{L^2(P_\eps)}
       \leq C\sqrt\eps\,\Ncal.
\end{equation}
After zero extension through the retained obstacles,
$\eps^{-2}u_\eps\weak KG$ in $L^2(P)^d$.
\end{theorem}

\begin{theorem}[The infiltration matrix]\label{thm:normal}
The infiltration matrix
$\Mat:S^{d-1}\to\R^{d\times d}$, defined by \eqref{eq:Tdef}, 
is continuous and satisfies 
\begin{equation}\label{eq:flux}
  n\cdot\Mat(n)\xi=n\cdot K\xi
\end{equation}
for $n \in S^{d-1}$ and $\xi\in  \R^d$.
\end{theorem}

\begin{remark}\label{re-1.3}

The interface conditions for $\gamma=2$ are given by 
\begin{equation}\label{L-2}
P_0 =0 \quad \text{ and } \quad U_0=\Mat (n)G \quad \text{ on } \Gamma,
\end{equation}
where $P_0$ is the Darcy pressure in $P$ and $U_0$ is the Stokes velocity in $D$. 
Note that the solution of \eqref{eq:effective} can be written as
$
(U_0, Q_0)=(Z+\Sop(h), q_Z + E(h))
$
where $(Z, q_Z)$  and $(\Sop (h), E(h))$ solve the Dirichlet problems
\begin{equation}\label{Z}
-\Delta Z+\nabla q_Z=f_f, \quad  \diver Z=0 \quad \text{ in } D\quad 
\text{ and } \quad Z=0 \quad \text{ on } \partial D,
\end{equation}
and
\begin{equation}\label{S}
\left\{
\aligned
 &  -\Delta \Sop (h) +\nabla E(h)=0,\quad  \text{\rm div } {\Sop} (h) =0\ \hbox{ in } D, \\
&  \Sop (h)=h\ \hbox{on }\Gamma,\quad \Sop (h)=0\ \hbox{on }\partial\Omega,
\endaligned
\right.
\end{equation}
respectively.
 Since $D$ is smooth,
$Z\in H^2(D)^d\cap H^1_0(D)^d$ and
$\|Z\|_{H^2(D)}\le C\|f_f\|_{L^2(D)}$.
The datum $h=\Mat(n)G$ is continuous by Theorem~\ref{thm:normal}
and \eqref{eq:data}. It is compatible since
\[
 \int_\Gamma h\cdot n\dd\sigma
 =\int_\Gamma KG\cdot n\dd\sigma
 =\int_P\diver(KG)\dd x=0
\]
by \eqref{eq:flux} and \eqref{eq:Darcy}.
Lemma~\ref{lem:stokes-dirichlet} therefore gives
$\Sop(h)\in H^{1/2}(D)^d\cap C(\overline D)^d$.
% and bounds its
%nontangential maximal function in $L^2(\partial D)$ by $C\|h\|_{L^2(\Gamma)}$.
For $d=2,3$, the embedding $H^2(D)\hookrightarrow C(\overline D)$
 gives $U_0\in C(\overline D)^d$. In higher dimensions the same
conclusion holds if $f_f\in L^q(D)^d$ for some $d/2<q<\infty$, since
$Z\in W^{2,q}(D)^d$.
%For $d\ge4$, an $L^2$ force can produce an unbounded $U_0$ even when
%$h=0$. To see this, choose coordinates with $B_R(0)\Subset D$ and take
%$\chi\in C_c^\infty(B_R(0))$ equal to one near zero. In the ball set
%\[
 %\psi(x)=\chi(x)x_2\log\log(eR/|x|),\qquad
% V=(\partial_2\psi,-\partial_1\psi,0,\ldots,0),
%\]
%and extend by zero. Then $\diver V=0$ and
%$V_1=\log\log(eR/r)+O(1/\log(eR/r))$ as $r=|x|\to0$.
%For $k=1,2$, differentiation gives
%$|\nabla^k V|\le C r^{-k}/\log(eR/r)$ near zero.
%These derivatives are also distributional derivatives, by integration
%by parts off $B_\delta(0)$ and passage to the limit $\delta\to0$.
%Since $\int_0^{R/2}r^{d-5}/\log^2(eR/r)\dd r<\infty$,
%$V\in H^2(D)^d\cap H^1_0(D)^d$. Taking $f_p=0$ and $f_f=-\Delta V$
%n \eqref{eq:effective} gives $h=0$ and $U_0=V$.
\end{remark}

\begin{remark}\label{re-1.4}

At a nonresonant normal $n$, that is, 
$(I-n\otimes n)m\ne0$ for all $m\in\Z^d\setminus\{0\}$,
$\Mat(n)\xi$ is the free-side tail in $L^2(\T^d)^d$ by
Proposition~\ref{prop:tails}. At every normal, \eqref{eq:flux} gives
$n\cdot U_0=n\cdot KG$ on $\Gamma$ in the  sense of trace. In particular,
the normal projection $(n\otimes n)\Mat(n)=(n\otimes n)K$ depends
smoothly on $n$. 
However, it is not known if the
tangential component $\Mat (n) - (n\otimes n)\Mat(n)$ is Hölder continuous in $n$. A quantitative
 rate for $\eps^{-2} u_\eps - U_0$ in $L^2(D)$ also remains an interesting open problem.
%Two questions left open by this paper are whether
%the tangential projection $(I-n\otimes n)\Mat(n)$ is H\"older
%continuous in $n$ and whether the convergence in $L^2(D)$ in
%\eqref{eq:mainlimits} admits a quantitative rate.
\end{remark}

We impose the same normalization $\langle Q_0,\eta\rangle=0$ on the
Stokes pressure in \eqref{eq:effective} as on $p_\eps$. Note that for $\gamma=2$
the limiting porous pressure has zero boundary value on $\Gamma$, as in
\eqref{eq:Darcy}.

\begin{theorem}[Convergence of the pressure]\label{thm:pressure}
Under the assumptions of Theorem~\ref{thm:hom}, 
\begin{equation}\label{eq:pressure-physical}
 \|p_\eps-P_0\|_{L^2(P_\eps)}\leq C\eps^{1/2}\Ncal
 \qquad \text{ and } \qquad 
 \|p_\eps\|_{L^2(D)}\leq C\eps^{3/2}\Ncal .
\end{equation}
The cell-average extension $\widetilde p_\eps$
satisfies
\begin{equation}\label{eq:pressure-filled}
 \|\widetilde p_\eps-P_0\|_{L^2(P)}
 \leq C\big(\eps^{1/2}\Ncal+\eps\|\nabla P_0\|_{L^\infty(P)}\big).
\end{equation}
In the free region the rescaled pressure $\eps^{-2} p_\eps$
converges strongly to $Q_0$ in
$H^{-1}(D)$ and in $L^2_{\rm loc}(D)$. 
\end{theorem}

%%%%%%%%%%%%%%%%%%

\subsection{Shear and slip for \texorpdfstring{$\gamma=0$}{gamma = 0}}\label{intro:zero}

When both forces are of order one, the leading free flow determines
the boundary pressure for Darcy's law. The shear of this flow also
produces a first-order slip in $D$ and a layer in $P$ that contributes
to the limiting normal flux. For the next two theorems we retain the
geometric assumptions of Theorem~\ref{thm:hom} and assume only
$f_p\in L^2(P)^d$ and $f_f\in L^2(D)^d$.

Let $(Z,q_Z)$ be the zero-Dirichlet Stokes solution in $D$ with force
$f_f$ and $\int_D\eta q_Z=0$, as in Remark \ref{re-1.3}. 
Let $\nu_D$ denote the outward unit normal to $D$.
Since $\nu_D=-n$ on $\Gamma$, the
tangential shear and the traction are
\begin{equation}\label{eq:intro-shear}
 \tau=\partial_n Z,\qquad \tau\cdot n=0\qquad \text{ and } \qquad
 t_Z=(\nabla Z-q_Z I)\nu_D=q_Z n-\tau.
\end{equation}
The shear matrix $\mathsf L(n)$ defined by
\eqref{ms:11.3}--\eqref{ms:11.4} maps $\tau$ to the slip velocity
$\ell=\mathsf L(n)\tau$. By Lemma~\ref{ms:t12.1}, $\mathsf L(n)$ is symmetric and 
continuous in $n$, has range in $n^\perp$ and is positive definite on
$n^\perp$. In particular, $\ell$ is an admissible Stokes datum.

\begin{theorem}[Free flow and slip for $\gamma=0$]\label{thm:intro-free-zero}
Let $(u_\eps,p_\eps)$ solve \eqref{eq:micro} with $\gamma=0$. Then
\begin{equation}\label{eq:intro-zero-rates}
\begin{aligned}
 \|u_\eps-Z\|_{H^1(D)}+\|p_\eps-q_Z\|_{L^2(D)}
 &\le C\big(\eps\|f_p\|_{L^2(P)}+\sqrt\eps\|f_f\|_{L^2(D)}\big),\\
 \|u_\eps-Z\|_{H^{1/2}(D)}+\|u_\eps\|_{L^2(\Gamma)}
 &\le C\big(\eps^{3/2}\|f_p\|_{L^2(P)}+\eps\|f_f\|_{L^2(D)}\big).
\end{aligned}
\end{equation}
Let $U_1=\Sop(\ell)$ and let $Q_1=E(\ell)$ be its pressure, normalized by
$\langle Q_1,\eta\rangle=0$. As $\eps\to0$,
\begin{equation}\label{eq:intro-zero-free}
\left\{
\begin{aligned}
 \eps^{-1}u_\eps|_\Gamma &\weak\ell &&\text{in }L^2(\Gamma)^d,\\
 \eps^{-1}(u_\eps-Z)&\longrightarrow U_1 &&\text{in }L^2(D)^d,\\
 \eps^{-1}(p_\eps-q_Z)&\longrightarrow Q_1
 &&\text{in }H^{-1}(D)\text{ and in }L^2_{\rm loc}(D).
\end{aligned}
\right.
\end{equation}
\end{theorem}

\begin{remark}\label{re-slip}
It follows from \eqref{eq:intro-zero-free} that
\begin{equation}
\left\{
\begin{aligned}
 u_\eps &= Z+\eps U_1+o(\eps) &&\text{in }L^2(D)^d,\\
 p_\eps &= q_Z+\eps Q_1+o(\eps) &&\text{in }H^{-1}(D)
                      \text{ and in }L^2_{\rm loc}(D).
\end{aligned}
\right.
\end{equation}
The pair $(u^{\rm eff},p^{\rm eff})=(Z+\eps U_1,q_Z+\eps Q_1)$
solves the Stokes equations in $D$ with force $f_f$. Since $Z=0$
on $\partial D$ and $U_1=\Sop(\ell)$, we have $u^{\rm eff}=0$ on
$\partial\Omega$ and
\begin{equation}\label{BJ}
 u^{\rm eff}=\eps\mathsf L(n)\partial_n Z\qquad\text{on }\Gamma.
\end{equation}
%Here the boundary values are nontangential limits.
 In particular,
$u^{\rm eff}\cdot n=0$ on $\Gamma$. The normal flux at order
$\eps^2$ is described in \eqref{eq:intro-zero-flux}.
The interface condition \eqref{BJ} is a form of  the Beavers and Joseph law \cite{BJ67},
modified by Saffman \cite{Saffman71}, 
for a curved interface.

For parallel flow over a flat porous bed, write $v$ for the
tangential free-fluid velocity and $v_D$ for the tangential Darcy
velocity. With $n$ pointing into the free fluid, the law of Beavers
and Joseph \cite{BJ67} and Saffman's modification \cite{Saffman71}
read, respectively,
\[
 v-v_D=\frac{\sqrt{k_\eps}}{\alpha_{\rm BJ}}\,\partial_n v
 \qquad \text{ and } \qquad
 v=\frac{\sqrt{k_\eps}}{\alpha_{\rm BJ}}\,\partial_n v,
\]
where $k_\eps$ is the scalar permeability and $\alpha_{\rm BJ}>0$
is dimensionless. For $k_\eps=\eps^2 k$ and a bounded Darcy
driving field, $v_D=O(\eps^2)$, while a shear of order one produces
slip of order $\eps$. Thus omitting $v_D$ leaves the first-order
law unchanged. See \cite{MJ00} for a rigorous derivation in a channel.

On a curved interface, $\mathsf L(n)$ in \eqref{BJ} plays the role
of $\sqrt{k}/\alpha_{\rm BJ}$ on the tangent space. % In two dimensions
% the slip length is $\eps\,e\cdot\mathsf L(n)e$ for a unit tangent $e$.
To see why \eqref{BJ} uses the shear of $Z$, let $v_\eps^{\rm S}$ solve
the Stokes equations in $D$ with force $f_f$, zero velocity on
$\partial\Omega$ and the Robin condition
\begin{equation}\label{RC}
 v_\eps^{\rm S}\cdot n=0 \quad \text{ and } \quad 
 (v_\eps^{\rm S})_{\rm tan}
 =\eps\mathsf L(n)(\partial_n v_\eps^{\rm S})_{\rm tan}
 \qquad\text{on }\Gamma,
\end{equation}
where the subscript $\mathrm{tan}$ denotes tangential projection.
By Lemma~\ref{ms:t12.1}, the inverse
$R(n)=(\mathsf L(n)|_{n^\perp})^{-1}$ is symmetric and satisfies
$C^{-1}|\xi|^2\le \xi\cdot R(n)\xi\le c^{-1}|\xi|^2$ for $\xi\perp n$.
Since $\nu_D=-n$ and $R(n)\ell=\partial_n Z$, subtracting the weak
equation for $Z$ from that for $v_\eps^{\rm S}$ shows that
$\psi_\eps=(v_\eps^{\rm S}-Z)/\eps$ uniquely minimizes
\[
 \eps\int_D|\nabla w|^2\dd x+
 \int_\Gamma R(n)(w-\ell)\cdot(w-\ell)\dd\sigma
\]
over solenoidal $w\in H^1(D)^d$ with $w=0$ on $\partial\Omega$
and $w\cdot n=0$ on $\Gamma$. For any smooth tangential field $g$
on $\Gamma$, comparison with $\Sop(g)$ gives
\[
 \limsup_{\eps\to0}\|\psi_\eps-\ell\|_{L^2(\Gamma)}^2
 \le C\|g-\ell\|_{L^2(\Gamma)}^2.
\]
It follows that  $\psi_\eps|_\Gamma\to\ell$ in $L^2(\Gamma)^d$ by a density argument.
Lemma~\ref{lem:stokes-dirichlet} now gives
$\psi_\eps=\Sop(\psi_\eps|_\Gamma)\to\Sop(\ell)=U_1$ in $H^{1/2}(D)^d$.
Thus $v_\eps^{\rm S}=u^{\rm eff}+o(\eps)$ in $H^{1/2}(D)^d$.
This proves the first-order equivalence of \eqref{BJ} and the
 law of Beavers-Joseph-Saffman \eqref{RC}.% without assuming that $\partial_n U_1$ has a trace.
\end{remark}

The infiltration matrix $\Mat(n)$ determines the Darcy pressure
datum $P_\Gamma$ and a tangential density $\lambda$ on $\Gamma$ through
\begin{equation}\label{eq:intro-zero-data}
\left\{
\aligned
 P_\Gamma &=\frac{t_Z\cdot\Mat(n)n}{n\cdot Kn}
  =q_Z|_\Gamma-\frac{\tau\cdot\Mat(n)n}{n\cdot Kn},\\
 \lambda &=P_\Gamma Kn-\Mat(n)^\top t_Z
 =\Mat (n)^{\top} \tau- \frac{\Mat (n)^\top \tau \cdot n}{ n \cdot Kn} Kn.
\endaligned
\right.
\end{equation}
In particular, $\lambda\cdot n=0$. Consider the Darcy problem
\begin{equation}\label{eq:intro-zero-darcy}
 G_*=f_p-\nabla P_*,\qquad \diver(KG_*)=0\quad\text{in }P\quad \text{ and } \quad
 P_*=P_\Gamma\quad\text{on }\Gamma.
\end{equation}
For $L^2$ Dirichlet data we define the solution of \eqref{eq:intro-zero-darcy} by
\[
 P_*=P_0+H .
\]
Here $P_0\in H^1_0(P)$ is the weak solution of \eqref{eq:Darcy}
with zero Dirichlet data. The second term $H\in H^{1/2}(P)$ solves
\eqref{eq:intro-zero-darcy} with $f_p=0$. More precisely,
$\diver(K\nabla H)=0$ in $P$, the nontangential maximal function
$H^*$ belongs to $L^2(\Gamma)$, and $H$ converges nontangentially to
$P_\Gamma$ a.e. on $\Gamma$.

\begin{theorem}[Darcy limit for $\gamma=0$]\label{thm:intro-porous-zero}
Under the assumptions of Theorem~\ref{thm:intro-free-zero},
\eqref{eq:intro-zero-darcy} has a unique solution in the above sense,
with $P_*\in H^{1/2}(P)\cap H^1_{\rm loc}(P)$. As $\eps\to0$,
\begin{equation}\label{eq:intro-zero-local}
 \widetilde p_\eps\longrightarrow P_*\quad\text{in }L^2(P)\qquad \text{ and } \qquad
 \eps^{-2}u_\eps\weak KG_*\quad\text{in }L^2_{\rm loc}(P)^d.
\end{equation}
For each $P'\Subset P$, the velocity and gradient satisfy
\begin{equation}\label{eq:intro-zero-correctors}
 \|\eps^{-2}u_\eps-W(x/\eps)G_*\|_{L^2(P')}
 +\Big\|\eps^{-1}\nabla u_\eps-
 \sum_{j=1}^d(\nabla_yW^j)(x/\eps)G_{*,j}\Big\|_{L^2(P')}
 \longrightarrow0.
\end{equation}

\end{theorem}

\begin{remark}\label{re-0}

Let 
$U_*\in(H^1(P)^d)'$ be  defined by
\eqref{ms:11.11}.  Then $U_*=KG_*$ in $\mathcal D'(P)^d$.
On the whole inclusion and its boundary we have
the strong limits
\begin{equation}\label{eq:intro-zero-flux}
\left\{
\begin{aligned}
 \eps^{-2}u_\eps&\longrightarrow U_*+\lambda\dd\sigma
   &&\text{in }(H^1(P)^d)',\\
 \eps^{-2}u_\eps|_\Gamma\cdot n&\longrightarrow U_*\cdot n-\diver_\Gamma\lambda
   &&\text{in }H^{-3/2}(\Gamma).
\end{aligned}
\right.
\end{equation}
The surface measure in \eqref{eq:intro-zero-flux} acts on $F$ by
$\int_\Gamma\lambda\cdot F\dd\sigma$. For $F=\nabla\psi$ this integral
equals $-\langle\diver_\Gamma\lambda,\psi|_\Gamma\rangle$ since
$\lambda$ is tangential. This gives the surface term in the normal flux.
The shear also determines the leading energy of the correction.
Extending $Z$ by zero into $P$, we obtain from Proposition~\ref{ms:t12.2}
\[
 \lim_{\eps\to0}\eps^{-1}\|\nabla(u_\eps-Z)\|_{L^2(\Omega_\eps)}^2
 =\int_\Gamma\tau\cdot\mathsf L(n)\tau\dd\sigma .
\]
If $\tau\not\equiv0$, this limit is positive and
$\|u_\eps\|_{L^2(P)}\asymp\eps^{3/2}$, so $\eps^{-2}u_\eps$ is
unbounded in $L^2(P)^d$ (Remark~\ref{ms:t12.3}). If $\tau=0$, then
$P_\Gamma=q_Z|_\Gamma$, $\lambda=0$ and the velocity limits
in \eqref{eq:intro-zero-local}--\eqref{eq:intro-zero-correctors}
hold on all of $P$.
%Section~\ref{ms:s11} establishes the regularity of $P_*$ and defines
%the normal trace of $U_*$.
\end{remark}

We prove Theorems~\ref{thm:intro-free-zero} and~\ref{thm:intro-porous-zero}
as well as \eqref{eq:intro-zero-flux}
in Sections~\ref{ms:s12} and~\ref{ms:s13}, respectively.

%%%%%%%%%%%%%%%%%%

\subsection{The general case \texorpdfstring{$\gamma\ge0$}{gamma >= 0}}\label{intro:general}

The two cases above separate the effects of the two forces. 
The general case follows by superposition. Let
$(u_\eps^p,p_\eps^p)$ solve \eqref{eq:micro} with $\gamma=2$ and
$f_f=0$, and let $(u_\eps^f,p_\eps^f)$ solve it with $\gamma=0$ and
$f_p=0$. Since all pressures have zero $\eta$-mean in $D$, linearity
gives
\begin{equation}\label{eq:intro-split}
 (u_\eps,p_\eps)=(u_\eps^p,p_\eps^p)+\eps^\gamma(u_\eps^f,p_\eps^f).
\end{equation}
The first term contributes to the interface velocity at order $\eps^2$
by Theorem~\ref{thm:hom}. The second contributes at order
$\eps^{1+\gamma}$ by Theorem~\ref{thm:intro-free-zero}. Comparing these powers yields the following.

\begin{corollary}[Interface law for general forcing]\label{cor:intro-general}
Under the geometric assumptions of Theorem~\ref{thm:hom}, suppose
$P_0\in W^{3,\infty}(P)$ and \eqref{eq:data} holds. Let $(u_\eps,p_\eps)$
solve \eqref{eq:micro} for a fixed $\gamma\ge0$.
Set $h=\Mat(n)G$, $\ell=\mathsf L(n)\partial_n Z$ and
$a_\gamma=\min\{2,1+\gamma\}$. Then
\begin{equation}\label{eq:intro-general-trace}
 \eps^{-a_\gamma}u_\eps|_\Gamma\weak g_\gamma
 \quad\text{in }L^2(\Gamma)^d, \quad \text{where} \quad
 g_\gamma=
 \begin{cases}
  \ell &\text{if }0\le\gamma<1,\\
  h+\ell &\text{if }\gamma=1,\\
  h &\text{if }\gamma>1.
 \end{cases}
\end{equation}
In the free region,
\begin{equation}\label{gamma-e}
\left\{
\aligned
 u_\eps&=\eps^\gamma Z+\eps^{a_\gamma}\Sop(g_\gamma)
       +o(\eps^{a_\gamma})&\quad&\text{in }L^2(D)^d,\\
       p_\eps &=\eps^\gamma q_Z+\eps^{a_\gamma} E(g_\gamma)
       +o(\eps^{a_\gamma}) &\quad&\text{in } H^{-1}(D) \text{ and  in } L_{\rm loc}^2(D).
       \endaligned\right.
\end{equation}
%The same expansion holds for $p_\eps$ in $H^{-1}(D)$ and in
%$L^2_{\rm loc}(D)$, with $Z$ and $\Sop(g_\gamma)$ replaced by their
%respective pressures of zero $\eta$-mean.
For $\gamma>0$, the porous pressure and velocity satisfy
\begin{equation}\label{eq:intro-general-porous}
 \widetilde p_\eps\longrightarrow P_0\quad\text{in }L^2(P),\qquad
 \eps^{-2}u_\eps\weak KG\quad\text{in }L^2_{\rm loc}(P)^d,
\end{equation}
and 
\[
 \eps^{-2}u_\eps\longrightarrow KG\quad\text{in }(H^1(P)^d)',\qquad
 \eps^{-2}u_\eps|_\Gamma\cdot n\longrightarrow KG\cdot n
 \quad\text{in }H^{-3/2}(\Gamma).
\]
\end{corollary}

% \begin{proof}
%For the porous forcing alone, Theorems~\ref{thm:hom} and~\ref{thm:pressure}
%give $\eps^{-2}u_\eps^p\to\Sop(h)$ in $L^2(D)^d$ and the corresponding
%pressure limit $Q_0-q_Z$. For the free forcing alone,
%Theorem~\ref{thm:intro-free-zero} gives
%$u_\eps^f=Z+\eps\Sop(\ell)+o(\eps)$ in $L^2(D)^d$ and the analogous
%pressure expansion. Substitution in \eqref{eq:intro-split} gives
%\eqref{gamma-e}, and the trace limits follow from \eqref{eq:mainlimits}
%and \eqref{eq:intro-zero-free}. In $P$, apply
%Theorem~\ref{thm:intro-porous-zero} to each auxiliary solution,
%observing that the exponent is immaterial when $f_f=0$. For the first,
%$P_\Gamma=0$ and $\lambda=0$, so $P_*=P_0$ and $U_*=KG$. For the
%second, all the limits in \eqref{eq:intro-zero-local} and
%\eqref{eq:intro-zero-flux} acquire the factor $\eps^\gamma$ in
%\eqref{eq:intro-split}. Hence this contribution vanishes for $\gamma>0$.
%\end{proof}

 Observe that  the shear and infiltration terms have equal order on $\Gamma$
at $\gamma=1$. In $D$ the direct forcing and infiltration have equal
order at $\gamma=2$, where the limiting velocity is $Z+\Sop(h)=U_0$.
For $0<\gamma<1$, the leading trace $\ell$ is tangential and the
normal flux appears at scale $\eps^2$.
Section~\ref{ms:s14} gives the quantitative estimates.
In particular, for $\gamma\ge1$, the porous estimates of
Theorems~\ref{thm:hom} and~\ref{thm:pressure} remain valid.

The size of the shear layer in $P$ gives a further threshold.
By \eqref{eq:intro-split} and Remark~\ref{ms:t12.3}, when
$\tau\not\equiv0$ the free-fluid contribution to
$\eps^{-2}u_\eps$ has $L^2(P)$ norm of order $\eps^{\gamma-1/2}$.
Thus the weak velocity convergence in \eqref{eq:intro-general-porous}
extends to $L^2(P)^d$ for $\gamma\ge1/2$, and the norm diverges for
$0<\gamma<1/2$. If $\tau=0$, global weak convergence holds for every
$\gamma>0$. 
%%%%%%%%%%%%%%%%

\subsection{Related work and outline of the proofs}

There is an extensive literature on the coupling between a free fluid
and an adjacent porous medium. For a comprehensive review of the
mathematical models, interface conditions, and numerical methods, we
refer the reader to Discacciati and Quarteroni \cite{DQ09}. 
For more recent work on effective Stokes-Darcy interface conditions, see
\cite{EDR22,LSPB20,MP26,NB21,RR25} and their references.
We focus
here on the homogenization results most closely related to the
infiltration laws derived in this paper.

For a two-dimensional periodic bed with a flat interface, J\"ager and
Mikeli\'c \cite{JM96} studied the full range $\gamma\ge0$
of forcing scales in \eqref{eq:micro} and developed the interface boundary-layer analysis. For $\gamma=2$, they identified
the weak $L^2_{\rm loc}$ limit of $\eps^{-2}u_\eps$. The normal
velocity is continuous across the interface, the tangential jump is
linear in the Darcy driving field, and the Darcy pressure vanishes on
the interface. For $\gamma=0$, the leading Stokes flow satisfies the
no-slip condition, and its pressure and shear determine the boundary
value of the Darcy pressure. For $0<\gamma<3/2$, their expansion of
$u_\eps$ contains both a shear correction of order $\eps^{1+\gamma}$
and an infiltration term of order $\eps^2$
\cite[(1.128), (1.145)]{JM96}. Marciniak-Czochra and Mikeli\'c
\cite{MCM12} derived a pressure jump law when the free flow dominates.
For infiltration driven by an imposed velocity of order one, Carraro,
Goll, Marciniak-Czochra, and Mikeli\'c \cite{CGMM15} showed that the
tangential free-fluid velocity is proportional to the normal derivative
of the Darcy pressure at the interface. For arbitrary flow directions,
Eggenweiler and Rybak \cite{ER21} derived a tangential slip law involving
both the free-fluid shear and the Darcy pressure gradient.

Dobbersch\"utz and B\"ohm \cite{DB10} studied the case $\gamma=2$ for
a curved interface in two dimensions. They deformed the interface and
the periodic bed together, so that flattening the interface restores
tangential periodicity. Assuming uniform exponential stabilization of
the boundary layers and their derivatives in the macroscopic variable,
they obtained a tangential velocity jump linear in the transformed
Darcy driving field, with coefficients depending on the local slope.
For the same class of deformations, Dobbersch\"utz \cite{Dob15} derived
a shear-driven slip law and a pressure jump for $\gamma=0$.
For the fixed lattice in \eqref{eq:geometry}, our
Corollary~\ref{cor:intro-general} identifies the leading interface
velocity for every $\gamma\ge0$. Shear determines this velocity for
$0\le\gamma<1$ and infiltration for $\gamma>1$. At $\gamma=1$,
the weak limit of $\eps^{-2}u_\eps|_\Gamma$ is the sum
$\mathsf L(n)\partial_n Z+\Mat(n)G$.
In particular, in the case $\gamma=0$,
 the Beavers-Joseph-Saffman law is justified rigorously for a curved interface.

To our knowledge, this is the first rigorous derivation of a
Stokes--Darcy interface law for a genuinely curved interface cutting
across a fixed periodic lattice. Since we perforate only cells contained
in $P$, the obstacles retained in the tangent half-space at $s\in\Gamma$
depend on both the normal $n(s)$ and the position of the tangent plane
relative to the lattice. In general, the resulting boundary layers are
not periodic in the tangential directions. The finite-type condition
\eqref{eq:interface-type} ensures that, as $\eps\to0$, the phases
$s/\eps$ modulo $\Z^d$ become equidistributed on $\T^d$ with respect
to surface measure on $\Gamma$. Averaging the traces of the
infiltration and shear layers over these phases gives the two matrices
$\Mat(n)$ and $\mathsf L(n)$ in Corollary~\ref{cor:intro-general}.
By Theorem~\ref{thm:normal} and Lemma~\ref{ms:t12.1}, both matrices
depend continuously on $n$ and satisfy
\[
 n\cdot\Mat(n)\xi=n\cdot K\xi\qquad \text{ and } \qquad
 n\cdot\mathsf L(n)\xi=0 \qquad\text{for all }\xi\in\R^d.
\]
Thus for $\gamma\ge1$ the normal component of the limiting trace
$g_\gamma$ is the Darcy flux $n\cdot KG$, even when both layers
contribute at $\gamma=1$.
For $\gamma=0$, the same matrix $\Mat(n)$ relates the Stokes traction
to the Darcy pressure datum and the tangential surface density
in \eqref{eq:intro-zero-data}.

We now give an outline of the proofs, beginning with $\gamma=2$. For a fixed normal
$n$, we formulate the infiltration problem on $\T^d\times\R$ in the
lattice phase $y$ and the signed normal coordinate $t$, with derivatives
$D_{n,k}=\partial_{y_k}+n_k\partial_t$. Related formulations for
elliptic systems with oscillating Dirichlet data appear in
\cite{GVM12,AKMP17}. On domains of finite type, Zhuge \cite{Zhuge18}
obtained a convergence rate depending on the dimension and the type.
Here the interface velocity is unknown. For a constant Darcy
driving field $\xi$, we construct in
Sections~\ref{sec:energy}--\ref{sec:frozen} a solenoidal field equal
to $W(y)\xi$ deep in the porous medium and to $K\xi$ on the free side. We then solve for a correction $\beta_{n,\xi}$ of finite
energy. Its mean trace at $t=0$ gives the tangential jump
$(\Mat(n)-K)\xi$.

Both the divergence constraint and the set of obstacles vary with $n$.
To compare the corresponding energy spaces, we take the
$D_n$-divergence of a smooth skew-symmetric tensor and correct the
field cell by cell to impose the no-slip condition while preserving
incompressibility. A single countable family of tensors yields a dense
set of tests for every $n$ (Proposition~\ref{prop:density}). For each
tensor the tests and their directional gradients converge strongly in
$L^2$ as $n_j\to n$. This allows us to pass to the limit in the
variational equation and prove continuity of $\Mat$ (Section~\ref{sec:continuity}).

The second author obtained an $O(\sqrt\eps)$ error estimate for the
 velocity and the extended pressure in a fully perforated
domain \cite{Shen22} and proved continuity of the Darcy pressure and
normal flux across an interface between two periodic porous media
\cite{Shen23}. Here we must also determine the tangential velocity
on the free side. In Section~\ref{sec:global} we write
$u_\eps=A_\eps+B_\eps+r_\eps$. The solenoidal field $A_\eps$ agrees to leading order with
$\eps^2W(x/\eps)G$ in the porous interior and has trace $\eps^2KG$
on $\Gamma$. The interface and bulk residuals give rise to $B_\eps$
and $r_\eps$, respectively. Energy estimates yield the $O(\sqrt\eps)$
error in \eqref{eq:porousrate}.

Since $\eps^{-2}r_\eps|_\Gamma\to0$ in $L^2(\Gamma)^d$, it remains
to identify the weak limit of $\eps^{-2}B_\eps$ on $\Gamma$.
In Sections~\ref{sec:surface}--\ref{sec:identify} we combine surface
equidistribution with two-scale compactness \cite{Allaire92} in a
strip of width $O(\eps)$ with measure $\eps^{-1}\dd x$. The cells in
the strip for which $P$ and the tangent half-space select different
obstacles have total volume $o(\eps)$ (Lemma~\ref{lem:changed}).
This estimate allows us to construct solenoidal tests on
$\Omega_\eps$ that vanish on the obstacles and converge strongly
in the two-scale sense to the tests above. We thus identify the
two-scale limit of $\eps^{-2}B_\eps$ at almost every $s\in\Gamma$
as $\beta_{n(s),G(s)}$. Adding its mean trace $(\Mat(n)-K)G$ to $KG$
gives the weak trace limit $\Mat(n)G$. Compactness of the Dirichlet Stokes
 map $\Sop$ then gives the strong convergence in
\eqref{eq:mainlimits}.

In Section~\ref{sec:pressure} we include the periodic cell pressure
in the approximation. The $O(\eps^{3/2})$ residual bound in
\eqref{eq:resbounds} and the $C\eps^{-1}$ bound for the right inverse
of the divergence in Lemma~\ref{lemma-L} yield the $O(\sqrt\eps)$
pressure error in $P_\eps$. In $D$, differences of the rescaled
solutions satisfy the homogeneous Stokes equations. Thus convergence
of the velocities in $L^2(D)^d$ implies convergence of the normalized
pressures in $H^{-1}(D)$ and, by harmonicity of their differences,
in $L^2_{\rm loc}(D)$.

For $\gamma=0$, we separate the two forces and subtract the zero
extension of $(Z,q_Z)$ from the solution driven by $f_f$ alone.
The remaining pair is driven by the traction $-t_Z$ on $\Gamma$.
Since the mean trace of each limiting solenoidal test is tangential,
only the shear $\tau=\partial_n Z$ enters the layer equation.
The same compactness argument now yields the slip $\mathsf L(n)\tau$
(Sections~\ref{ms:s11}--\ref{ms:s12}).

The full traction enters the Darcy problem. In Section~\ref{ms:s13}
we test the infiltration equation with the shear corrector and the
shear equation with the infiltration corrector. This gives the
reciprocity identity \eqref{ms:13.13} and identifies the limiting
boundary functional in \eqref{ms:13.6}. Evaluating this functional
on gradients of functions vanishing on $\Gamma$ determines the
$K$-harmonic part $H$ of $P_*=P_0+H$, with nontangential boundary
values $P_\Gamma$. General vector fields then yield the tangential
surface density $\lambda$, whose contribution to the normal flux is
$-\diver_\Gamma\lambda$.

Finally, we obtain Corollary~\ref{cor:intro-general} by superposition.
%In \eqref{eq:intro-split} the factor $\eps^\gamma$ changes the order
%of the slip from $\eps$ to $\eps^{1+\gamma}$ and leaves the
%infiltration term of order $\eps^2$ unchanged.
In Section~\ref{ms:s14} we combine the error estimates for the two
forces. When $\tau\not\equiv0$, the shear layer has $L^2(P)$ norm
of order $\eps^{3/2}$ at $\gamma=0$. Its contribution to
$\eps^{-2}u_\eps$ is therefore of order $\eps^{\gamma-1/2}$ in
$L^2(P)^d$, giving the sharp threshold $\gamma=1/2$ for weak
convergence on the whole inclusion.

%%%%%%%%%%%%%%%

\section{Lifted geometry and cell restriction}\label{sec:energy}

%\subsection{The lifted  solid and signed normal coordinate}

For $n\in S^{d-1}$, set
\begin{equation}\label{H}
 H_Y(n)=\max_{z\in\overline Y}n\cdot z,\quad
 h_n(y)=n\cdot y-H_Y(n),\quad \Cyl=\T^d\times\R,
 \quad \Cyl_R=\T^d\times(-R,R).
\end{equation}
For $x=k+y$ with $y\in Y$, let $t=x\cdot n-t_0$ be the signed
height above the plane $x\cdot n=t_0$. The maximum height of
$k+\overline Y$ is $t-h_n(y)$. Thus the entire closed cell lies in
the open lower half-space exactly when $t<h_n(y)$.
%At equality the open cell still lies strictly below
%the plane and its closure touches the plane. We use the strict
%selector in the lifted problem. 
%Its equality set is a graph in $t$
%and has zero $dy\,dt$ measure. 
%The comparison with the physical
%open-cell convention is made in Lemma~\ref{lem:changed}.
The corresponding solid in $\Cyl$ is
\begin{equation}\label{eq:solid}
 \Heps_n=\Big\{(y,t)\in \Cyl: \ y\in B \text{ and } \ t<h_n(y)\Big \}.
\end{equation}
 %With intercept
%$a=t-n\cdot y$, a whole cell lies below the plane exactly when
%$a+H_Y(n)<0$, apart from equality. 
%The microscopic
%shape enters \eqref{eq:solid} only through $y\in B$.
Write
\begin{equation}\label{D}
 D_{n,k}=\partial_{y_k}+n_k\partial_t,\quad
 (D_nv)_{ik}=D_{n,k}v_i,\quad D_n\cdot v=\sum_iD_{n,i}v_i.
\end{equation}
We use two changes of variables. The first fixes the intercept $a$
on the open cube $Y$. The second uses translation on $\T^d$. In weak
derivatives they give
\begin{align}
 v_a(y)&=v(y,a+n\cdot y),
       &\nabla_y v_a&=(D_nv)(y,a+n\cdot y),\label{eq:intercept}\\
 V(\theta,t)&=v(\theta+tn,t),
       &\partial_tV&=(D_nv)(\theta+tn,t)\,n.\label{eq:char}
\end{align}
%Both identities hold distributionally by the change of variables in
%the pairing with a smooth compactly supported test. In particular,
%$V\in H^1_{\rm loc}(\R;L^2(\T^d)^d)$ whenever $v$ and $D_nv$ are
%locally square-integrable. 
%We take the corresponding continuous
%$L^2$ representative for traces in $t$.

\begin{definition}\label{def:energy}
Let $\En_n$ denote  the space of  $v\in L^2_{\rm loc}(\R; L^2(\T^d))^d$ such that
$D_nv\in L^2(\Cyl)$, $D_n\cdot v=0$
distributionally, and $v=0$ a.e.  on $\Heps_n$.
Its norm is given by  $\norm v_{\En_n}=\norm{D_nv}_2$.
\end{definition}

\begin{lemma}\label{lem:anchor}
Let $n \in S^{d-1}$. Then for any  $v\in\En_n$,
\begin{equation}\label{eq:anchor}
 \norm v_{L^2(t<0)}+\norm{v(\cdot,0)}_{L^2(Y)}
 \leq C\norm{D_nv}_2\quad \text{ and } \quad 
 \norm v_{L^2(\Cyl_R)}\leq C_R\norm{D_nv}_2.
\end{equation}
Moreover,  $\En_n$ is a Hilbert space.
\end{lemma}

\begin{proof}

For almost every $a<-H_Y(n)$, \eqref{eq:intercept} gives
$v_a\in H^1(Y)^d$ with $v_a=0$ on $B$. Since $|n\cdot y|$ and
$|H_Y(n)|$ are bounded by $\sqrt d$, for $C_0>2\sqrt d+2$ we have
\[
 \int_{t<-C_0}|v|^2
 \le\int_{a<-H_Y(n)}\int_Y|v_a|^2\dd y\dd a
 \le C\int_\R\int_Y|\nabla_y v_a|^2\dd y\dd a
 =C\|D_nv\|_2^2
\]
by Poincar\'e's inequality. For $V$ in \eqref{eq:char},
$\|\partial_tV\|_2\le\|D_nv\|_2$. The $L^2(Y)$-valued fundamental
theorem of calculus, averaged over starting points in $(-C_0-1,-C_0)$,
gives
\begin{equation}\label{FT}
\aligned
\sup_{-C_0\le t \le R} \| V (t)\|_{L^2(Y)}
 & \le C (R+C_0)^{1/2}  \left\{
\| V \|_{L^2( (-C_0-1, -C_0) \times Y)}
+ \|\partial_t V \|_{L^2(\Cyl)} \right\}\\
&\le C(R+ C_0)^{1/2} \| D_n v\|_2.
\endaligned
\end{equation}
Translation preserves the $L^2(Y)$ norm, proving \eqref{eq:anchor}.
An energy-Cauchy sequence therefore converges in $L^2$ on every
strip, with directional gradients converging in $L^2(\Cyl)$.
Passing to distributions identifies the gradient and preserves
the divergence constraint. The limit still vanishes on $\Heps_n$,
which proves completeness.
\end{proof}

\begin{remark} \label{re-E}
For $v\in\En_n$ we also have $\|v(\cdot,t)\|_{L^2(Y)}\to0$
as $t\to-\infty$ and $\|v(\cdot,t)\|_{L^2(Y)}=o(\sqrt t)$ as
$t\to+\infty$.
Indeed, on $(-\infty,0)$, $V$ and $\partial_tV$ are both square
integrable. Applying the fundamental theorem on $(t-1,t)$ bounds
$\|V(t)\|_2$ by their norms on that interval, which tend to zero.
For $t>A>0$, use
$\|V(t)\|_2\le\|V(A)\|_2+\sqrt{t-A}\|\partial_tV\|_{L^2(t>A)}$.
Divide by $\sqrt t$ and let $t\to\infty$, then $A\to\infty$.
\end{remark}

%%%%%%%%%%%%%

% \subsection{The  lifted restriction  operator $\Res_n$}\label{subsec:restriction}

Choose $0<\delta<\dist(\overline B,\partial Y)/2$ so that
$B'=\{y:\dist(y,\overline B)<\delta\}$ is smooth, and set
$A=B'\setminus\overline B$. For solenoidal $w\in H^1(B)^d$
we construct a linear lifting satisfying
\begin{equation}\label{eq:lifting}
\aligned
   \Lift w=w\  \ \hbox{in }B, \qquad  \diver\Lift w=0 \quad \text{ in } Y ,  \\
 \supp\Lift w\subset\overline {B'}\quad \text{ and } \quad
 \norm{\Lift w}_{H^1(Y)}\leq C\norm w_{H^1(B)}.
 \endaligned
\end{equation}
Solve the homogeneous Stokes system in $A$ with boundary datum
$g=w$ on $\partial B$ and $g=0$ on $\partial B'$. The compatibility
condition holds since
$\int_{\partial A}g\cdot\nu_A=-\int_B\diver w=0$.
The resulting velocity $\widetilde w$ satisfies
\begin{equation}\label{est-L}
\| \widetilde{w}\|_{H^1(A)} \le C \| g \|_{H^{1/2}(\partial A)}
\le C \| w \|_{H^1(B)}.
\end{equation}
Gluing $\widetilde w$ to $w$ in $B$ and zero outside $B'$ proves
\eqref{eq:lifting}. For smooth data we also use the Dirichlet estimate
for $p>d$,
\begin{equation}\label{est-L1}
 \|\widetilde{w}\|_{W^{2,p}(A)}\le C_{B,p}\,
          \|g\|_{W^{2-1/p,p}(\partial A)} .
\end{equation}
The trace norm on the right is bounded by the $C^{1,\alpha}$ norm of $w$,
when $1-1/p<\alpha<1$. Sobolev embedding then controls $\widetilde{w}$
and its first derivatives up to the boundary of $A$. The gradient of the
glued field may jump at $\partial B$ and $\partial B'$. For the
divergence inverse and Dirichlet estimates, we refer the reader to
\cite[Chapters III--IV]{Galdi11}.

 For $w\in H^1(Y)^d$ with $\text{div } w=0$ in $Y$, define
\begin{equation}\label{RY}
 R_Yw=w-\Lift(w|_B).
\end{equation}
It preserves the divergence, vanishes on $B$, and leaves a neighborhood
of every face of $Y$ unchanged.
For a vector  field $v$ in $\Cyl$ with  $D_n \cdot v=0$,
 define the lifted restriction  $\Res_n v$ by
\begin{equation}\label{eq:Rn}
 (\Res_n v)_a=
 \begin{cases}
 R_Yv_a,& a<-H_Y(n),\\
 v_a,&a\geq-H_Y(n).
 \end{cases}
\end{equation}
The correction $\Res_n v-v $ is supported in $\overline{B'}$ and in $t<0$.
Periodicity in $y$ across cell faces is preserved. 

\begin{lemma}\label{lem:restrict}
Let $X_n$ consist of locally square-integrable fields  $v$ in $\Cyl$
such that  $D_n \cdot v=0$ and 
$$
\norm v_{X_n}:=\norm{D_nv}_{L^2(\Cyl)}+\norm v_{L^2(t<0)}< \infty.
$$
Then $\Res_n:X_n\to\En_n$ is bounded
uniformly in $n$, is the identity on $\En_n$, and
\begin{equation}\label{eq:Rbound}
 \norm{\Res_nv-v}_{L^2(\Cyl)}
 +\norm{D_n(\Res_nv-v)}_{L^2(\Cyl)}
 \leq C\norm v_{X_n}.
\end{equation}
For every  smooth skew tensor $\Psi$ in $\Cyl$ with compact support, put $\psi_{n,i}=D_{n,k}\Psi_{ki}$ and
$\phi_n=\Res_n\psi_n$. Then $\psi_n$ and $\phi_n$ have compact supports,
and
\begin{equation}\label{eq:fixedprofile}
 \norm{\phi_n-\phi_\nu}_2+
 \norm{D_n\phi_n-D_\nu\phi_\nu}_2
 \leq C_\Psi |n-\nu|^{1/2}.
\end{equation}
\end{lemma}

\begin{proof}

In \eqref{eq:intercept}, $D_n$ differentiates at fixed $a$.
The indicator of $a<-H_Y(n)$ therefore contributes no derivative,
and the correction vanishes near each cell face. Since the selected
slices over $B$ lie in $t<0$,
\[
 \int_{a<-H_Y(n)}\|v_a\|_{H^1(B)}^2\dd a
 \le \|v\|_{L^2(t<0)}^2+\|D_nv\|_{L^2(\Cyl)}^2.
\]
Integrating \eqref{eq:lifting} gives \eqref{eq:Rbound}.
The restriction preserves divergence and vanishes on $\Heps_n$.
It fixes $\En_n$ because the lifting input then vanishes.

For \eqref{eq:fixedprofile}, first observe that
\begin{equation}\label{eq:selectorband}
 |H_Y(n)-H_Y(\nu)|+\sup_{y\in Y}|h_n(y)-h_\nu(y)|
 \leq C|n-\nu|.
\end{equation}
At $(y,t)$ with $t<h_n(y)$, the lifting acts on the slice
$z\mapsto\psi_n(z,t+n\cdot(z-y))$ restricted to $B$. All heights
used differ from $t$ by at most $\sqrt d$, so the supports lie in a
common strip. The slices for $n$ and $\nu$ differ in $C^2(\overline B)$
by at most $C_\Psi|n-\nu|$. Where both cells are selected,
\eqref{est-L1} and Sobolev embedding give this bound for the difference
of the liftings and their first spatial derivatives in $A$.
By \eqref{eq:intercept} these derivatives are precisely the directional
derivatives at the respective intercepts. Both restricted fields
vanish inside $B$. Where neither lifting acts, smoothness gives the
same bound directly.

Where the selections differ, the fields and their directional
gradients are bounded by $C_\Psi$. This set has measure $O(|n-\nu|)$
by \eqref{eq:selectorband}. Integrating the squared bounds on the
two regions proves \eqref{eq:fixedprofile}.
\end{proof}

%%%%%%%%%%%%%%%

\section{Density of solenoidal tests}\label{sec:density}

We construct a single countable family of tests for all normals.
Repeated indices are summed.

\begin{proposition}\label{prop:density}
For every $n\in S^{d-1}$, the fields
\begin{equation}\label{eq:denseclass}
 \Res_n(D_{n,k}\Psi_{ki})_{i=1}^d, \quad \text{ where }
 \Psi_{ki}=-\Psi_{ik},\quad
 \Psi\in C^\infty(\T^d\times\R),\quad \supp_t\Psi\Subset\R,
\end{equation}
are dense in $\En_n$. Moreover, there exists a
 countable family of real skew tensors $\Psi$ such that the fields in  \eqref{eq:denseclass} are
 dense in $\En_n$ for all $n$.
\end{proposition}

\begin{proof}

We first approximate $v\in X_n$ by divergences of skew tensors.
Fourier truncation in $y$ commutes with $D_n$ and preserves the
divergence constraint. By Parseval it converges in $X_n$, hence also
in $L^2(t<R)$ by the argument of \eqref{FT}. It suffices to treat
one mode $v_m(t)e^{2\pi i m\cdot y}$.
Put $\kappa_m=(I-n\otimes n)m$ and
$\widetilde v_m(t)=e^{2\pi i(m\cdot n)t}v_m(t)$.
Orthogonality of $\kappa_m$ and $n$ gives
\begin{equation}\label{eq:modeenergy}
 \int_\R |(2\pi i m+n\partial_t)v_m|^2
 =\int_\R\bigl(|\widetilde v'_m|^2+
                    4\pi^2|\kappa_m|^2|\widetilde v_m|^2\bigr).
\end{equation}
If $\kappa_m\ne0$, write
$\lambda=2\pi|\kappa_m|$, $\tau=\kappa_m/|\kappa_m|$, and
$\widetilde v_m=w n+a\tau+z$ with $z\perp n,\tau$.
The solenoidal condition  $D_n \cdot \{ v_m (t) e^{2\pi i m \cdot y}\}=0$ is equivalent to 
$w'+i\lambda a=0$, which gives
\begin{equation}\label{sol}
  a=i\lambda^{-1}w'.
\end{equation} 
It follows by \eqref{eq:modeenergy} and \eqref{sol} that 
 $w\in H^2(\R)$ and $z\in H^1(\R)$.
Approximate them in those norms by compactly supported smooth
functions and define $a$ by \eqref{sol}. Undo the gauge $e^{2\pi i (m\cdot n ) t}$.
The resulting mode $\psi$ is smooth, compactly supported, and
solenoidal. It has a compact skew potential
\begin{equation}\label{eq:nonrespot}
 \Psi_{kj}=\frac{\tau_k\psi_j-\tau_j\psi_k}
                    {2\pi i|\kappa_m|}.
\end{equation}
Indeed, $\tau\cdot D_n=2\pi i|\kappa_m|$ on this mode and
$D_n\cdot\psi=0$.

If $\kappa_m=0$, write the field in the form 
\[
 v(y,t)=e^{2\pi i[m\cdot y-(m\cdot n)t]}w(t).
\]
The exponential is annihilated by $D_n$, so 
\begin{equation}\label{norm}
 \| v \|_{X_n}= \norm{w'}_{L^2(\R)}+\norm w_{L^2(-\infty,0)}.
 \end{equation}
Since $(n\cdot w)'=0$ and $w\in L^2(-\infty,0)$, $w$ is tangential.
To approximate $w$ in \eqref{norm}, use the usual $H^1$ cutoff at
$-\infty$. At $+\infty$ the argument of Remark~\ref{re-E} gives
$|w(t)|=o(\sqrt t)$. For a cutoff on $[R,2R]$ with derivative bounded
by $C/R$, the squared derivative error is at most
\[
 C\int_R^\infty|w'|^2+C R^{-2}\int_R^{2R}|w|^2=o(1).
\]
Mollification now gives smooth compactly supported tangential fields.

For such an approximant $w$, put $I=\int_\R w$ and choose
$\zeta\in C_c^\infty(0,1)$ with $\int\zeta=1$. For $A>0$ beyond
the support of $w$, the field
$\widetilde w=w-I L^{-1}\zeta((t-A)/L)$ has integral zero, agrees
with $w$ on $t<0$ and satisfies
$\|w'-\widetilde w'\|_2=|I|L^{-3/2}\|\zeta'\|_2\to0$.
Thus $F(t)=\int_{-\infty}^t\widetilde w(s)\dd s$ is compactly
supported and tangential. A skew potential is
\begin{equation}\label{eq:respot}
 \Psi_{ki}(y,t)=e^{2\pi i[m\cdot y-(m\cdot n)t]}
                   (n_kF_i(t)-n_iF_k(t)).
\end{equation}
Its $D_n$-divergence is precisely $e^{2\pi i [ m \cdot y- (m\cdot n) t]} \widetilde{w} (t)$.
Taking conjugate pairs gives real approximants.

For $v\in\En_n$, apply $\Res_n$ to the approximants.
Lemma~\ref{lem:restrict} gives convergence in $\En_n$ since
$\Res_n v=v$.
For each positive integer $N$, take a countable $C^2$-dense
subset of the smooth real skew tensors supported in
$\T^d\times[-N,N]$. Such a subset exists by separability of
$C^2$ on the compact strip. For tensors with this common support,
$\|(D_{n,k}\Psi_{ki})_i\|_{X_n}\le C_N\|\Psi\|_{C^2}$
uniformly in $n$. By Lemma~\ref{lem:restrict}, the union of these
countable subsets gives the desired family.
\end{proof}

%%%%%%%%%%%%%%

\section{The variational infiltration problem}\label{sec:frozen}

% \subsection{A solenoidal reference}
The zero extension of $W^j$ from \eqref{eq:cell} is solenoidal
by its no-slip trace. Thus $W^j-K^j$, with $K^j=Ke_j$, has zero
divergence and mean. We use periodic skew potentials satisfying
\begin{equation}\label{eq:potential}
 \partial_{y_k}\Phi_{ki}^j=W_i^j-K_{ij}\qquad \text{ and } \qquad
 \Phi_{ki}^j=-\Phi_{ik}^j.
\end{equation}
To construct them, solve $\Delta F_i^j=W_i^j-K_{ij}$ in $\T^d$ with zero
mean and set $\Phi_{ki}^j=\partial_kF_i^j-\partial_iF_k^j$.
The equation for $\diver F^j$ makes it a zero-mean harmonic
function, hence zero. This verifies \eqref{eq:potential}.
Periodic identification removes the faces of $Y$ as boundaries.
Smooth-boundary Stokes regularity  gives the boundedness of
$W,\nabla W,\pi$ up to $\partial B$. The trace of $W$ is zero, so
its zero extension is in $W^{1,\infty}(\T^d)$. Periodic Poisson
regularity applied to $W-K$ gives
$\Phi\in W^{2,p}$ for every finite $p$. In  particular, 
$\Phi\in C^{1,\alpha}$ for every $\alpha\in (0, 1)$.

Fix $L>4\sqrt d+4$ and $\chi\in C^\infty(\R)$ with
$\chi=1$ on $(-\infty,-2L)$ and $\chi=0$ on $(-L,\infty)$. For $\xi \in \R^d$, 
define
\begin{equation}\label{eq:q}
 q^{\rm raw}_{n,\xi,i}
 =K_{ij}\xi_j+D_{n,k}(\chi(t)\Phi_{ki}^j(y)\xi_j)
 \qquad  \text{ and } \qquad
 q_{n,\xi}=\Res_nq^{\rm raw}_{n,\xi},
\end{equation}
where $\Res_n$ is given by \eqref{eq:Rn}. Skew symmetry gives
$D_n\cdot q^{\rm raw}_{n,\xi}=0$. We apply the restriction on each
retained intercept $a<-H_Y(n)$. If $a<-2L-\sqrt d$, then
$q^{\rm raw}_{n,\xi}(z,a+n\cdot z)=W(z)\xi$ throughout $Y$,
so the lifting input on $B$ is zero. On the remaining retained
intercepts the input has $H^1(B)$ norm at most $C|\xi|$, by
\eqref{eq:potential} and the bounds on $W,\Phi$. Integration of
\eqref{eq:lifting} over this bounded interval controls the correction
and its directional gradient in $L^2(\Cyl)$. Consequently,
\begin{equation}\label{eq:qproperties}
 D_n\cdot q_{n,\xi}=0,\quad q_{n,\xi}=0\text{ on }\Heps_n,\quad
 q_{n,\xi}=W\xi\  \text{ for } t<-C_L,
 \quad q_{n,\xi}=K\xi\  \text{ for } t>0.
\end{equation}
For a fixed $R_0$ independent of $n,\xi$,
\begin{equation}\label{eq:qbound}
 \supp D_n(q_{n,\xi}-\chi W\xi)\subset\Cyl_{R_0}\qquad
 \text{ and } \qquad 
 \norm{D_n(q_{n,\xi}-\chi W\xi)}_2\leq C|\xi|.
\end{equation}

%%%%%%%%%%%%%%%

%\subsection{Localized residual and existence}

Set $\pi_\xi=\pi^j\xi_j$ and
$$
M_\xi=\nabla_y(W\xi)-\pi_\xi I \quad \text{ in } Y_f=Y \setminus \overline{B}.
$$
When undifferentiated in an integral, this stress is extended
by zero through $B$. For  $v\in \En_n$, define
\begin{align}
 \Fcal_{n,\xi}(v)
 ={}&\int_{t<0}(1-\chi)\xi\cdot v
       +\int_\Cyl\chi'M_\xi:(v\otimes n)\notag\\
    &-\int_\Cyl\chi'(W\xi\otimes n):D_nv
       -\int_\Cyl D_n(q_{n,\xi}-\chi W\xi):D_nv.
                                                        \label{eq:load}
\end{align}
All coefficients are supported in a fixed strip. Thus
\begin{equation}\label{eq:loadbound}
 |\Fcal_{n,\xi}(v)|\leq C|\xi|\norm{D_nv}_2.
\end{equation}
For compactly supported admissible $v$,  this agrees with
\begin{equation}\label{eq:formalres}
 \Fcal_{n,\xi}(v)=\int_{t<0}\xi\cdot v-\int_\Cyl D_nq_{n,\xi}:D_nv.
\end{equation}
Indeed, $w(y)=\int_\R\chi(t)v(y,t)\dd t$ is an admissible cell test.
It is periodic with $\partial_{y_k}w=\int_\R D_{n,k}(\chi v)\dd t\in L^2(Y)$
and vanishes in $B$ since $\chi$ is supported in the fully perforated
region. Using $D_n\cdot(\chi v)=\chi'n\cdot v$ in \eqref{eq:cell} gives
\[
 \int\chi\xi\cdot v
 =\int\chi\nabla W\xi:D_nv+\int\chi'M_\xi:(v\otimes n).
\]
By expanding $D_n(\chi W\xi)$ in  \eqref{eq:load}, this 
 yields \eqref{eq:formalres}.

\begin{proposition}\label{prop:layer}
For every $n\in S^{d-1}$ and $\xi\in \R^d$, 
 there is a unique $\beta_{n,\xi}\in\En_n$ such that
\begin{equation}\label{eq:layerweak}
 \int_\Cyl D_n\beta_{n,\xi}:D_n\phi=\Fcal_{n,\xi}(\phi)
                 \qquad \text{ for any } \phi\in\En_n.
\end{equation}
It is linear in $\xi$ and satisfies
\begin{equation}\label{eq:betabound}
 \norm{D_n\beta_{n,\xi}}_2+
 \norm{\beta_{n,\xi}}_{L^2(t<0)}+
 \norm{\beta_{n,\xi}(\cdot,0)}_2\leq C|\xi|.
\end{equation}
The full velocity $\mathcal U_{n,\xi}=q_{n,\xi}+\beta_{n,\xi}$
is independent of the auxiliary cutoff $\chi$ and of the collar
$B^\prime$ used to define $R_Y$.
\end{proposition}

\begin{proof}

Lemma~\ref{lem:anchor} and \eqref{eq:loadbound} give the
Lax--Milgram solution and the estimate \eqref{eq:betabound}. Linearity
in $\xi$ follows from linearity of the load and uniqueness.
Two different $q_{n, \xi}$  with the same asymptotic states differ by an
element $r\in\En_n$, supported in a strip. Their residuals differ
by $-\int D_nr:D_n\phi$, first on the dense class
\eqref{eq:denseclass} by \eqref{eq:formalres}, and then on all
of $\En_n$. The two full velocities therefore differ by an
energy solution of the homogeneous equation, which vanishes by uniqueness.
\end{proof}

%%%%%%%%%%%%

 %\subsection{The infiltration matrix $\Mat (n)$}

Define, for $n\in S^{d-1}$ and $\xi \in \R^d$,
\begin{equation}\label{eq:Tdef}
 \Mat(n)\xi=K\xi+\int_Y\beta_{n,\xi}(y,0)\dd y.
\end{equation}
For any $v\in\En_n$, periodicity and $D_n\cdot v=0$ give
\[
 c'(t)=\int_Y(D_nv)n\dd y \qquad \text{ and } \qquad n\cdot c'(t)=0, \qquad \text{ where }
   c(t)=\int_Yv(y,t)\dd y.
\]
Hence $c\in H^1_{\rm loc}(\R)^d$, $c'\in L^2(\R)^d$ and $n\cdot c=0$, where
the last assertion follows from the fact $c\in L^2(-\infty,0)^d$.
For $v=\beta_{n,\xi}$, test \eqref{eq:layerweak} with $a\eta(t)$,
where $a\perp n$ and $\eta\in C_c^\infty(0,\infty)$. The load
vanishes, so $\int_0^\infty c'\cdot a\,\eta'=0$. Thus $c'$ is
constant on $(0,\infty)$ and square integrability forces it to
vanish. We conclude that
\begin{equation}\label{eq:stripaverage}
 \Mat(n)\xi=K\xi+\int_0^1\int_Y\beta_{n,\xi}(y,t)\dd y\dd t \qquad \text{ and } 
 \qquad n\cdot\Mat(n)\xi=n\cdot K\xi.
\end{equation}

\begin{proposition}\label{prop:tails}
For every $n\in S^{d-1}$ and $\xi \in \R^d$,
$\norm{\mathcal U_{n,\xi}(\cdot,t)-W\xi}_{L^2(Y)}\to0$
as $t\to-\infty$. If $n$ is nonresonant, then
$\norm{\mathcal U_{n,\xi}(\cdot,t)-\Mat(n)\xi}_{L^2(Y)}\to0$
as $t\to+\infty$.
\end{proposition}

\begin{proof}

For $t$ sufficiently negative, $\mathcal U_{n,\xi}-W\xi=\beta_{n,\xi}$.
The first limit follows from Remark~\ref{re-E}.

%In the
%characteristic coordinates \eqref{eq:char}, both $\beta$ and
%ts $t$ derivative belong to $L^2$ there. An
%$H^1((-\infty,-C_L);L^2(Y))$ function tends to zero in norm at
%$-\infty$: use absolute continuity of its squared norm and
%the vanishing integrals of the function and derivative on tails.

For $t>0$, write $V(\theta,t)=\mathcal U_{n,\xi}(\theta+tn,t)$
as in \eqref{eq:char}. On Fourier mode $m$ in $\theta$, $D_n$ acts
as $i\eta+n\partial_t$, with $\eta=2\pi(I-n\otimes n)m$.
Write $\lambda=|\eta|$ and use subscripts $n$ and $\tan$ for the
normal component and tangential projection. In particular,
$i\eta\cdot V_{m,\tan}+V'_{m,n}=0$.

By \eqref{eq:formalres} and \eqref{eq:layerweak}, the equation for
$\mathcal U_{n,\xi}$ is homogeneous on the positive half-cylinder.
Testing with $e^{2\pi i m\cdot(y-tn)}\psi(t)$ in the complexified pairing gives
\[
 \int_0^\infty (V_m'\cdot\overline{\psi'}+
                   \lambda^2 V_m\cdot\overline\psi)\dd t=0
\]
for $\psi\in C_c^\infty((0,\infty);\mathbb C^d)$ satisfying
$i\eta\cdot\psi+\psi_n'=0$. For $\lambda>0$, put $\tau=\eta/\lambda$,
$F=-V_m''+\lambda^2V_m$ and $F_\tau=\tau\cdot F$. For
$\varphi\in C_c^\infty(0,\infty)$, testing with $z\varphi$ for
$z\perp n,\tau$ gives $F_{\tan}=\tau F_\tau$. Testing with
$n\varphi+i\lambda^{-1}\tau\varphi'$ gives
$F_n+i\lambda^{-1}F_\tau'=0$ in distributions.
Hence $p_m=i\lambda^{-1}F_\tau$ satisfies
\begin{equation}\label{t-4}
 -V_m''+\lambda^2 V_m+(i\eta+n\partial_t)p_m=0,\qquad
 i\eta\cdot V_{m,\tan}+V'_{m,n}=0.
\end{equation}
Taking the mode divergence gives $p_m''-\lambda^2p_m=0$ and thus
$(\partial_t^2-\lambda^2)^2V_m=0$. Finite energy excludes the
growing solutions, so $V_m=e^{-\lambda t}(a+bt)$ with $a=V_m(0)$.
Then $F=2\lambda b e^{-\lambda t}$ and $p_m=p_*e^{-\lambda t}$.
The momentum equation gives $p_*=2b_n$ and
$b_{\tan}=-i\lambda^{-1}\eta b_n$. Using the divergence equation
at $t=0$ gives
\begin{equation}\label{eq:freemode}
 b_n=\lambda a_n-i\eta\cdot a_{\tan}\quad \text{ and } \quad
 b_{\tan}=-i\eta a_n-\lambda^{-1}\eta(\eta\cdot a_{\tan}).
\end{equation}
Consequently $|b|\le2\lambda|a|$ and
$|V_m(t)|\le(1+2\lambda t)e^{-\lambda t}|V_m(0)|$.
For nonresonant $n$, all nonzero modes have $\lambda>0$ and decay.
The zero mode equals $\Mat(n)\xi$ by \eqref{eq:stripaverage}.
Since the trace belongs to $L^2(Y)^d$, Parseval Theorem and dominated
convergence give the second limit.
\end{proof}

%%%%%%%%%%%%%%

\section{Continuity of the infiltration matrix}\label{sec:continuity}

To prove Theorem~\ref{thm:normal}, write the load \eqref{eq:load} as
\begin{equation}\label{eq:loadcoeff}
 \Fcal_{n,\xi}(v)=\int_{\Cyl_{R_0}}
          \big(f_{n,\xi}\cdot v+A_{n,\xi}:D_nv\big),
\end{equation}
where
\[
 f_{n,\xi}=\ind_{t<0}(1-\chi)\xi+\chi'M_\xi n\qquad \text{ and } \qquad
 A_{n,\xi}=\chi\nabla_y(W\xi)-D_nq_{n,\xi}.
\]

\begin{lemma}\label{lem:loadcont}
Fix $\xi\in \R^d$.
Suppose  $n_j\to n$. Then 
$f_{n_j,\xi}\to f_{n,\xi}$ and $A_{n_j,\xi}\to A_{n,\xi}$
strongly in $L^2(\Cyl_{R_0})$.
\end{lemma}

\begin{proof}

Only the cell restriction in $D_nq_{n,\xi}$ requires attention.
Indeed, $f_{n,\xi}$ and $\chi\nabla_y(W\xi)$ are continuous in $n$ in
$L^2(\Cyl_{R_0})$, as are the raw field
\[
 (q^{\rm raw}_{n,\xi})_i=(K\xi)_i+\chi((W-K)\xi)_i+
                       \chi'n_k\Phi_{ki}^j\xi_j
\]
and its directional gradient. The lifting input $w_{n,a}$ on $B$ has components
\begin{equation}\label{eq:qinput}
 (w_{n,a})_i(z)=
 (1-\chi(a+n\cdot z))(K\xi)_i+
 \chi'(a+n\cdot z)n_k\Phi_{ki}^j(z)\xi_j.
\end{equation}
This field is solenoidal on $B$ by
\eqref{eq:intercept} and depends continuously on $(n,a)$ in $H^1(B)^d$.
Let
\[
 E_n(y,a)=\ind_{a<-H_Y(n)}(\Lift w_{n,a})(y).
\]
These fields are supported in a common bounded $a$-interval.
For every $a\ne-H_Y(n)$ the selector for $n_j$ is eventually the
selector for $n$. The boundedness of $\Lift$ and dominated convergence
therefore give $E_{n_j}\to E_n$ in $L^2(\R_a;H^1(Y)^d)$.

To return to the fixed cylinder, let
$(S_n F)(y,t)=F(y,t-n\cdot y)$ on $Y\times\R$. The maps $S_n$
are isometries of $L^2(Y\times\R)$ and $S_{n_j}F\to S_nF$ in $L^2$
for every fixed $F$. The latter follows first for smooth compactly
supported $F$ and then by a density argument. In these coordinates the restriction
correction is $-S_nE_n$ and its directional gradient is
$-S_n\nabla_y E_n$ by \eqref{eq:intercept}. The lifting vanishes near
the cell faces, so these identities also hold on the periodic
cylinder. Applying the isometries to the preceding convergence proves
the asserted strong convergence of $A_{n_j,\xi}$.
\end{proof}

%%%%%%%%%%%%%

 % \subsection{Compactness, identification, and energy equality}

\begin{lemma}\label{lem:layer-continuity}
Let $n_j\to n$. Suppose $(f_j,A_j)\to(f,A)$ strongly in $L^2$ on a
fixed strip, with all coefficients zero outside it. Let $v_j\in\En_{n_j}$
solve
\[
 \int_\Cyl D_{n_j}v_j:D_{n_j}\phi
 =\int_\Cyl(f_j\cdot\phi+A_j:D_{n_j}\phi)
 \qquad(\phi\in\En_{n_j}).
\]
If $v$ solves the limiting problem, then $v_j\weak v$ in $L^2(\Cyl_R)^d$
for every $R>0$ and $D_{n_j}v_j\to D_nv$ strongly in $L^2(\Cyl)^{d\times d}$.
\end{lemma}

\begin{proof}
Lemma~\ref{lem:anchor} and the Lax--Milgram theorem give unique solutions with
uniform energy bounds. Along a diagonal subsequence $v_j\weak w$
on every strip and on $t<0$, while $D_{n_j}v_j\weak Q$ in $L^2(\Cyl)$.
Testing against smooth compactly supported tensors identifies $Q=D_nw$
since $D_{n_j}$ converges to $D_n$ on the tests. Also $\operatorname{tr}Q=0$.
Every compact subset of the interior of $\Heps_n$ lies in $\Heps_{n_j}$
eventually by \eqref{eq:selectorband}. Hence $w=0$ on $\Heps_n$ and
$w\in\En_n$.

For a fixed skew tensor $\Psi$ in \eqref{eq:denseclass}, use
$\phi_j=\Res_{n_j}(D_{n_j,k}\Psi_{ki})_i$.
Lemma~\ref{lem:restrict} gives strong convergence of these tests and
their directional gradients on a common strip. Passing to the limit
and using Proposition~\ref{prop:density} gives the limiting equation
for $w$. Uniqueness gives $w=v$ and weak convergence of the full sequence.
Testing with $v_j$ now yields
\[
 \lim_j\|D_{n_j}v_j\|_2^2
 =\lim_j\int_\Cyl(f_j\cdot v_j+A_j:D_{n_j}v_j)
 =\int_\Cyl(f\cdot v+A:D_nv)=\|D_nv\|_2^2,
\]
which proves strong convergence.
\end{proof}

\begin{proof}[Proof of Theorem~\ref{thm:normal}]
Apply Lemmas~\ref{lem:loadcont} and~\ref{lem:layer-continuity} to
$\beta_{n_j,\xi}$. By \eqref{eq:stripaverage}, weak convergence on
$0<t<1$ gives $\Mat(n_j)\xi\to\Mat(n)\xi$ for each $\xi$.
The flux identity is the second equality in \eqref{eq:stripaverage}.
%Since
%\[
 %(n\otimes n)\Mat(n)=(n\otimes n)K,\qquad
 %\norm{n\otimes n-\nu\otimes\nu}\leq2|n-\nu|,
%\]
%we obtain \eqref{eq:normalLip}. 
\end{proof}
% It also shows that $\Mat$ is the
%unique continuous extension of its values on the dense set
%of nonresonant normals.

Note that if $G$ is continuous on $\Gamma$, then so is
$s\mapsto\Mat(n(s))G(s)$. Indeed,
\[
 |\Mat(n(s))G(s)-\Mat(n(s'))G(s')|
 \leq C|G(s)-G(s')|+\omega(|n(s)-n(s')|)\norm G_\infty, 
\]
where $\omega$ is the modulus of continuity of $\Mat$ in operator norm
on $S^{d-1}$.

%%%%%%%%%%

\section{Interface correctors}\label{sec:global}

For $\gamma=2$ we write $u_\eps=A_\eps+B_\eps+r_\eps$.
The solenoidal field $A_\eps$ matches the cell flow to a Stokes
solution in $D$. We separate the remaining forcing into an interface
term, which generates $B_\eps$, and a bulk term, which generates
$r_\eps$. Set
$$
\Veps=\{v\in H^1_0(\Omega_\eps)^d:\diver v=0\} \qquad \text{ and }\qquad 
a_\eps(v,w)=\int_{\Omega_\eps}\nabla v:\nabla w.
$$

%%%%%%%%%%%%%

\subsection{The  Dirichlet Stokes map}

\begin{lemma}\label{lem:pore}
For sufficiently small $\eps>0$ and  $w\in H^1(P_\eps)$ with zero trace on the retained obstacle boundaries,
\begin{equation}\label{eq:pore}
 \norm w_{L^2(P_\eps)}\leq C\eps\norm{\nabla w}_{L^2(P_\eps)}
 \quad \text{ and } \quad
 \qquad
 \norm w_{L^2(\Gamma)}\leq C\sqrt\eps
                          \norm{\nabla w}_{L^2(P_\eps)}.
\end{equation}
\end{lemma}

Lemma \ref{lem:pore} is well known; see e.g.
\cite[Lemma~2.2 and the estimate following (6.26)]{Shen22}.

For $g\in H^{1/2}(\Gamma)^d$ with $\int_\Gamma g\cdot n\dd\sigma=0$,
let $\Sop(g)$ denote the $H^1(D)^d$ velocity solving the homogeneous
Stokes system with trace $g$ on $\Gamma$ and zero on $\partial\Omega$.
For a velocity $v$ in $D$, let $v^*(y)$ be the supremum of $|v(x)|$ over
$x\in D$ with $|x-y|<2\dist(x,\partial D)$, for $y\in\partial D$.

\begin{lemma}\label{lem:stokes-dirichlet}
The operator $\Sop$ extends to data $g\in H^{-1/2}(\Gamma)^d$ with
$\langle g,n\rangle_\Gamma=0$, and
\begin{equation}\label{eq:Sbound}
 \|\Sop(g)\|_{L^2(D)}\le C\|g\|_{H^{-1/2}(\Gamma)} .
\end{equation}
For compatible $g\in L^2(\Gamma)^d$, $\Sop(g)$ is the unique homogeneous
Stokes velocity $v$ with $v^*\in L^2(\partial D)$ whose nontangential
limits equal $g$ on $\Gamma$ and zero on $\partial\Omega$ almost everywhere.
It satisfies
\begin{equation}\label{eq:Sbound-1}
 \|(\Sop(g))^*\|_{L^2(\partial D)}+
 \|\Sop(g)\|_{H^{1/2}(D)}\le C\|g\|_{L^2(\Gamma)} .
\end{equation}
In particular, the map
\begin{equation}\label{eq:Scompact}
 \Sop:\Big\{g\in L^2(\Gamma)^d:\int_\Gamma g\cdot n\dd\sigma=0\Big\}
              \longrightarrow L^2(D)^d
 \quad\text{is compact}.
\end{equation}
For compatible $g\in C(\Gamma)^d$, $\Sop(g)$ belongs to
$C(\overline D)^d$ and satisfies
$\|\Sop(g)\|_{C(\overline D)}\le C\|g\|_{C(\Gamma)}$.
\end{lemma}

\begin{proof}
For $F\in L^2(D)^d$, let $(z_F,q_F)$ solve
$-\Delta z_F+\nabla q_F=F$, $\diver z_F=0$ in $D$, with
$z_F=0$ on $\partial D$ and $\int_Dq_F=0$. Smooth-domain Stokes
regularity \cite{Galdi11} gives
\begin{equation}\label{H2}
 \|z_F\|_{H^2(D)}+\|q_F\|_{H^1(D)}\le C\|F\|_{L^2(D)} .
\end{equation}
Consequently, the traction
$t_F=(\nabla z_F-q_F I)\nu_D|_\Gamma$, with $\nu_D$ the outward
normal to $D$, satisfies $\|t_F\|_{H^{1/2}(\Gamma)}\le C\|F\|_{L^2(D)}$.
For smooth compatible $g$, integration by parts gives
\[
 \int_D \Sop(g)\cdot F=-\langle g,t_F\rangle_\Gamma .
\]
By duality this gives \eqref{eq:Sbound}. The projection
$\mathcal P g=g-|\Gamma|^{-1}\langle g,n\rangle_\Gamma n$
preserves smoothness and is bounded on $H^s(\Gamma)^d$ for
$-1/2\le s\le1/2$. Thus smooth compatible data are dense in the
zero-flux subspace and $\Sop$ extends by continuity.
The compact embedding $L^2(\Gamma)^d\hookrightarrow H^{-1/2}(\Gamma)^d$
gives \eqref{eq:Scompact}.

Extend $g\in L^2(\Gamma)^d$ by zero on $\partial\Omega$. 
%The outward normal to $D$ on $\Gamma$ is $-n$, so the extension has zero total flux.
Fabes, Kenig and Verchota proved the $L^2$ nontangential-maximal-function 
estimate for Lipschitz domains with connected boundary in $d\ge3$
\cite{FKV88}. The result for arbitrary bounded Lipschitz domains in
$d\ge2$ \cite{MW12} applies to $D$ and gives a unique
velocity $v$ attaining the extended data nontangentially, with
$\|v^*\|_{L^2(\partial D)}\le C\|g\|_{L^2(\Gamma)}$.
Choose smooth compatible $g_j\to g$ in $L^2(\Gamma)^d$. The same
estimate gives $\|(\Sop(g_j)-v)^*\|_{L^2(\partial D)}\to0$. In
particular $\Sop(g_j)(x)\to v(x)$ for each $x\in D$. %, since the
%set of $y\in\partial D$ with $|x-y|<2\dist(x,\partial D)$ contains
%a relatively open neighborhood of a nearest boundary point.
By \eqref{eq:Sbound}, $\Sop(g_j)\to\Sop(g)$ in $L^2(D)^d$,
so $v=\Sop(g)$.

For $H^{1/2}$ data, a solenoidal $H^1(D)$ lifting and the energy
estimate give $\|\Sop(g)\|_{H^1(D)}\le C\|g\|_{H^{1/2}(\Gamma)}$.
Since $\mathcal P$ is bounded on both endpoint spaces, interpolation
with \eqref{eq:Sbound} yields the $H^{1/2}(D)$ estimate in
\eqref{eq:Sbound-1}. In $d\ge3$, Brown and Shen \cite{BS95} established this Sobolev
estimate for Lipschitz domains. % and give its area integral justification
%\cite[Theorem~2.2 and Appendix~A]{BS95}.

For continuous compatible $g$, apply $\mathcal P$ to smooth uniform
approximations to obtain compatible $g_j\to g$. The maximum modulus
estimate gives
$\|\Sop(g_j)-\Sop(g_k)\|_{C(\overline D)}\le C\|g_j-g_k\|_{C(\Gamma)}$
by \cite[Theorem~2.1]{MR94} for $d=2$ and the constant-coefficient
case of \cite[Theorem~5.1 and Remark~5.2]{GuZhuge19} for $d\ge3$.
The uniform limit has the prescribed trace and equals $\Sop(g)$ by
\eqref{eq:Sbound}. The estimate passes to the limit.
\end{proof}

\subsection{A solenoidal reference field}
With $Z$ as in Remark~\ref{re-1.3}, set $Z_K=Z+\Sop(KG|_\Gamma)$.
Then $(Z_K,Q)$ solves
\begin{equation}\label{eq:Z}
 -\Delta Z_K+\nabla Q=f_f,\quad \diver Z_K=0\text{ in }D \quad \text{ and } \quad 
 Z_K=KG\text{ on }\Gamma,\quad Z_K=0\text{ on }\partial\Omega,
\end{equation}
where $\int_D Q=0$ and $G$ is given by \eqref{eq:Darcy}.
The compatibility condition follows from $\diver(KG)=0$ in $P$.
Smooth-domain Stokes regularity gives
$$
\norm{Z_K}_{H^2(D)}+\norm Q_{H^1(D)}
 \leq C\big(\|f_f\|_{L^2(D)}+\|KG\|_{H^{3/2}(\Gamma)}\big)
 \leq C\Ncal.
$$

%%%%%%%%%%%%%%%%

% \subsection{Exact solenoidal approximation}

Let $\rho$ be the signed distance to $\Gamma$, negative in $P$. With
$\chi$ as in Section~\ref{sec:frozen}, set $\chi_\eps=\chi(\rho/\eps)$
near $\Gamma$ and extend it by one deeper in $P$ and by zero in $D$.
%Although distance need not be
%smooth deep inside $P$, this extension is smooth there
%because it is constant. 
Define
\[
 V=\begin{cases}KG&\text{in }P,\\Z_K&\text{in }D.\end{cases}
\]
Matching traces and divergence lead to
$V\in H^1_0(\Omega)^d$ and $\diver V=0$ in $\Omega$.
Let
\begin{equation}\label{eq:araw}
 (a_\eps^{\rm raw})_i
 =\eps^2 V_i+\eps^3\partial_{x_k}
       \Big\{\chi_\eps(x)\Phi_{ki}^j(x/\eps)G_j(x)\Big\}.
\end{equation}
The second term is supported inside $P$ and is extended
by zero outside. Skew symmetry of $\Phi$ makes $a_\eps^{\rm raw}$  divergence-free.
 The expansion \eqref{eq:aexp} below, the regularity
of $W$ and $\Phi$ after \eqref{eq:potential}, and \eqref{eq:data}
give $a_\eps^{\rm raw}\in H^1_0(\Omega)^d$. In particular, it is
solenoidal on the whole of each retained cell, including its solid.
In each retained cell apply the rescaled operator
$R_Y$ in \eqref{RY}. Denote this
physical restriction by $R_\eps$ and put
\begin{equation}\label{eq:A}
 A_\eps=R_\eps a_\eps^{\rm raw}.
\end{equation}
The restriction preserves matching across cell faces,
so $A_\eps\in\Veps$, and $A_\eps=\eps^2Z_K$ in $D$.
In particular,  its interface trace is $\eps^2KG$.

For solenoidal $H^1$ data $w$ on $\eps(k+B)$, the corresponding cell correction
$H_k^\eps$ satisfies
\begin{align}
 \norm{\nabla H_k^\eps}_{L^2(\eps(k+Y))}
 &\leq C\left\{\eps^{-1}\norm w_{L^2(\eps(k+B))}
                    +\norm{\nabla w}_{L^2(\eps(k+B))}\right\},
                                                    \label{eq:physicalLift}\\
 \norm{H_k^\eps}_{L^2(\eps (k+Y))}&\leq C\eps\norm{\nabla H_k^\eps}_{L^2(\eps (k+Y))}.\notag
\end{align}
% The flux compatibility for the lifting is exact, since
% $a_\eps^{\rm raw}$ is defined and solenoidal inside the solid.
Writing a superscript $\eps$ for periodic sampling,
the porous expansion of the raw field is
\begin{equation}\label{eq:aexp}
 (a_\eps^{\rm raw})_i
 =\eps^2\chi_\eps W_i^{j,\eps}G_j
  +\eps^2(1-\chi_\eps)K_{ij}G_j
  +\eps^3(\partial_k\chi_\eps)\Phi_{ki}^{j,\eps}G_j
  +\eps^3\chi_\eps\Phi_{ki}^{j,\eps}\partial_kG_j.
\end{equation}
Split the corrections into $H_\eps^{\rm near}$ for
cells on which $\chi_\eps$ is not identically one,
and $H_\eps^{\rm far}$ for the remaining cells.
Near cells occupy a strip of volume $O(\eps)$. On their solids
$|a_\eps^{\rm raw}|\leq C\eps^2\Ncal$ and
$|\nabla a_\eps^{\rm raw}|\leq C\eps\Ncal$.
On a solid in a far cell, 
the only surviving term of
\eqref{eq:aexp} is $\eps^3\Phi_{ki}^{j,\eps}\partial_kG_j$.
Its gradient on the solid is bounded by $C\eps^2\Ncal$.
The corrections are supported in disjoint cell interiors. Summing
their squared full-cell estimates in \eqref{eq:physicalLift} gives
\begin{equation}\label{eq:Hbounds}
 \norm{\nabla H_\eps^{\rm near}}_{L^2(\Omega)} \leq C\eps^{3/2}\Ncal
 \qquad \text{ and } \qquad
  \norm{\nabla H_\eps^{\rm far}}_{L^2(\Omega)}\leq C\eps^2\Ncal.
\end{equation}
The extra $\eps$ in the second line of
\eqref{eq:physicalLift}, together with \eqref{eq:aexp}-\eqref{eq:Hbounds},
therefore proves
\begin{equation}\label{eq:Aerror}
 \norm{A_\eps-\eps^2 W^\eps G}_{L^2(P_\eps)}
           \leq C\eps^{5/2}\Ncal.
\end{equation}

\subsection{Interface and bulk residuals}
To treat velocity and pressure with the same identity, set
\begin{equation}\label{eq:app-pressure}
 p_\eps^{\rm app}=
 \begin{cases}
 P_0+\eps\chi_\eps\pi^{j,\eps}G_j &\text{in }P_\eps,\\
 \eps^2 Q &\text{in }D.
 \end{cases}
\end{equation}
The cell term is zero off the support of $\chi_\eps$. Every cell
meeting that support is retained. For $\phi\in H^1_0(\Omega_\eps)^d$ set
\[
 \mathcal R_\eps(\phi)=\int_{P_\eps}f_p\cdot\phi+\eps^2\int_D f_f\cdot\phi
 -a_\eps(A_\eps,\phi)+\int_{\Omega_\eps}p_\eps^{\rm app}\diver\phi.
\]
For $\phi\in\Veps$ this equals $a_\eps(u_\eps-A_\eps,\phi)$.
In $P_\eps$,  write
$$
A_\eps=\eps^2\chi_\eps W^\eps G+D_\eps^\Gamma+D_\eps^{\rm b},
$$
where
\begin{align*}
 (D_\eps^\Gamma)_i
 &=\eps^2(1-\chi_\eps)K_{ij}G_j
   +\eps^3(\partial_k\chi_\eps)\Phi_{ki}^{j,\eps}G_j
   -(H_\eps^{\rm near})_i,\\
 (D_\eps^{\rm b})_i
 &=\eps^3\chi_\eps\Phi_{ki}^{j,\eps}\partial_kG_j
   -(H_\eps^{\rm far})_i.
\end{align*}
Then
\begin{align}
 & D_\eps^\Gamma=0\quad\text{in }\{x\in P_\eps:\dist(x,\Gamma)\ge C\eps\},\notag\\
 & \norm{\nabla D_\eps^\Gamma}_{L^2(P_\eps)}\leq C\eps^{3/2}\Ncal 
 \quad \text{ and } \quad
 \norm{\nabla D_\eps^{\rm b}}_{L^2(P_\eps)}\leq C\eps^2\Ncal.\label{eq:Derrors}
\end{align}
Let $M^j=\nabla_y W^j-\pi^jI$ in $Y_f$ and
$t_{Z_K}=(\nabla Z_K-QI)\nu_D|_\Gamma$. Since $P_0|_\Gamma=0$ and
$\phi|_{\partial S_\eps}=0$, the $P_0$ term replaces $f_p$ by $G$.
Rescaling the cell equation and integrating \eqref{eq:Z} by parts give
\begin{align}
 \int_{P_\eps}\chi_\eps G\cdot\phi
 &=\eps\int_{P_\eps} M^{j,\eps}:
   \big(\chi_\eps G_j\nabla\phi+\phi\otimes\nabla(\chi_\eps G_j)\big),\label{eq:cell-test}\\
 \int_D f_f\cdot\phi
 &=\int_D\nabla Z_K:\nabla\phi-\int_D Q\diver\phi
       -\int_\Gamma t_{Z_K}\cdot\phi.\notag
\end{align}
The terms multiplying $\diver\phi$ cancel the remaining pressure terms
in $\mathcal R_\eps$.
Collecting the derivatives of $\chi_\eps$ and $G$ separately yields
$\mathcal R_\eps=\mathcal R_\eps^\Gamma+\mathcal R_\eps^{\rm b}$, where
\begin{align}
 \mathcal R_\eps^\Gamma(\phi)
 ={}&\int_{P_\eps}(1-\chi_\eps)G\cdot\phi
   +\eps\int_{P_\eps}M^{j,\eps}:
                         (\phi\otimes G_j\nabla\chi_\eps)\notag\\
   &-\eps^2\int_{P_\eps}(W^{j,\eps}\otimes G_j\nabla\chi_\eps):
                            \nabla\phi
     -\int_{P_\eps}\nabla D_\eps^\Gamma:\nabla\phi
     -\eps^2\int_\Gamma t_{Z_K}\cdot\phi,\label{eq:resGamma}\\
 \mathcal R_\eps^{\rm b}(\phi)
 ={}&\eps\int_{P_\eps}M^{j,\eps}:
                             (\phi\otimes\chi_\eps\nabla G_j)
   -\eps^2\int_{P_\eps}(W^{j,\eps}\otimes
                             \chi_\eps\nabla G_j):\nabla\phi
   -\int_{P_\eps}\nabla D_\eps^{\rm b}:\nabla\phi.
                                                        \label{eq:resbulk}
\end{align}
%The pressure contribution is included in $M^j$;
%no microscopic pressure estimate is being assumed.

By \eqref{eq:pore}, \eqref{eq:Derrors} and the $O(\eps)$ volume of
the interface strip, for all $\phi\in H^1_0(\Omega_\eps)^d$ we have
\begin{equation}\label{eq:resbounds}
 |\mathcal R_\eps^\Gamma(\phi)|
       \leq C\eps^{3/2}\Ncal\norm{\nabla\phi}_{L^2(\Omega_\eps)}\qquad \text{ and } \qquad 
 |\mathcal R_\eps^{\rm b}(\phi)|
       \leq C\eps^2\Ncal\norm{\nabla\phi}_{L^2(\Omega_\eps)}.
\end{equation}
Indeed, the first two coefficients multiplying $\phi$
in \eqref{eq:resGamma} have $L^2$ norm $O(\eps^{1/2}\Ncal)$,
and Poincar\'e contributes an additional $\eps$. The coefficient
of $\nabla\phi$ in its third term has norm
$O(\eps^{3/2}\Ncal)$. The traction term is bounded by
$C\eps^{5/2}\Ncal\norm{\nabla\phi}_{L^2(\Omega_\eps)}$.
In \eqref{eq:resbulk}, Poincar\'e gives the extra $\eps$
for the first term, and the other two tensors have norm
$O(\eps^2\Ncal)$.

Define $B_\eps,r_\eps\in\Veps$ by requiring, for every $\phi\in\Veps$,
\[
 a_\eps(B_\eps,\phi)=\mathcal R_\eps^\Gamma(\phi)\quad \text{ and } \quad
  a_\eps(r_\eps,\phi)=\mathcal R_\eps^{\rm b}(\phi).
\]
Lax--Milgram and uniqueness give $u_\eps=A_\eps+B_\eps+r_\eps$.
Both residuals vanish on solenoidal tests in $H^1_0(D)^d$, so
$B_\eps$ and $r_\eps$ solve the homogeneous Stokes equations in $D$.
Testing with the respective solutions and using \eqref{eq:pore} gives
\begin{align}
 \norm{\nabla B_\eps}_{L^2(\Omega_\eps)}&\leq C\eps^{3/2}\Ncal,&
 \norm{B_\eps}_{L^2(P_\eps)}&\leq C\eps^{5/2}\Ncal,&
 \norm{B_\eps}_{L^2(\Gamma)}&\leq C\eps^2\Ncal,\label{eq:Bbounds}\\
 \norm{\nabla r_\eps}_{L^2(\Omega_\eps)}&\leq C\eps^2\Ncal,&
 \norm{r_\eps}_{L^2(P_\eps)}&\leq C\eps^3\Ncal,&
 \norm{r_\eps}_{L^2(\Gamma)}&\leq C\eps^{5/2}\Ncal.\label{eq:rbounds}
\end{align}
Together with \eqref{eq:Aerror}, these estimates prove \eqref{eq:porousrate}.

Let
\begin{equation}\label{B}
 v_\eps=\eps^{-2}u_\eps,\qquad b_\eps=\eps^{-2}B_\eps,\qquad
 e_\eps=\eps^{-2}r_\eps.
\end{equation}
The traces of $b_\eps$ and $e_\eps$ on $\Gamma$ have zero total
normal flux by integration of their divergences in $P$ after zero
extension through the solids. Uniqueness for the homogeneous
Dirichlet problem in $D$ therefore gives
\begin{equation}\label{eq:freeexact}
 v_\eps=Z_K+\Sop(b_\eps|_\Gamma)+\Sop(e_\eps|_\Gamma)
                       \qquad\hbox{in }D.
\end{equation}
The normalized layer bounds are
\begin{align}
 \eps\norm{\nabla b_\eps}_{L^2(\Omega_\eps)}^2+
 \eps^{-1}\norm{b_\eps}_{L^2(P_\eps)}^2+
 \norm{b_\eps}_{L^2(\Gamma)}^2&\leq C\Ncal^2,\label{eq:bnorm}\\
 \eps\norm{\nabla e_\eps}_{L^2(\Omega_\eps)}^2+
 \eps^{-1}\norm{e_\eps}_{L^2(P_\eps)}^2+
 \norm{e_\eps}_{L^2(\Gamma)}^2&\leq C\eps\Ncal^2.\label{eq:enorm}
\end{align}
%Their traces have zero total normal flux by incompressibility
%in $P_\eps$, and the exact free-region representation is

%%%%%%%%%%%%%

\section{Surface averaging}\label{sec:surface}

For some $\delta>0$ the map $(s,r)\mapsto s+r n(s)$ is a
diffeomorphism from $\Gamma\times(-\delta,\delta)$ onto the
$\delta$-neighborhood of $\Gamma$. Its inverse is $(s(x),\rho(x))$,
where $s(x)$ is the nearest point on $\Gamma$ and $\rho<0$ in $P$.
In $U_{\eps,R}=\{x:|\rho(x)|<R\eps\}$, with $R$ fixed and
$R\eps<\delta$, set $t=\rho(x)/\eps$. Then
\begin{equation}\label{c-1}
 \frac1\eps\int_{U_{\eps, R} } f(x)\,dx
 =\int_\Gamma\int_{-R}^{R}
    f(s+\eps t n(s))\,J(s,\eps t)\,dt\,d\sigma(s), 
\end{equation}
where  $J(s,\eps t)=1+O_R(\eps)$. 

For a periodic profile $F=F(s, y, t)$ with $s\in \Gamma$, $y\in \T^d$, and $t\in [-R, R]$,  write
\[
 F^\eps(x)=F(s(x),x/\eps,\rho(x)/\eps).
\]
Since $\nabla\rho(x)=n(s(x))$, the chain rule for smooth $F$ gives
\begin{equation}\label{eq:chain}
 \eps\partial_{x_k}F^\eps
   =(D_{n(s),k}F)^\eps+O_{F,R}(\eps)
                 \qquad\hbox{on }U_{\eps,R}.
\end{equation}

\begin{lemma}\label{lem:equid}
Assume that $\Gamma$ is smooth and satisfies \eqref{eq:interface-type}.
For $f\in C(\Gamma\times\T^d)$ and
$F\in C(\Gamma\times\T^d\times[-R,R])$, one has
\begin{align}
 \int_\Gamma f(s,s/\eps)\dd\sigma
   &\longrightarrow\int_\Gamma\int_Y f(s,y)\dd y\dd\sigma,
                                                    \label{eq:surfaceavg}\\
 \eps^{-1}\int_{U_{\eps,R}}F^\eps(x)\dd x
   &\longrightarrow\int_\Gamma\int_{-R}^R\int_Y
                      F(s,y,t)\dd y\dd t\dd\sigma.
                                                    \label{eq:layeravg}
\end{align}
The same conclusions hold for bounded Borel profiles whose
discontinuity set has zero limiting product measure.
\end{lemma}

\begin{proof}

We first test \eqref{eq:surfaceavg} on a single nonzero
Fourier mode $a(s)e^{2\pi i m\cdot y}$, where
$a\in C^\infty(\Gamma)$ and $m\in\Z^d\setminus\{0\}$. Put
$\omega=m/|m|$ and $\lambda=2\pi|m|/\eps$. In a local parametrization
$X(u)$ the phase is $\psi(u)=\omega\cdot X(u)$.
If $\omega$ has a nonzero tangential component at the center of the chart,
a first derivative of $\psi$ is bounded away from zero on a smaller chart.
Integration by parts there gives $O(\lambda^{-1})$ for a smooth localized
amplitude. If $\omega=\pm n$ at the center, the tangent graph coordinates
of \eqref{eq:interface-type} give
$\psi(u)=\mathrm{const}\,\pm\varphi_s(u)$. Thus
$|\partial_e^j\psi|\ge c>0$ on a small ball for some $2\le j\le M$.
On each line parallel to $e$, the one-dimensional van der Corput lemma
of order $j$ bounds the localized integral by $C\lambda^{-1/j}$.
Integrating over the transverse variables preserves this bound since
the chart amplitude, including the surface Jacobian, is smooth and
compactly supported. A finite partition of unity on $\Gamma$ therefore gives
\[
 \left|\int_\Gamma a(s)e^{2\pi i m\cdot s/\eps}\,d\sigma(s)\right|
 \le C_{a,m,\Gamma}\eps^{1/M},\qquad 0<\eps<1 .
\]
The zero mode gives the phase average exactly. Finite sums of these modes
with smooth coefficients are uniformly dense in $C(\Gamma\times\T^d)$,
which proves \eqref{eq:surfaceavg}. Geng and Zhuge
\cite[Theorem~2.1]{GengZhuge20} proved qualitative surface averaging
under the weaker assumption that the normal is irrational almost
everywhere on a Lipschitz surface.

In \eqref{c-1} the phase is $x/\eps=s/\eps+t n(s)$. Thus
\[
 \eps^{-1}\int_{U_{\eps,R}}F^\eps\dd x
 =\int_\Gamma g(s,s/\eps)\dd\sigma+O_R(\eps\|F\|_\infty),\qquad
 g(s,y)=\int_{-R}^R F(s,y+t n(s),t)\dd t.
\]
Apply \eqref{eq:surfaceavg} to $g$ and use translation invariance
on $\T^d$ to obtain \eqref{eq:layeravg}.

These two limits express weak convergence of the pushforwards of
$\dd\sigma$ and $\eps^{-1}\dd x|_{U_{\eps,R}}$ under the respective
sampling maps to the stated product measures. For a bounded Borel
profile $h$ continuous almost everywhere for the limiting measure,
$\partial\{h>a\}$ lies in the discontinuity set together with
$\{h=a\}$. Only countably many levels have positive measure.
The Portmanteau theorem therefore gives convergence of the measures
of almost every superlevel set. Integration in $a$ and dominated
convergence prove the assertion for nonnegative $h$, and decomposition
into positive and negative parts gives the general case.
\end{proof}

\begin{lemma}[Comparison with the tangent half-space]\label{lem:changed}
Fix $R>0$. For a cell $Q_k^\eps=\eps(k+Y)$ meeting $U_{\eps,R}$,
let $r_k=\ind_{\{k\in I_\eps\}}$.
At $x=\eps(k+y)\in Q_k^\eps$, set $t=\rho(x)/\eps$ and define
\[
 A(s,y,t)=t-n(s)\cdot y+H_Y(n(s)),\qquad
 \widehat r_\eps(x)=\ind_{\{A(s(x),y,t)<0\}}.
\]
Thus $\widehat r_\eps$ tests whether the closed cell lies in the
open tangent half-space at $s(x)$. To account for discrepancies
anywhere in a cell, set
\[
 \begin{split}
 \mathcal M_{\eps,R}=\{k:\;&Q_k^\eps\cap U_{\eps,R}\ne\varnothing,\
       \widehat r_\eps(x)\ne r_k
       \text{ for some }x\in Q_k^\eps\},\\
 E_{\eps,R}&=\bigcup_{k\in\mathcal M_{\eps,R}}Q_k^\eps .
 \end{split}
\]
Then
\begin{equation}\label{vol}
 \frac{|E_{\eps,R}|}{\eps}
   =\eps^{d-1}\#\mathcal M_{\eps,R}\longrightarrow0.
\end{equation}
In particular, define the lifted solid indicator
$q(s,y,t)=\ind_B(y)\ind_{\{A(s,y,t)<0\}}
=\ind_{\Heps_{n(s)}}(y,t)$. Its sampled value is
$q^\eps(x)=q(s(x),x/\eps,\rho(x)/\eps)$. On $U_{\eps,R}$,
\begin{equation}\label{vol-1}
 \frac1\eps\int_{U_{\eps,R}}
       |\ind_{S_\eps}(x)-q^\eps(x)|^2\dd x\longrightarrow0 ,
\end{equation}
where $S_\eps$ is given by \eqref{eq:geometry}.
% Values assigned on
%cell faces and obstacle boundaries do not affect these volume integrals.
The actual solid indicators converge strongly in the layer two-scale
sense to $q$ on $\Gamma\times Y\times(-R,R)$.
\end{lemma}

\begin{proof}

%\emph{The two cell decisions.}
For $x=\eps(k+y)$, write $s=s(x)$ and $t=\rho(x)/\eps$.
The maximum signed height of the closed cell above the tangent plane
at $s$, divided by $\eps$, is
\[
 \max_{z\in\overline Y}\{t+n(s)\cdot(z-y)\}=A(s,y,t).
\]
 
% For $Y=(0,1)^d$, $H_Y(n)=\sum_{j=1}^d\max(n_j,0)$, since each
%coordinate of the maximizing vertex can be chosen independently.
%Thus the sign test uses the extremal height of the entire cell.

For the actual interface put
$M_k=\max_{z\in\overline Y}\rho(\eps(k+z))/\eps$.
Then $M_k\le0$ if $r_k=1$ and $M_k\ge0$ if $r_k=0$, including
the possibility of contact at a cell face. Every cell meeting
$U_{\eps,R}$ lies in $U_{\eps,R'}$, where $R'=R+\sqrt d+1$.
Taylor's formula gives
\begin{equation}\label{eq:distTaylor}
 \frac{\rho(\eps(k+z))}{\eps}
 =t+n(s(x))\cdot(z-y)+e_\eps(x,z),\qquad
 |e_\eps(x,z)|\leq \tfrac12\eps\|D^2\rho\|_\infty |z-y|^2 .
\end{equation}
The Hessian is uniformly bounded on the fixed tube. Taking maxima
over $z$ gives $|M_k-A(s(x),y,t)|\le C\eps$. If the indicators differ
at any point of the cell, zero lies between $M_k$ and the
tangent height there. Thus $|M_k|\le C\eps$. Applying the same
estimate throughout the cell gives
\[
 |A(s(x),y,\rho(x)/\eps)|\le2C\eps
 \qquad\text{for every }x=\eps(k+y)\in Q_k^\eps.
\]
This controls the whole cell, irrespective of the point chosen to
freeze the normal.

%\emph{Volume of the marked cells.}
We now fix $\delta>0$ independently of $\eps$ and put
$b_\delta(s,y,t)=\ind_{\{|A(s,y,t)|\leq\delta\}}$.
For $2C\eps<\delta$, the preceding inclusion yields
\[
 \frac{|E_{\eps,R}|}{\eps}
       \leq\frac1\eps\int_{U_{\eps,R'}} b_\delta^\eps(x)\dd x .
\]
The only possible discontinuities of $b_\delta$ occur at cell faces
or at $A=\pm\delta$, sets of product measure zero. Since the allowed
$t$-interval has length at most $2\delta$, \eqref{eq:layeravg} gives
\[
 \limsup_{\eps\downarrow0}\frac{|E_{\eps,R}|}{\eps}
 \leq\int_\Gamma\int_Y\int_{-R'}^{R'} b_\delta(s,y,t)
          \dd t\dd y\dd\sigma(s)
 \leq 2\delta\,\sigma(\Gamma).
\]
 Letting $\delta\downarrow0$ proves \eqref{vol}.
The counting formula follows from disjointness of the cell interiors.

Almost everywhere on $Q_k^\eps$, the two solid indicators are
$r_k\ind_B(y)$ and $\widehat r_\eps(x)\ind_B(y)$. Their squared
difference on the strip is bounded by $\ind_{E_{\eps,R}}$, proving
\eqref{vol-1}. The discontinuities of $q$ lie on $\partial B$, the
cell faces or $A=0$. Applying \eqref{eq:layeravg} to $q\psi$ for
continuous tests $\psi$ and to $q^2$ gives both the pairings and
the norm in Definition~\ref{two-d}. By \eqref{vol-1} we may replace
$q^\eps$ by $\ind_{S_\eps}$ in both limits.
\end{proof}

%The volume estimate uses equidistribution at fixed $\delta$ before
%sending $\delta$ to zero. It gives $o(\eps)$ for the physical volume,
%with no power rate for $|E_{\eps,R}|/\eps$. Its use in recovery relies
%on uniform cellwise energy bounds for the constructed test fields.

%%%%%%%%%%%

\section{Surface two-scale compactness and recovery}\label{sec:twoscale}

\subsection{Compactness in a shrinking strip}

For $R>0$,  put $X_R=\Gamma\times\T^d\times(-R,R)$ and
$d\lambda=d\sigma(s)\,dy\,dt$. In the physical
strip $U_{\eps,R}$,  use $d\mu_\eps=\eps^{-1}dx$. Thus a pairing of a
scalar field $z_\eps$ with a smooth profile $F$ is
\[
 L_{\eps,R}(F)=\int_{U_{\eps,R}}z_\eps(x)
      F(s(x),x/\eps,\rho(x)/\eps)\,d\mu_\eps(x).
\]
\begin{definition}\label{two-d}
We write $z_\eps\twoweak z$ if
$$
L_{\eps,R}(F) \to  \int_{X_R}zF\,d\lambda \qquad \text{ as } \eps\to 0
$$
  for all smooth periodic tests $F$ compactly
supported in the $t$ interval. If,  in addition,  $\|z_\eps\|_{L^2(U_{\eps ,R},\mu_{\eps})}
\to \| z \|_{L^2(X_R)}$, we write  $z_\eps \twostrong z$.
\end{definition}

 Bounded layer norms also allow smooth
tests up to the ends of the strip, as shown below. On $\Gamma$,  the
analogous pairing uses $\psi(s,s/\eps)\,d\sigma(s)$, with limit
measure $d\sigma(s)\,dy$.

\begin{proposition}\label{prop-c}
Let $R>0$. Suppose $\|z_\eps\|_{L^2(U_{\eps ,R},\mu_{\eps})}\le M_R$.
Every sequence $\eps_j\downarrow0$ has a subsequence along which
$z_{\eps_j} \twoweak z$ for some $z\in L^2(X_R)$.
\end{proposition}

\begin{proof}

Applying \eqref{eq:layeravg} to $|F|^2$ and using the Cauchy--Schwarz inequality gives
\[
 \|F^\eps\|_{L^2(U_{\eps,R},\mu_\eps)}\longrightarrow
       \|F\|_{L^2(X_R)}\quad \text{ and } \quad 
 \limsup_{\eps\to0}|L_{\eps,R}(F)|\le M_R\|F\|_{L^2(X_R)} .
\]
%The second estimate is an asymptotic bound for each fixed test. The
%order of operations matters because sampling $F^\eps$ uses values
%on a lower-dimensional set in the product variables.
A diagonal subsequence makes the pairings converge on a countable
rational vector space of smooth tests dense in $L^2(X_R)$.
The bound above extends the limit to a bounded linear functional
on $L^2(X_R)$, represented by some $z$ by the Riesz theorem.
Applying the same bound to the difference between any smooth test
and its approximants gives convergence for that test. Taking the
supremum over unit tests yields
$\|z\|_2\le\liminf_j\|z_{\eps_j}\|_{L^2(\mu_{\eps_j})}$.
\end{proof}

The argument also applies to bounded profiles $H$ with a product-null
discontinuity set, since \eqref{eq:layeravg} applies to $|H-F|^2$
for smooth $F$. This includes restriction to a smaller strip or a
half-strip. If $h_{\eps_j}\twostrong h$, expansion of the square
gives, for smooth $H$,
\[
 \lim_{j\to\infty}\|h_{\eps_j}-H^{\eps_j}\|_{L^2(\mu_{\eps_j})}^2
       =\|h-H\|_{L^2(X_R)}^2 .
\]
Approximating $h$ by smooth $H$ and using Cauchy--Schwarz gives the
weak--strong pairing
$\int z_{\eps_j}h_{\eps_j}\dd\mu_{\eps_j}\to\int zh\dd\lambda$.
This is the compactness argument of \cite[Theorem~1.2]{Allaire92}
with \eqref{eq:layeravg} providing the sampling identity.

\subsection{Solenoidal fields and their traces}
\begin{proposition}\label{prop:compact}
Let $b_\eps\in\Veps$ satisfy \eqref{eq:bnorm} with $\Ncal$ replaced
by any fixed bound $M$. Every sequence $\eps\to0$ has a subsequence
and a field $b(s,y,t)$ for which, on every fixed strip,
\begin{equation}\label{eq:btwoscale}
 b_\eps\twoweak b,\qquad
 \eps\nabla b_\eps\twoweak D_{n(s)}b,\qquad
 b_\eps|_\Gamma\twoweak b(s,y,0).
\end{equation}
Moreover, for almost every $s\in \Gamma$, we have $b(s,\cdot,\cdot)\in\En_{n(s)}$ and
\begin{equation}\label{eq:limitenergy}
 \int_\Gamma\left\{
   \norm{D_{n(s)}b(s)}_{L^2(\Cyl)}^2+
   \norm{b(s)}_{L^2(t<0)}^2+
   \norm{b(s,\cdot,0)}_{L^2(Y)}^2\right\}\dd\sigma
 \leq CM^2.
\end{equation}
\end{proposition}

\begin{proof}

The zero extension of $b_\eps$ through the solids belongs to
$H^1_0(\Omega)^d$ and is divergence free. The bound \eqref{eq:bnorm}
controls its $L^2(\mu_\eps)$ norm on the negative half-strip.
For the positive half-strip put
$w_\eps(s,t)=b_\eps(s+\eps t n(s))$. For almost every $s$,  this is
an $H^1$ function of $t$, with
$\partial_tw_\eps=\eps(\nabla b_\eps)(s+\eps t n(s))n(s)$.
The fundamental theorem of calculus gives
\[
 |w_\eps(s,t)|^2
 \le 2|b_\eps(s)|^2+2t\int_0^t|\partial_r w_\eps(s,r)|^2\,dr .
\]
Integrating in $t\in(0,R)$ and $s\in\Gamma$ and using \eqref{c-1} gives
\[
 \frac1\eps\int_{0<\rho<R\eps}|b_\eps|^2
 \le C_R\left(\|b_\eps\|_{L^2(\Gamma)}^2+
                 \eps\|\nabla b_\eps\|_{L^2(D)}^2\right)
 \le C_RM^2 .
\]
Also $\int_{U_{\eps,R}}|\eps\nabla b_\eps|^2\,d\mu_\eps
 \le \eps\|\nabla b_\eps\|_{L^2(\Omega_\eps)}^2\le CM^2$, uniformly in $R$.

Apply Proposition~\ref{prop-c} on successive integer strips to
$b_\eps$ and $\eps\nabla b_\eps$, and its surface analogue from
\eqref{eq:surfaceavg} to $b_\eps|_\Gamma$. A diagonal subsequence
gives limits $b(s,y,t)$, $Q(s,y,t)$ and $g(s,y)$, respectively.
Tests on smaller strips ensure agreement on overlaps.
%Restriction from a larger
%integer strip gives the limits at every finite $R$.

Let $F$ be smooth and compactly supported in the interior of a strip.
It follows from integration by parts that 
\[
 \int_{U_{\eps,R}}\eps\,\partial_{x_k}b_{\eps,i}\,F^\eps\,d\mu_\eps
   =-\int_{U_{\eps,R}} b_{\eps,i}\,\eps\partial_{x_k}F^\eps\,d\mu_\eps .
\]
By \eqref{eq:chain}, replacing $\eps\partial_{x_k}F^\eps$ by
$(\partial_{y_k}F+n_k(s)\partial_t F)^\eps$ costs $O_{F,R}(\eps)M$
in the pairing. Passing to the limit gives
$$
\int Q_{ik}F\,d\lambda=-\int b_iD_{n(s),k}F\,d\lambda.
$$
Hence $Q=D_{n(s)}b$ and $\operatorname{tr}Q=0$ by the microscopic
divergence constraint. Testing with products of a smooth surface
function and a countable dense family of cylinder tests gives
these identities in $(y,t)$ for almost every $s$.
% localize in $s$, and
%then use density outside one null set.

By Lemma~\ref{lem:changed}, the solid indicators converge strongly
in the two-scale sense to $q=\ind_{\Heps_{n(s)}}$. Since
$\ind_{S_\eps}b_\eps=0$, weak--strong pairing against smooth tests
gives $qb=0$. Lower semicontinuity for $Q$ on $X_R$ and for $b$ on
$-R<t<0$, followed by $R\uparrow\infty$, gives the first two terms
in \eqref{eq:limitenergy}. Thus $b(s)\in\En_{n(s)}$ for almost every $s$.

It remains to identify the surface limit.
Fix $R>0$, let $\psi(s,\theta)$ be a smooth periodic vector test,
and take $\eta\in C^\infty([0,R])$ with $\eta(0)=1$ and $\eta=0$
near $R$.  Recall that $w_\eps (s, t)=b_\eps(s+\eps t n(s))$.
Multiply $w_\eps(s,t)$ by $\eta(t)\psi(s,s/\eps)$.
%The phase $s/\eps$ in this test is held fixed as $t$ varies.
Integration of the derivative in $t$ gives
\begin{equation}\label{eq:traceidentity}
 \int_\Gamma b_\eps(s)\cdot\psi(s,s/\eps)\,d\sigma
 =-\int_\Gamma\int_0^R
       \big[\eta(t)\partial_t w_\eps(s,t)+\eta'(t)w_\eps(s,t)\big]
             \cdot\psi(s,s/\eps)\,dt\,d\sigma .
\end{equation}
To use the layer limits, write the fixed-phase test in volume
coordinates. Since $x/\eps=s/\eps+t n(s)$, the appropriate profile is
$\Psi(s,y,t)=\psi(s,y-t n(s))$. Its sample equals $\psi(s,s/\eps)$
 along each normal ray. The change of measure contributes
$J(s,\eps t)^{-1}=1+O_R(\eps)$. The error tends to zero by the local
bounds for $b_\eps,\eps\nabla b_\eps$ and boundedness of the tests.
The half-strip cutoff is admissible by the preceding approximation.
The surface pairing on the left of \eqref{eq:traceidentity}
 tends to $\int_{\Gamma\times Y}g\cdot\psi$.
The right side tends to
\[
 -\int_{\Gamma\times Y\times(0,R)}
       [\,\eta(t)Q(s,y,t)n(s)+\eta'(t)b(s,y,t)\,]
                    \cdot\psi(s,y-t n(s))\,d\lambda .
\]

Finally, set $V(s,\theta,t)=b(s,\theta+t n(s),t)$.
Identity \eqref{eq:char}  gives
$\partial_tV=(Qn)(s,\theta+t n(s),t)$, since
$\sum_k n_k D_{n,k}=n\cdot\nabla_y+\partial_t$. Thus $V$ and
$\partial_t V$ are in $L^2$ on each fixed strip, and $V$ belongs to
$H^1((-R,R);L^2(\Gamma\times Y)^d)$. 
%Its continuous representative
%has a well-defined value $V(0)$ in that Hilbert space. 
Changing
$y=\theta+t n(s)$ in the last display makes it
\[
 -\int_0^R
     \left\langle\partial_t(\eta V)(t),\psi\right\rangle_{L^2(\Gamma\times Y)}
          dt
 =\left\langle V(0),\psi\right\rangle_{L^2(\Gamma\times Y)} .
\]
Density of the smooth surface tests gives $g=V(0)=b(s,y,0)$.
The bound $\|g\|_2^2\le\liminf_j\|b_{\eps_j}\|_{L^2(\Gamma)}^2$
supplies the last term of \eqref{eq:limitenergy}. In particular,
taking tests $\psi$ independent of $y$ gives ordinary weak convergence
of the traces in $L^2(\Gamma)^d$ along this subsequence to
$\int_Y V(s,y,0)\,dy$.
\end{proof}

%%%%%%%%%%%%%%

\subsection{Recovery on the retained cells}

For a smooth skew tensor $\Psi(s,y,t)$ on $\Gamma\times\T^d\times\R$
with compact support in $t$, write $D_n\Psi=(D_{n,k}\Psi_{ki})_i$
and define
\begin{equation}\label{eq:rawtest}
 (\phi_\eps^{\rm raw})_i(x)=
       \eps\partial_{x_k}\big\{\Psi_{ki}(s(x),x/\eps,\rho(x)/\eps)\big\}
 \qquad \text{ and } \qquad \phi_\eps=R_\eps\phi_\eps^{\rm raw}.
\end{equation}
For small $\eps$ the support is away from $\partial\Omega$.
Skew symmetry gives $\diver\phi_\eps^{\rm raw}=0$. The physical
cell restriction preserves this property and makes $\phi_\eps$ vanish
on $S_\eps$. Thus $\phi_\eps\in\Veps$.

\begin{proposition}\label{prop:recovery}
The tests \eqref{eq:rawtest} satisfy
\begin{equation}\label{eq:recovery}
 \phi_\eps\twostrong\phi,\qquad
 \eps\nabla\phi_\eps\twostrong D_{n(s)}\phi,  \quad \text{ where } \quad 
 \phi(s)=\Res_{n(s)}D_{n(s)}\Psi(s).
\end{equation}
All supports lie in one fixed rescaled strip, and the
normalized field and gradient norms are bounded.
\end{proposition}
\begin{proof}
Take $T$ such that $\Psi=0$ for $|t|>T$ and set $R=T+\sqrt d+1$.
Each restriction uses data from one cell, so it enlarges the support
in the rescaled normal variable by at most $\sqrt d$.

Fix $x=\eps(k+y)\in U_{\eps,R}$ with $y\in Y$, and write
$s=s(x)$, $n=n(s)$,  $t=\rho(x)/\eps$. Let  $x_z=\eps(k+z)$.
Compare the two solenoidal fields on $Y$ given by
\[
 w_i(z)=\partial_{z_j}\big\{\Psi_{ji}(s(x_z),z,\rho(x_z)/\eps)\big\},
 \qquad
 v_i(z)=\partial_{z_j}\big\{\Psi_{ji}(s,z,t+n\cdot(z-y))\big\}.
\]
By \eqref{eq:rawtest}, $w(z)=\phi_\eps^{\rm raw}(x_z)$.
Taylor's formula and the smoothness of the tubular coordinates give
$s(x_z)=s+O(\eps)$ and $\rho(x_z)/\eps=t+n\cdot(z-y)+O(\eps)$
in $C^3(\overline Y)$ with respect to $z$, since $\nabla\rho(x)=n$.
Thus $w,v$ are uniformly bounded in $C^2(\overline Y)$ and
$\|w-v\|_{C^2(\overline Y)}\le C_{\Psi,R}\eps$.

Write $R_0=I$ and $R_1=R_Y$.
Let  $r_k,\widehat r_\eps(x)$ be the
physical and tangent-plane decisions in Lemma~\ref{lem:changed}.
The value and $z$-gradient of $R_{r_k}w$ at $y$ give
$\phi_\eps(x)$ and $\eps\nabla\phi_\eps(x)$. For
$R_{\widehat r_\eps(x)}v$ they give the samples $\phi^\eps(x)$ and
$(D_{n(s)}\phi)^\eps(x)$ by \eqref{eq:intercept} and \eqref{eq:Rn},
with the intercept $t-n\cdot y$ held fixed in the $z$-derivative.
By \eqref{est-L1} and Sobolev embedding for $p>d$, the bound
$\|R_j u\|_{C^1}\le C\|u\|_{C^2(\overline Y)}$ holds on each of the
three regions separated by $\partial B$ and $\partial B'$ for solenoidal $u$.
Outside $E_{\eps,R}$ the same operator acts on $w$ and $v$, so both
errors are bounded almost everywhere by
$C_{\Psi,R}(\eps+\ind_{E_{\eps,R}})$. Since $|U_{\eps,R}|\le C_R\eps$,
\eqref{vol} gives
\begin{equation}\label{co-1}
 \int_{U_{\eps,R}}\!\left(
 |\phi_\eps-\phi^\eps|^2+
 |\eps\nabla\phi_\eps-(D_{n(s)}\phi)^\eps|^2\right)\,d\mu_\eps
 \le C_{\Psi,R}\left(\eps^2+\frac{|E_{\eps,R}|}{\eps}\right)\longrightarrow0.
\end{equation}

The frozen input depends continuously on its parameters in
$C^2(\overline Y)$. The same piecewise $C^1$ bound therefore gives
bounded, continuous representatives of $\phi$ and $D_{n(s)}\phi$
away from the cell faces, $\partial B$, $\partial B'$, and
$t=h_{n(s)}(y)$. These sets have product measure zero. Lemma~\ref{lem:equid}
therefore gives convergence of the squared norms and all smooth test
pairings for the sampled profiles $\phi^\eps$, $(D_{n(s)} \phi)^\eps$ on each fixed strip. The 
estimate \eqref{co-1}  yields \eqref{eq:recovery}.
\end{proof}

%%%%%%%%%%%%

\section{Identification of the infiltration trace}\label{sec:identify}

The porous estimate in Theorem~\ref{thm:hom} was proved in
Section~\ref{sec:global}. To identify the trace, we first compare
$A_\eps$ with the reference field for each tangent plane.
%\subsection{The reference has the frozen limit}

\begin{lemma}\label{lem:Arecovery}
Let $A_\eps$ be given by \eqref{eq:A}.
For every fixed $R$,
\begin{equation}\label{eq:Arecovery}
 \eps^{-2}A_\eps\twostrong q_{n(s),G(s)}\quad \text{ and } \quad
 \eps\nabla(\eps^{-2}A_\eps)
          \twostrong D_{n(s)}q_{n(s),G(s)}
                         \quad\hbox{on }U_{\eps,R},
\end{equation}
where $q_{n ,\xi}$ is given by \eqref{eq:q}.
\end{lemma}

\begin{proof}
Fix $R>0$. Write $U^-=U_{\eps,R}\cap P$, $U^+=U_{\eps,R}\cap D$,
$q(s)=q_{n(s),G(s)}$, and $V_\eps=\eps^{-2}A_\eps$, extended by zero
through the retained solids. In each cell $\eps(k+Y)$ meeting $U^-$,
put $s_k=s(\eps k)$, $n_k=n(s_k)$, and $a_k=\rho(\eps k)/\eps$.
Compare the raw field with its tangent-plane approximation in cell coordinates,
\[
 w_k(z)=\eps^{-2}a_\eps^{\rm raw}(\eps(k+z)),\qquad
 v_k(z)=q^{\rm raw}_{n_k,G(s_k)}(z,a_k+n_k\cdot z).
\]
The height $\rho(\eps(k+z))/\eps$ differs from $a_k+n_k\cdot z$ by
$O(\eps)$ in $C_z^2$ by Taylor's formula. On the porous part of the
cell, $G(\eps(k+z))-G(s_k)=O_R(\eps\Ncal)$ in $W_z^{1,\infty}$.
Since $W,\Phi\in W^{1,\infty}(Y)$ and the term $\eps\chi\Phi\nabla G$
obeys the same bound by \eqref{eq:data}, \eqref{eq:aexp} gives
$\|w_k-v_k\|_{W_z^{1,\infty}}\le C_R\eps\Ncal$ there. On a retained
cell both inputs are solenoidal, so \eqref{eq:lifting} gives
$\|R_Yw_k-R_Yv_k\|_{H^1(Y)}\le C_R\eps\Ncal$.

At $x=\eps(k+y)$ the sampled normal and intercept differ from $n_k,a_k$
by $O(\eps)$, and $G(s(x))-G(s_k)=O(\eps\Ncal)$. With the decision
fixed, these changes cost $O_R(\eps\Ncal)$ pointwise for the frozen
field and its cell gradient on each cell piece. For the lifting, this
follows from \eqref{eq:qinput} and \eqref{est-L1}, since its input on
$B$ is linear in $\xi$ and Lipschitz in $(n,a)$ in
$C^{1,\alpha}(\overline B)$ for $p>d$ and $1-1/p<\alpha<1$.
The decisions agree outside $E_{\eps,R}$. On exceptional cells the
physical $H^1$ norm in cell coordinates on the porous part and both
frozen samples are bounded by $C_R\Ncal$. Summing over the
$O_R(\eps^{1-d})$ cells meeting the strip gives, as in
\eqref{co-1} of Proposition~\ref{prop:recovery},
\[
 \int_{U^-}\!\left(|V_\eps-q^\eps|^2+
 |\eps\nabla V_\eps-(D_{n(s)}q)^\eps|^2\right)\,d\mu_\eps
 \le C_R\Ncal^2\left(\eps^2+\frac{|E_{\eps,R}|}{\eps}\right)\longrightarrow0
\]
by \eqref{vol}.

On $U^+$, $V_\eps=Z_K$, while $q=KG(s)$ and $D_{n(s)}q=0$ by
\eqref{eq:qproperties}. Since $Z_K|_\Gamma=KG$, integration along
normals bounds the same squared error on $U^+$ by
$C_R\eps\int_{U^+}|\nabla Z_K|^2\dd x$. The profiles $q$ and
$D_{n(s)}q$ are bounded and continuous off the cell faces,
$\partial B$, $\partial B'$, and the graph $t=h_{n(s)}(y)$.
These sets have product measure zero. Lemma~\ref{lem:equid} applied
to the squared norms and smooth test pairings now gives \eqref{eq:Arecovery}.
\end{proof}

%%%%%%%%%%%%%%%

Apply Proposition~\ref{prop:compact} to $b_\eps$ in \eqref{B}.
Take the solenoidal test $\phi_\eps$ of \eqref{eq:rawtest} in
\eqref{eq:micro}. Since $P_0$ vanishes on $\Gamma$ and $\phi_\eps$
vanishes on the solids, the $\nabla P_0$ term integrates to zero.
Dividing by $\eps$ gives
\begin{equation}\label{eq:scaledweak}
 \eps\int_{\Omega_\eps}\nabla v_\eps:\nabla\phi_\eps
 =\eps^{-1}\int_{P_\eps}G\cdot\phi_\eps
                       +\eps\int_D f_f\cdot\phi_\eps.
\end{equation}
Insert $v_\eps=\eps^{-2}A_\eps+b_\eps+e_\eps$. The last term
vanishes in the limit by \eqref{eq:enorm} and the recovered gradient
bound. The free force contributes $O(\eps^{3/2})$ since
$\|\phi_\eps\|_2=O(\sqrt\eps)$. On the porous support of the test,
$G(x)=G(s(x))+O(\eps\|\nabla G\|_\infty)$. In the measure $\mu_\eps$
the left-hand side pairs $\eps\nabla v_\eps$ with $\eps\nabla\phi_\eps$,
and the right-hand side pairs $\ind_{\{t<0\}}G(s)$ with the extended
test up to $o(1)$. The half-strip cutoff is admissible by
Lemma~\ref{lem:equid}. Weak--strong pairing using
Propositions~\ref{prop:compact} and~\ref{prop:recovery} and
Lemma~\ref{lem:Arecovery} gives
\begin{equation}\label{eq:limitweak}
 \int_\Gamma\int_\Cyl
 D_{n(s)}(q_{n(s),G(s)}+b):D_{n(s)}\phi
 =\int_\Gamma\int_{t<0}G(s)\cdot\phi.
\end{equation}

\begin{proposition}\label{prop:identification}
For almost every $s\in\Gamma$,
\begin{equation}\label{eq:bident}
 b(s,y,t)=\beta_{n(s),G(s)}(y,t).
\end{equation}
\end{proposition}
\begin{proof}
Take $\Psi(s,y,t)=\zeta(s)\Psi^0(y,t)$.
The leading derivative $D_{n(s)}$ acts only in $(y,t)$,
so the limiting test is
$\zeta(s)\Res_{n(s)}D_{n(s)}\Psi^0$.
Localizing \eqref{eq:limitweak} with arbitrary smooth
$\zeta$ yields
\[
 \int_\Cyl D_{n(s)}b:D_{n(s)}\phi
             =\Fcal_{n(s),G(s)}(\phi)
\]
for almost every $s$, for each fixed tensor $\Psi^0$, where we have used \eqref{eq:formalres}.
Take the countable family of tensors in Proposition~\ref{prop:density}
and discard the union of its exceptional null sets. At each remaining
$s$ the corresponding tests are dense in $\En_{n(s)}$. The energy
bound \eqref{eq:loadbound} extends the identity to every
$\phi\in\En_{n(s)}$.
Proposition~\ref{prop:compact} places $b(s)$ in this
space. Uniqueness in \eqref{eq:layerweak} gives
\eqref{eq:bident}.
\end{proof}

Tests independent of $y$ in the trace convergence
\eqref{eq:btwoscale} now show
\begin{equation}\label{eq:btrace}
 b_\eps|_\Gamma\weak b_0\text{ in }L^2(\Gamma)^d,\qquad
 b_0(s)=\int_Y\beta_{n(s),G(s)}(y,0)\dd y
                         =(\Mat(n(s))-K)G(s).
\end{equation}
The limit is independent of the subsequence. Since
$\eps^{-2}A_\eps=KG$ on $\Gamma$ and $e_\eps|_\Gamma\to0$ by
\eqref{eq:enorm}, we obtain $v_\eps|_\Gamma\weak\Mat(n)G$.
%The flux identity gives $h\cdot n=KG\cdot n$, and integration of
% $\diver(KG)=0$ proves compatibility of $h$.
The identity \eqref{eq:freeexact} and compactness \eqref{eq:Scompact}
therefore yield
\[
 v_\eps\longrightarrow Z_K+\Sop\big((\Mat(n)-K)G\big)=Z+\Sop(h)=U_0
 \qquad\text{strongly in }L^2(D)^d .
\]
%Indeed, the flux identity \eqref{eq:flux} gives compatibility for the
%homogeneous Stokes correction, and adding it to $Z_K$ from \eqref{eq:Z}
%gives the forcing and boundary values in \eqref{eq:effective}.
Finally, $W$ has cell average $K$, so \eqref{eq:porousrate} and
periodic averaging give $v_\eps\weak KG$ in $L^2(P)^d$.
% retained solid both $u_\eps$ and $W^\eps G$ vanish after extension.
This completes the proof of Theorem~\ref{thm:hom}.

%%%%%%%%%%%%%%%%%%%%%%%%%%%%

\section{Pressure estimates for \texorpdfstring{$\gamma=2$}{gamma = 2}}\label{sec:pressure}

We prove Theorem~\ref{thm:pressure} using the residual from
Section~\ref{sec:global}. On $\Omega_\eps$ we construct a divergence
lift with norm bounded by $C\eps^{-1}$. On $D$ the corresponding bound
is uniform and applies also to the shear correction.

%We use arbitrary velocity tests to recover the pressure from the
%residual in Section~\ref{sec:global}. On a fixed connected smooth
%domain $E$, the divergence equation with mean-zero data
%$g\in L^2(E)$ has a solution $v\in H^1_0(E)^d$ with
%$\|v\|_{H^1(E)}\leq C_E\|g\|_{L^2(E)}$
%\cite[Chapter III]{Galdi11}. 
%We first record the cost of imposing
%zero velocity on all the microscopic obstacles.

\subsection{The porous pressure}\label{ms:s10.1}

\begin{lemma}\label{lemma-L}
For $g\in L^2(\Omega_\eps)$ with $\int_{\Omega_\eps}g=0$ there exists
$\phi\in H^1_0(\Omega_\eps)^d$ with $\diver\phi=g$ and
$\|\nabla\phi\|_{L^2(\Omega_\eps)}\le C\eps^{-1}\|g\|_{L^2(\Omega_\eps)}$.
\end{lemma}

\begin{proof}
Extend $g$ by zero to $\Omega$. By \cite[Chapter III]{Galdi11},
there is a $v\in H^1_0(\Omega)^d$ with $\diver v=g$ and
$\|v\|_{H^1(\Omega)}\le C\|g\|_{L^2(\Omega)}$. On each solid $v$ is
solenoidal. Subtract the scaled lifting \eqref{eq:lifting} of its
restriction to each solid. The liftings are solenoidal and supported
in disjoint cells, so the resulting field $\phi$ vanishes on $S_\eps$
and retains divergence $g$. By \eqref{eq:physicalLift},
\begin{equation}\label{eq:pressure-divlift}
 \|\nabla\phi\|_{L^2(\Omega_\eps)}
 \leq C\big(\|\nabla v\|_{L^2(\Omega)}+
                  \eps^{-1}\|v\|_{L^2(\Omega)}\big)
 \leq C\eps^{-1}\|g\|_{L^2(\Omega_\eps)} .
\end{equation}
\end{proof}

% This construction also allows $g$ to transfer mean divergence from
%$P_\eps$ to $D$, since only its integral over $\Omega_\eps$ must vanish.

Let $r=p_\eps-p_\eps^{\rm app}$, with $p_\eps^{\rm app}$ from
\eqref{eq:app-pressure}. The weak equation gives
\[
 \int_{\Omega_\eps}r\diver\phi
 =a_\eps(u_\eps-A_\eps,\phi)-\mathcal R_\eps(\phi)
 \qquad(\phi\in H^1_0(\Omega_\eps)^d).
\]
By \eqref{eq:resbounds} and \eqref{eq:Bbounds}--\eqref{eq:rbounds},
the right-hand side is bounded by $C\eps^{3/2}\Ncal\|\nabla\phi\|_2$.
For $\bar r=\langle r\rangle_{\Omega_\eps}$ take the lift of $r-\bar r$
from Lemma~\ref{lemma-L}. The left-hand side is $\|r-\bar r\|_2^2$, so
\[
 \|r-\bar r\|_2
 \leq C\eps^{1/2} \Ncal.
\]
Since $\int_D\eta=1$ and $\int_D\eta r=-\eps^2\int_D\eta Q$,
\[
 |\bar r|\leq \|\eta\|_{L^2(D)}\|r-\bar r\|_{L^2(D)}
                 +\eps^2\|\eta\|_{L^2(D)}\|Q\|_{L^2(D)}
          \leq C\eps^{1/2}\Ncal .
\]
Here and below $C$ may depend on $\eta$. The boundedness of $\pi^j$
on $Y_f$ gives $\|p_\eps^{\rm app}-P_0\|_{L^2(P_\eps)}\le C\eps\Ncal$,
which proves the first estimate in \eqref{eq:pressure-physical}.

For the extension in \eqref{eq:pressure-filled}, write $F_k=\eps(k+Y_f)$,
$B_k=\eps(k+B)$, and $\langle w\rangle_{F_k}=|F_k|^{-1}\int_{F_k}w$.
On $B_k$ we have
\[
 \widetilde p_\eps-P_0
 =\langle p_\eps-P_0\rangle_{F_k}
       +\langle P_0\rangle_{F_k}-P_0 .
\]
The squared $L^2(B_k)$ norm of the first term is at most
$(|B|/|Y_f|)\|p_\eps-P_0\|_{L^2(F_k)}^2$ by Jensen's inequality.
The second term is bounded pointwise by
$\sqrt d\,\eps\|\nabla P_0\|_{L^\infty(P)}$, since the whole cell
lies in $P$. Summing over retained cells proves \eqref{eq:pressure-filled}.

%%%%%%%%%%%%%%%%%%

\subsection{The pressure on the free side}\label{ms:s10.2}

\begin{lemma}
Suppose that $(v,r)\in H^1(D)^d\times L^2(D)$ satisfies
$-\Delta v+\nabla r=0$, $\diver v=0$ in $D$ and $\int_D\eta r=0$.
Then
\begin{equation}\label{C}
 \|r\|_{L^2(D)}\le C\|\nabla v\|_{L^2(D)}\qquad \text{ and } \qquad
 \|r\|_{H^{-1}(D)}\le C\|v\|_{L^2(D)} .
\end{equation}
\end{lemma}

\begin{proof}

For the first, test with a divergence lift of $r-\langle r\rangle_D$
in $H^1_0(D)^d$ and use the normalization $\int_D \eta r=0$  to control  the mean
$\langle r \rangle_D$.
For the second, take $\psi\in H^1_0(D)$ and put $g=\psi-\eta\int_D\psi$.
As $g$ has zero mean, \cite[Section~1, $m=p=2$]{CM10} gives
$\Phi\in H^2_0(D)^d$ with $\diver\Phi=g$ and
$\|\Phi\|_{H^2(D)}\le C_\eta\|\psi\|_{H^1(D)}$. Thus
\[
 \int_D r\psi=\int_D\nabla v:\nabla\Phi=-\int_D v\cdot\Delta\Phi.
\]
The last equality follows by density of $C_c^\infty(D)^d$ in $H^2_0(D)^d$. Taking the supremum gives
the second estimate in
\eqref{C}. 

Also note that $\Delta r=0$. For $D'\Subset D$ and integers $m\ge0$,
convolution with a smooth radial kernel of integral one and radius
less than $\dist(D',\partial D)$ reproduces $r$ on $D'$.
This leads to the interior estimate for harmonic functions
\begin{equation}\label{eq:pressure-interior}
 \|r\|_{C^m(\overline{D'})}\le C_{m,D'}\|r\|_{H^{-1}(D)}.
\end{equation}
\end{proof}

Apply the first estimate in \eqref{C} to $v=u_\eps-\eps^2 Z_K$ and
$r=p_\eps-\eps^2(Q-\int_D\eta Q)$. Since $A_\eps=\eps^2 Z_K$ in $D$,
\eqref{eq:Bbounds}--\eqref{eq:rbounds} give
$\|\nabla v\|_{L^2(D)}\le C\eps^{3/2}\Ncal$. Adding back the normalized
pressure of $Z_K$ proves the second estimate in \eqref{eq:pressure-physical}.

Finally, write $(v_\eps,q_\eps)=\eps^{-2}(u_\eps,p_\eps)$ in $D$.
The force $f_f$ cancels between any two parameters. By \eqref{C},
\[
 \|q_\eps-q_\delta\|_{H^{-1}(D)}
 \le C\|v_\eps-v_\delta\|_{L^2(D)} .
\]
Thus \eqref{eq:mainlimits} makes $q_\eps$ Cauchy in $H^{-1}(D)$.
Its limit satisfies $\nabla q=f_f+\Delta U_0$ and
$\langle q,\eta\rangle=0$, hence equals $Q_0$ by connectedness.
Letting $\delta\to0$ and using \eqref{eq:pressure-interior} gives
%taking divergences gives
%$\Delta(q_\eps-Q_0)=0$ in $D$ because both velocities are divergence
%free and their forcing is the same. 
%By Weyl's lemma the difference
%$w=q_\eps-Q_0$ has a smooth harmonic representative.
%Choose a smooth radial mollifier of integral one with radius less than
%$\dist(\overline{D'},\partial D)/2$, where $D'\Subset D$. By the mean-value property of harmonic functions,
%$w=q_\eps -Q_0$ equals its convolution with this mollifier near $\overline{D'}$.
%The translated derivatives of the kernel have uniformly bounded
%$H^1_0(D)$ norms there. Pairing them with $w$ bounds every derivative
%through order $m$ by $C_{m,D'}\|w\|_{H^{-1}(D)}$. 
%This proves
\[
 \|q_\eps-Q_0\|_{C^m(\overline{D'})}
 \le C_{m,D'}\|q_\eps-Q_0\|_{H^{-1}(D)}
 \le C_{m,D'}\|v_\eps-U_0\|_{L^2(D)}\longrightarrow0.
\]

%\begin{remark}
%Let $\theta=|Y_f|$. The indicators $\ind_{P_\eps}$ converge weakly-*
%to $\theta$ in $L^\infty(P)$ by periodic averaging. Indeed, the cells
%meeting $\partial P$ lie in a strip of volume $O(\eps)$, and away from
%this strip the fluid indicator is periodic. Thus extending $p_\eps$
%by \emph{zero} through the solids gives the weak $L^2(P)$ limit
%$\theta P_0$, by the first estimate in \eqref{eq:pressure-physical}.
%For the alternative normalization $\int_{\Omega_\eps}p_\eps^{\rm av}=0$,
%one has $p_\eps^{\rm av}=p_\eps-\langle p_\eps\rangle_{\Omega_\eps}$ and
%\[
 %\langle p_\eps\rangle_{\Omega_\eps}\longrightarrow
 %c_* = \frac{\theta\int_P P_0}{|D|+\theta|P|}.
%\]
%This follows by integrating \eqref{eq:pressure-physical} and using
%$|\Omega_\eps|\to |D|+\theta|P|$. The unscaled limits in this
%normalization are $-c_*$ on $D$ and $P_0-c_*$ on $P$ with the
%cell-average extension.
%\end{remark}

%%%%%%%%%%%%%%%%

\section{Shear and Darcy boundary data for \texorpdfstring{$\gamma=0$}{gamma = 0}}\label{ms:s11}

Throughout Sections~\ref{ms:s11}--\ref{ms:s13} we assume $\gamma=0$,
$f_p\in L^2(P)^d$ and $f_f\in L^2(D)^d$. Let $(Z,q_Z)$ solve
\begin{equation}\label{ms:11.1}
 -\Delta Z+\nabla q_Z=f_f,\quad \diver Z=0\quad\text{in }D \quad \text{ and } \quad
 Z=0\quad\text{on }\partial D,\qquad \int_D\eta q_Z=0.
\end{equation}
On $\Gamma$, where $\nu_D=-n$, let
\begin{equation}\label{ms:11.2}
 \tau=\partial_n Z \quad \text{ and } \quad t_Z=(\nabla Z-q_Z I)\nu_D=q_Z n-\tau.
\end{equation}
Since $Z=0$ on $\Gamma$ and $\diver Z=0$ in $D$, we have $\tau\cdot n=0$
on $\Gamma$. Smooth-domain Stokes regularity and the trace theorem give
$\|t_Z\|_{H^{1/2}(\Gamma)}\le C\|f_f\|_{L^2(D)}$.

For $n\in S^{d-1}$ and $\xi\in\R^d$, let $\alpha_{n,\xi}\in\En_n$ be the
solution of
\begin{equation}\label{ms:11.3}
 \int_{\Cyl}D_n\alpha_{n,\xi}:D_n\phi
 =\xi\cdot\int_Y\phi(y,0)\dd y
 \qquad\text{for any }\phi\in\En_n.
\end{equation}
Define
\begin{equation}\label{ms:11.4}
 \mathsf L(n)\xi=\int_Y\alpha_{n,\xi}(y,0)\dd y
 \qquad\text{and}\qquad
 \ell(s)=\mathsf L(n(s))\tau(s)\quad\text{for  }s\in\Gamma.
\end{equation}
By Lemma~\ref{ms:t12.1}, $\ell\in L^2(\Gamma)^d$ and $\ell\cdot n=0$.
It follows by Lemma~\ref{lem:stokes-dirichlet} that the first-order correction 
$U_1=\Sop(\ell)\in H^{1/2}(D)^d$ in \eqref{eq:intro-zero-free},
with nontangential limits $\ell$ on $\Gamma$ and zero on $\partial\Omega$.

To express the Darcy data \eqref{eq:intro-zero-data} in terms of the
shear, use $\Mat(n)^\top n=Kn$ from \eqref{eq:flux} and substitute
\eqref{ms:11.2}. This gives
\begin{equation}\label{ms:11.8}
 P_\Gamma=q_Z|_\Gamma-\frac{\tau\cdot\Mat(n)n}{n\cdot Kn} \quad \text{ and } \quad
 \lambda=\Mat(n)^\top\tau-\frac{\tau\cdot\Mat(n)n}{n\cdot Kn}\,Kn.
\end{equation}
In particular, $\lambda\cdot n=0$. By the positivity of $K$, continuity
of $\Mat$ and the traction estimate above,
$\|P_\Gamma\|_{L^2(\Gamma)}+\|\lambda\|_{L^2(\Gamma)}\le C\|f_f\|_{L^2(D)}$.

We now justify the decomposition of the Darcy pressure in
\eqref{eq:intro-zero-darcy}. For $s\in\Gamma$ set
\[
 \mathcal A(s)=\{x\in P:|x-s|<2\dist(x,\Gamma)\},
 \qquad v^*(s)=\sup_{x\in\mathcal A(s)}|v(x)|.
\]

\begin{lemma}\label{lem:darcy-dirichlet}
For $f_p\in L^2(P)^d$ and $P_\Gamma\in L^2(\Gamma)$, the solution
of \eqref{eq:intro-zero-darcy} is uniquely determined by
$P_*=P_0+H$, where $P_0\in H^1_0(P)$ satisfies
\begin{equation}\label{eq:darcy-zero-weak}
 \int_P K\nabla P_0\cdot\nabla\varphi
 =\int_P Kf_p\cdot\nabla\varphi
 \qquad\text{for all }\varphi\in H^1_0(P)
\end{equation}
and $H$ solves the $L^2$ Dirichlet problem
\begin{equation}\label{eq:darcy-harmonic}
 \diver(K\nabla H)=0\quad\text{in }P,\quad H^*\in L^2(\Gamma),\quad
 \lim_{\mathcal A(s)\ni x\to s} H(x)
 =P_\Gamma(s)\quad\text{for a.e. }s\in\Gamma .
\end{equation}
Moreover,
\begin{equation}\label{eq:darcy-pressure-bounds}
 \|P_0\|_{H^1(P)}\le C\|f_p\|_{L^2(P)}\quad \text{ and } \quad
 \|H\|_{H^{1/2}(P)}+\|H^*\|_{L^2(\Gamma)}
 \le C\|P_\Gamma\|_{L^2(\Gamma)}.
\end{equation}
If $P_\Gamma\in H^{1/2}(\Gamma)$, then
$\|H\|_{H^1(P)}\le C\|P_\Gamma\|_{H^{1/2}(\Gamma)}$.
\end{lemma}

\begin{proof}
The Lax--Milgram theorem  gives existence, uniqueness
and the estimate for $P_0$ since $K$ is positive definite.
For the second term, the change of variables $x=K^{1/2}y$ reduces
the equation for $H$ to Laplace's equation for $K^{-1/2}P$.
%This linear map preserves nontangential approach up to a change of
%aperture and has surface Jacobian bounded above and below.
Dahlberg's $L^2$ Dirichlet theorem
\cite{Dahlberg79} % (see also \cite[Theorem~0.2]{DKV86}) 
therefore
gives existence, uniqueness and the maximal function estimate in
\eqref{eq:darcy-harmonic}--\eqref{eq:darcy-pressure-bounds}.

To prove the Sobolev estimate, write $E g$ for the $K$-harmonic
extension of smooth boundary data $g$. 
The energy estimate gives
$\|E g\|_{H^1(P)}\le C\|g\|_{H^{1/2}(\Gamma)}$.
For $b\in L^2(P)$, let $\psi\in H^2(P)\cap H^1_0(P)$ solve
$\diver(K\nabla\psi)=b$. By Green's formula and elliptic regularity,
\[
 \int_P (E g)b=\int_\Gamma g\,n\cdot K\nabla\psi\dd\sigma\quad \text{ and } \quad
 \|n\cdot K\nabla\psi\|_{H^{1/2}(\Gamma)}
 \le C\|\psi\|_{H^2(P)}\le C\|b\|_{L^2(P)} .
\]
By duality this gives $\|E g\|_{L^2(P)}\le C\|g\|_{H^{-1/2}(\Gamma)}$.
Since $[H^{-1/2}(\Gamma),H^{1/2}(\Gamma)]_{1/2}=L^2(\Gamma)$ and
$[L^2(P),H^1(P)]_{1/2}=H^{1/2}(P)$, interpolation yields
$\|E g\|_{H^{1/2}(P)}\le C\|g\|_{L^2(\Gamma)}$.

Choose smooth $g_j\to P_\Gamma$ in $L^2(\Gamma)$.
The extensions $E g_j$ converge in $H^{1/2}(P)$, and
$\|(E g_j-H)^*\|_{L^2(\Gamma)}\to0$. The latter implies convergence
to $H$ at every interior point. %, since the set of boundary cones
%containing each such point has positive surface measure.
This identifies the Sobolev limit and proves \eqref{eq:darcy-pressure-bounds}.
For $P_\Gamma\in H^{1/2}(\Gamma)$ the same approximation in that space
gives the desired $H^1$ bound.
\end{proof}

Note that $P_*=P_0+H\in H^{1/2}(P)\cap H^1_{\rm loc}(P)$, since $H$ is smooth
in $P$. The zero boundary value of $P_0$ is a Sobolev trace, and
the prescribed boundary values are attained by $H$ as in
\eqref{eq:darcy-harmonic}. Passing to the limit in Green's formula
above shows that, for $\psi\in H^2(P)\cap H^1_0(P)$,
\begin{equation}\label{eq:darcy-harmonic-green}
 \int_P H\diver(K\nabla\psi)
 =\int_\Gamma P_\Gamma\,n\cdot K\nabla\psi\dd\sigma .
\end{equation}
Adding the identity for $P_0$ from \eqref{eq:darcy-zero-weak} gives
\begin{equation}\label{ms:11.10}
 \int_P P_*\,\diver(K\nabla\psi)
 =-\int_P f_p\cdot K\nabla\psi
 +\int_\Gamma P_\Gamma\, n\cdot K\nabla\psi\dd\sigma
\end{equation}
for the same tests. Conversely, this identity determines $P_*$ in
$L^2(P)$ since $\diver(K\nabla\cdot)$ maps $H^2(P)\cap H^1_0(P)$
onto $L^2(P)$.

Define the Darcy velocity $U_*\in(H^1(P)^d)'$ by
\begin{equation}\label{ms:11.11}
 \langle U_*,F\rangle=\int_P f_p\cdot KF+\int_P P_*\,\diver(KF)
 -\int_\Gamma P_\Gamma\, n\cdot KF\dd\sigma
\end{equation}
for all $F\in H^1(P)^d$. Then $U_*=KG_*$ in $\mathcal D'(P)^d$.
If $P_\Gamma\in H^{1/2}(\Gamma)$, then $P_*\in H^1(P)$ and integration
by parts gives $\langle U_*,F\rangle=\int_P KG_*\cdot F$.
For $\psi\in H^2(P)$, set
$\langle U_*\cdot n,\psi|_\Gamma\rangle=\langle U_*,\nabla\psi\rangle$.
By \eqref{ms:11.10} and \eqref{ms:11.11}, the right-hand side vanishes if
$\psi|_\Gamma=0$. Thus the trace theorem gives a well-defined normal
trace $U_*\cdot n\in H^{-3/2}(\Gamma)$.

For the full velocity limit in \eqref{eq:intro-zero-flux}, the surface
term acts on $\nabla\psi$ by
\[
 \int_\Gamma\lambda\cdot\nabla_\Gamma\psi\dd\sigma
 =-\langle\diver_\Gamma\lambda,\psi|_\Gamma\rangle.
\]

%%%%%%%%%%%%%%%%%%%%%%%%

\section{The first-order slip and the shear layer}\label{ms:s12}

In this section we prove Theorem~\ref{thm:intro-free-zero} and then compute the energy
and the porous $L^2$ norm of the layer.

\begin{lemma}\label{ms:t12.1}
The matrix $\mathsf L(n)$ defined by \eqref{ms:11.4} is symmetric
and depends continuously on $n\in S^{d-1}$. Its kernel is
$\operatorname{span}\{n\}$ and its range is $n^\perp$. Moreover, 
there exist constants $0<c<C$ such that for all $n\in S^{d-1}$
and $\xi\in\R^d$,
\begin{equation}\label{pos}
 c|(I-n\otimes n)\xi|^2\le \xi\cdot\mathsf L(n)\xi
 \le C|(I-n\otimes n)\xi|^2.
\end{equation}
\end{lemma}

\begin{proof}
By Lemma~\ref{lem:anchor} and the Lax--Milgram theorem, \eqref{ms:11.3}
has a unique solution $\alpha_{n,\xi}\in\En_n$, linear in $\xi$, satisfying
\begin{equation}\label{ms:12.1}
 \|D_n\alpha_{n,\xi}\|_{L^2(\Cyl)}
 +\|\alpha_{n,\xi}\|_{L^2(t<0)}
 +\|\alpha_{n,\xi}(\cdot,0)\|_{L^2(Y)}\le C|\xi|.
\end{equation}
The argument following \eqref{eq:Tdef} shows that
$n\cdot\int_Y\phi(y,t)\dd y=0$ for any $\phi\in\En_n$ and $t\in\R$.
In particular, $n\cdot\mathsf L(n)\xi=0$. Testing \eqref{ms:11.3}
with $\alpha_{n,\zeta}$ and interchanging $\xi$ and $\zeta$, we obtain
\[
 \xi\cdot\mathsf L(n)\zeta
 =\int_\Cyl D_n\alpha_{n,\xi}:D_n\alpha_{n,\zeta}
 =\zeta\cdot\mathsf L(n)\xi.
\]
Thus $\mathsf L(n)$ is symmetric and $\mathsf L(n)n=0$.

It suffices to prove the bounds in \eqref{pos} for $\xi\perp n$. The upper bound
follows from \eqref{ms:12.1} and the identity above with $\zeta=\xi$.
Choose $0<r<\dist(\overline B,\partial Y)$ and fix
$\kappa\in C^\infty_c(-r,r)$ with $\kappa(0)=1$.
Since $y+rn\in Y$ for $y\in B$, we have $h_n\le-r$ on $B$.
Thus $\phi(y,t)=\xi\kappa(t)$ belongs to $\En_n$. By \eqref{ms:11.3},
\[
 |\xi|^2=\int_\Cyl D_n\alpha_{n,\xi}:D_n\phi
 \le \big(\xi\cdot\mathsf L(n)\xi\big)^{1/2}
       |\xi|\,\|\kappa'\|_{L^2(\R)}.
\]
This proves the lower bound with $c=\|\kappa'\|_{L^2(\R)}^{-2}$,
independent of $n$, and gives the asserted kernel and range.

To prove continuity, we use \eqref{eq:char} and integrate by parts in $t$
to obtain that, for any $\phi\in\En_n$,
\begin{equation}\label{ms:12.2}
 \int_Y\phi(y,0)\dd y
 =\int_0^1\int_Y\{\phi-(1-t)(D_n\phi)n\}\dd y\dd t.
\end{equation}
Hence the load in \eqref{ms:11.3} has coefficients $\xi$ and
$-(1-t)\xi\otimes n$ on $0<t<1$, zero elsewhere. For fixed $\xi$
they depend continuously on $n$ in $L^2$. Lemma~\ref{lem:layer-continuity}
gives strong convergence of the directional gradients and weak
convergence of the fields on this strip. By \eqref{ms:12.2} the
averaged traces $\mathsf L(n)\xi$ are continuous in $n$.
\end{proof}

% \subsection{Estimates for the two forces}
\subsection{Proof of Theorem~\ref{thm:intro-free-zero}}

For $f_p\in L^2(P)^d$, let $(u_\eps^p,p_\eps^p)$ solve \eqref{eq:micro}
with $f_f=0$ and $\int_D\eta p_\eps^p=0$. Then
\begin{equation}\label{ms:12.3}
 \begin{aligned}
 \eps^{-1}\|\nabla u_\eps^p\|_{L^2(\Omega_\eps)}
 +\eps^{-2}\|u_\eps^p\|_{L^2(P)}
 +\eps^{-3/2}\|u_\eps^p\|_{L^2(\Gamma)}
 &\le C\|f_p\|_{L^2(P)},\\
 \|\widetilde p_\eps^p\|_{L^2(P)}
 +\eps^{-1}\|p_\eps^p\|_{L^2(D)}
 &\le C\|f_p\|_{L^2(P)}.
 \end{aligned}
\end{equation}
The first line of \eqref{ms:12.3} follows by testing \eqref{eq:micro}
with $u_\eps^p$ and using \eqref{eq:pore}. 
To see the second line, note that  for any
$\phi\in H^1_0(\Omega_\eps)^d$, the weak formulation and
\eqref{eq:pore} give
\[
 \left|\int_{\Omega_\eps}p_\eps^p\,\diver\phi\right|
 \le C\eps\|f_p\|_{L^2(P)}\|\nabla\phi\|_{L^2(\Omega_\eps)}.
\]
Applying Lemma~\ref{lemma-L} to
$p_\eps^p-\langle p_\eps^p\rangle_{\Omega_\eps}$ and using
$\int_D\eta p_\eps^p=0$, we obtain
$\|p_\eps^p\|_{L^2(\Omega_\eps)}\le C\|f_p\|_{L^2(P)}$.
Jensen's inequality gives the same bound for $\widetilde p_\eps^p$
in $L^2(P)$. The estimate in $D$ follows from \eqref{C}.

Extend $Z$ and $q_Z$ by zero to $P$. Let 
\begin{equation}\label{ms:12.4}
 w_\eps=u_\eps-u_\eps^p-Z\quad \text{ and } \quad
 \pi_\eps=p_\eps-p_\eps^p-q_Z.
\end{equation}
Since $Z=0$ on $\Gamma$, we have $Z,w_\eps\in\Veps$. Subtracting the
weak equation for $(u_\eps^p,p_\eps^p)$ from that for $(u_\eps,p_\eps)$
and integrating \eqref{ms:11.1} by parts over $D$, we obtain
\begin{equation}\label{ms:12.5}
 \int_{\Omega_\eps} \nabla w_\eps : \nabla \psi -\int_{\Omega_\eps}\pi_\eps\,\diver\psi
 =-\int_\Gamma t_Z\cdot\psi\dd\sigma
 \quad\text{for }\psi\in H^1_0(\Omega_\eps)^d.
\end{equation}
Testing with $w_\eps$ and applying \eqref{eq:pore} gives the velocity
bounds below. For the pressure, use \eqref{C} in $D$. %, where
 %$\int_D\eta\pi_\eps=0$ and the equations are homogeneous. 
As a result, we obtain
\begin{equation}\label{ms:12.6}
 \|\nabla w_\eps\|_{L^2(\Omega_\eps)}+\eps^{-1}\|w_\eps\|_{L^2(P)}
 +\eps^{-1/2}\|w_\eps\|_{L^2(\Gamma)}+\|\pi_\eps\|_{L^2(D)}
 \le C\sqrt\eps\|t_Z\|_{L^2(\Gamma)}.
\end{equation}
The first estimate in \eqref{eq:intro-zero-rates} now follows from \eqref{ms:12.3},
\eqref{ms:12.4}, and  \eqref{ms:12.6}.% and the Poincar\'e inequality in $\Omega$.

The pair $(u_\eps-Z,p_\eps-q_Z)$ satisfies the homogeneous Stokes
equations in $D$. Thus, 
\begin{equation}\label{ms:12.7}
 u_\eps-Z=\Sop(u_\eps|_\Gamma)\quad\text{in }D.
\end{equation}
By \eqref{eq:Sbound-1} and the trace estimates in \eqref{ms:12.3} and
\eqref{ms:12.6}, this gives the second estimate in \eqref{eq:intro-zero-rates}.

Let $z_\eps=\eps^{-1}w_\eps$ and extend it by zero through $S_\eps$.
It follows from \eqref{ms:12.6} that
\begin{equation}\label{ms:12.8}
 \eps\|\nabla z_\eps\|_{L^2(\Omega_\eps)}^2
 +\eps^{-1}\|z_\eps\|_{L^2(P)}^2+\|z_\eps\|_{L^2(\Gamma)}^2
 \le C\|t_Z\|_{L^2(\Gamma)}^2.
\end{equation}
By \eqref{ms:12.8}, Proposition~\ref{prop:compact} applies with
$b_\eps=z_\eps$ and $M=\|t_Z\|_{L^2(\Gamma)}$. Along a subsequence,
\begin{equation}\label{ms:12.9}
 z_\eps\twoweak z,\qquad
 \eps\nabla z_\eps\twoweak D_{n(s)}z,\qquad
 z_\eps|_\Gamma\twoweak z(s,y,0),
\end{equation}
where $z(s,\cdot,\cdot)\in\En_{n(s)}$ for a.e.\ $s\in\Gamma$.
The first two convergences hold on every fixed strip.

For a smooth skew tensor $\Psi$ on $\Gamma\times\T^d\times\R$ with
compact support in $t$, let $\phi_\eps$ and $\phi$ be given by
\eqref{eq:rawtest} and \eqref{eq:recovery}, respectively. Let
$c_0=\dist(\overline{B'},\partial Y)$. By \eqref{eq:geometry},
\eqref{eq:lifting} and \eqref{RY}, $\phi_\eps=\phi_\eps^{\rm raw}$
for $|\rho|<c_0\eps$. Since $h_n(y)\le-c_0$ on $\overline{B'}$,
it follows from \eqref{eq:Rn} that
$\phi_i(s,y,0)=D_{n(s),k}\Psi_{ki}(s,y,0)$. Thus \eqref{eq:chain} gives
\begin{equation}\label{ms:12.10}
 \phi_\eps(s)=\phi(s,s/\eps,0)+O_\Psi(\eps)\quad\text{on }\Gamma.
\end{equation}
Choose $R>0$ as in Proposition~\ref{prop:recovery} so that
$\supp\phi_\eps\subset U_{\eps,R}$ and $\supp\phi\subset X_R$.
Since $\phi_\eps\in\Veps$, taking $\psi=\phi_\eps$ in \eqref{ms:12.5}
and using $w_\eps=\eps z_\eps$ and $d\mu_\eps=\eps^{-1}dx$, we see that
\[
 \int_{U_{\eps,R}}(\eps\nabla z_\eps):(\eps\nabla\phi_\eps)\dd\mu_\eps
 =-\int_\Gamma t_Z\cdot\phi_\eps\dd\sigma.
\]
Use weak--strong pairing in the volume integral and
\eqref{ms:12.10} and \eqref{eq:surfaceavg} on $\Gamma$.
%, approximating
%$t_Z$ by smooth functions in $L^2(\Gamma)^d$. 
Note that  the average of
$\phi(s,\cdot,0)$ is tangential by the argument following
\eqref{eq:Tdef}.
 As a result, we obtain 
\[
 \int_\Gamma\int_\Cyl D_{n(s)}z:D_{n(s)}\phi\dd y\dd t\dd\sigma(s)
 =\int_\Gamma\tau(s)\cdot\int_Y\phi(s,y,0)\dd y\dd\sigma(s).
\]
Take $\Psi(s,y,t)=\zeta(s)\Psi_0(y,t)$, where $\zeta\in C^\infty(\Gamma)$
and $\Psi_0$ belongs to the countable family of Proposition~\ref{prop:density}.
As in the proof of Proposition~\ref{prop:identification}, localization and density,
together with \eqref{eq:anchor}, show that $z(s,\cdot,\cdot)$ satisfies
\eqref{ms:11.3} with $n=n(s)$ and $\xi=\tau(s)$ for a.e.\ $s\in\Gamma$.
Uniqueness in \eqref{ms:11.3} gives
\begin{equation}\label{ms:12.11}
 z(s,y,t)=\alpha_{n(s),\tau(s)}(y,t)=:\alpha(s,y,t).
\end{equation}
Thus \eqref{ms:12.9} holds for the full sequence. Taking surface tests
independent of $y$ and using \eqref{ms:11.4}, we obtain
\[
 z_\eps|_\Gamma\weak\int_Y\alpha(s,y,0)\dd y=\ell(s)
 \quad\text{in }L^2(\Gamma)^d.
\]
Since $\eps^{-1}u_\eps^p|_\Gamma\to0$ in $L^2(\Gamma)^d$ by
\eqref{ms:12.3}, this proves the first limit in \eqref{eq:intro-zero-free}.
By \eqref{ms:12.7} and \eqref{eq:Scompact},
\[
 \eps^{-1}(u_\eps-Z)=\Sop(\eps^{-1}u_\eps|_\Gamma)
 \longrightarrow\Sop(\ell)=U_1\quad\text{in }L^2(D)^d.
\]

For the pressures $\eps^{-1}(p_\eps-q_Z)$, apply \eqref{C} and
\eqref{eq:pressure-interior} to differences of the rescaled pairs.
The velocity convergence makes the pressures Cauchy in $H^{-1}(D)$
and $L^2_{\rm loc}(D)$. Their limit has gradient $\Delta U_1$ and
zero $\eta$-mean, hence is $Q_1$. This proves Theorem~\ref{thm:intro-free-zero}.

%%%%%%%%%%%%%%%%%%%%%%%%%

\subsection{Energy and size of the shear layer}

\begin{proposition}\label{ms:t12.2}
The convergences in \eqref{ms:12.9} are strong in the two-scale sense.
Moreover,
\begin{equation}\label{ms:12.12}
 \begin{aligned}
 \lim_{\eps\to0}\eps^{-1}\|\nabla(u_\eps-Z)\|_{L^2(\Omega_\eps)}^2
 &=\int_\Gamma\tau\cdot\ell\dd\sigma,\\
 \lim_{\eps\to0}\eps^{-3}\|u_\eps\|_{L^2(P)}^2
 &=\int_\Gamma\int_{-\infty}^0\int_Y|\alpha(s,y,t)|^2\dd y\dd t\dd\sigma(s),
 \end{aligned}
\end{equation}
where $\tau=\partial_n Z$, $\ell = \mathsf L(n) \tau$, and $\alpha$ is given by \eqref{ms:12.11}.
\end{proposition}

\begin{proof}
Taking $\psi=z_\eps=\eps^{-1} (u_\eps-u_\eps^p -Z)$ in \eqref{ms:12.5} and using the weak convergence
of $z_\eps|_\Gamma$ to $\ell$ in $L^2(\Gamma)^d$, we obtain from
\eqref{ms:11.2}--\eqref{ms:11.4} and $\ell\cdot n=0$ that
\[
 \eps\int_{\Omega_\eps}|\nabla z_\eps|^2
 =-\int_\Gamma t_Z\cdot z_\eps\dd\sigma
 \longrightarrow\int_\Gamma\tau\cdot\ell\dd\sigma
 =\int_\Gamma\int_\Cyl|D_{n(s)}\alpha|^2\dd y\dd t\dd\sigma(s),
\]
which, together with \eqref{ms:12.3}
and \eqref{ms:12.4}, gives 
the first limit in \eqref{ms:12.12}.

For fixed $\Psi$, the tests in Proposition~\ref{prop:recovery}
are supported in one rescaled strip. Expanding the square and using
the energy limit above, \eqref{ms:12.9} and \eqref{eq:recovery} gives
\begin{equation}\label{ms:12.13}
 \lim_{\eps\to0}\eps\|\nabla(z_\eps-\phi_\eps)\|_{L^2(\Omega_\eps)}^2
 =\int_\Gamma\|D_{n(s)}(\alpha-\phi)\|_{L^2(\Cyl)}^2\dd\sigma.
\end{equation}
We claim that the right-hand side of \eqref{ms:12.13} can be made
arbitrarily small. Indeed, let $\mathcal M$ be the subspace of
$L^2(\Gamma\times\Cyl)^{d\times d}$ consisting of the fields $D_{n(s)}\phi$
in \eqref{eq:recovery}. For $A\in\mathcal M^\perp$, take
$\Psi(s,y,t)=\zeta(s)\Psi_0(y,t)$, where $\zeta\in C^\infty(\Gamma)$
and $\Psi_0$ belongs to the countable family of Proposition~\ref{prop:density}.
Localizing in $s$ and using the density of the corresponding fields in
$\En_{n(s)}$, we obtain
\[
 \int_\Cyl A(s,y,t):D_{n(s)}v(y,t)\dd y\dd t=0
 \quad\text{for a.e.\ }s\in\Gamma\text{ and all }v\in\En_{n(s)}.
\]
Taking $v=\alpha(s,\cdot,\cdot)$ and integrating in $s$, we obtain
$A\perp D_{n(s)}\alpha$. Hence
$D_{n(s)}\alpha\in(\mathcal M^\perp)^\perp=\overline{\mathcal M}$.

To prove the second limit in \eqref{ms:12.12}, it suffices by
\eqref{ms:12.3} and \eqref{ms:12.4} to show that
\[
 \lim_{\eps\to0}\eps^{-1}\|z_\eps\|_{L^2(P)}^2
 =\int_\Gamma\|\alpha(s)\|_{L^2(t<0)}^2\dd\sigma.
\]
For fixed $\Psi$, we use \eqref{co-1} and apply \eqref{eq:layeravg}
to $\ind_{\{t<0\}}|\phi|^2$ to obtain
\[
 \lim_{\eps\to0}\eps^{-1}\|\phi_\eps\|_{L^2(P)}^2
 =\int_\Gamma\|\phi(s)\|_{L^2(t<0)}^2\dd\sigma.
\]
By \eqref{eq:pore}, \eqref{eq:anchor} and \eqref{ms:12.13},
\[
 \limsup_{\eps\to0}\eps^{-1}\|z_\eps-\phi_\eps\|_{L^2(P)}^2
 +\int_\Gamma\|\alpha(s)-\phi(s)\|_{L^2(t<0)}^2\dd\sigma
 \le C\int_\Gamma\|D_{n(s)}(\alpha-\phi)\|_{L^2(\Cyl)}^2\dd\sigma.
\]
The right-hand side can be made arbitrarily small by the choice of
$\Psi$. The second limit in \eqref{ms:12.12} follows by the triangle
inequality.

We next prove the strong two-scale convergence in \eqref{ms:12.9}.
For each $R>0$, \eqref{eq:pore} and integration along normals as in
the proof of Proposition~\ref{prop:compact} give
\[
 \|z_\eps-\phi_\eps\|_{L^2(U_{\eps,R},\mu_\eps)}^2
 +\|\eps\nabla(z_\eps-\phi_\eps)\|_{L^2(U_{\eps,R},\mu_\eps)}^2
 \le C_R\eps\|\nabla(z_\eps-\phi_\eps)\|_{L^2(\Omega_\eps)}^2.
\]
The corresponding estimate for $\alpha-\phi$ follows from \eqref{eq:anchor}
and the inclusion $X_R\subset\Gamma\times\Cyl$. Using \eqref{eq:recovery}
and \eqref{ms:12.13}, the same argument yields
\[
 \|z_\eps\|_{L^2(U_{\eps,R},\mu_\eps)}\longrightarrow\|\alpha\|_{L^2(X_R)}
 \qquad \text{ and } \qquad
 \|\eps\nabla z_\eps\|_{L^2(U_{\eps,R},\mu_\eps)}
 \longrightarrow\|D_{n(s)}\alpha\|_{L^2(X_R)}.
\]
For the traces, we have
$\|\phi_\eps\|_{L^2(\Gamma)}\to\|\phi(\cdot,\cdot,0)\|_{L^2(\Gamma\times Y)}$
by \eqref{ms:12.10} and \eqref{eq:surfaceavg}. The trace estimates in
\eqref{eq:pore} and \eqref{eq:anchor}, together with \eqref{ms:12.13}, then
give $\|z_\eps\|_{L^2(\Gamma)}\to\|\alpha(\cdot,\cdot,0)\|_{L^2(\Gamma\times Y)}$.
The strong two-scale convergence in \eqref{ms:12.9} follows by
Definition~\ref{two-d}.
\end{proof}

\begin{remark}\label{ms:t12.3}
If $\tau\not\equiv0$, both limits in \eqref{ms:12.12} are positive.
Indeed, $\int_\Gamma\tau\cdot\ell\dd\sigma>0$ by \eqref{ms:11.4}
and Lemma~\ref{ms:t12.1}. If the second limit were zero, $\alpha$ would
vanish for $t<0$ and hence have zero trace at $t=0$ by \eqref{eq:char}.
This would give $\ell=0$ by \eqref{ms:11.4}, contradicting the positivity
of the first limit. Thus $\|u_\eps\|_{L^2(P)}$ is of order $\eps^{3/2}$
and $\|\eps^{-2}u_\eps\|_{L^2(P)}\to\infty$. Hence, the weak convergence
in \eqref{eq:intro-zero-local} is necessarily local in $P$.

If $\tau=0$, then $P_\Gamma=q_Z|_\Gamma\in H^{1/2}(\Gamma)$ and
$\lambda=0$ by \eqref{ms:11.8}. In particular, $P_*\in H^1(P)$.
By \eqref{ms:12.4}, \eqref{ms:12.5} and integration by parts,
\[
 \int_{\Omega_\eps} \nabla (u_\eps-Z): \nabla \phi=\int_{P_\eps}G_*\cdot\phi
 \qquad\text{for }\phi\in\Veps,
\]
where $G_*=f_p-\nabla P_*$. Thus the problem is reduced to the case where
the forcing is supported entirely in $P_\eps$.
Since $\diver(KG_*)=0$, \eqref{eq:Darcy} with $f_p$ replaced by $G_*$
has the solution $P_0=0$ and $G=G_*$. By \eqref{ms:13.1} and periodic
averaging, the weak velocity limit in \eqref{eq:intro-zero-local} holds
in $L^2(P)^d$, and one may take $P'=P$ in \eqref{eq:intro-zero-correctors}.
\end{remark}

%%%%%%%%%%%%%%%%%%%%%%%%%

%\section{The Darcy limit and the surface flux}\label{ms:s13}

\section{Proof of Theorem~\ref{thm:intro-porous-zero}}\label{ms:s13}

To prove Theorem~\ref{thm:intro-porous-zero}, we again separate the
two forces. In $P$, \eqref{ms:12.4} gives $u_\eps=u_\eps^p+w_\eps$ and
$\widetilde p_\eps=\widetilde p_\eps^p+\widetilde\pi_\eps$.
Let $P_0$ and $G$ be given by \eqref{eq:Darcy}. We first observe that
\begin{equation}\label{ms:13.1}
 \|\widetilde p_\eps^p-P_0\|_{L^2(P)}
 +\|\eps^{-2}u_\eps^p-W^\eps G\|_{L^2(P)}
 +\|\eps^{-1}\nabla u_\eps^p-(\nabla_y W^j)^\eps G_j\|_{L^2(P)}
 \longrightarrow 0.
\end{equation}
For smooth $f_p$, the pressure and velocity bounds follow directly  from
\eqref{eq:pressure-filled} and \eqref{eq:porousrate}. The gradient
error is at most $C\sqrt\eps\|G\|_{W^{2,\infty}(P)}$ by
\eqref{eq:Derrors} and \eqref{eq:Bbounds}--\eqref{eq:rbounds},
since $\nabla\chi_\eps$ is $O(\eps^{-1})$ on a strip of volume $O(\eps)$.
For general $f_p$ in $L^2$, use a density argument, \eqref{ms:12.3}, boundedness of
$W,\nabla_y W$ and $\|\nabla P_0\|_2\le C\|f_p\|_2$ from \eqref{eq:Darcy}.

\subsection{Test fields with prescribed trace}

To pair the divergence of a test field with the extended pressure,
we first construct columns of trace $K^j$. Take $f_p=e_j$, $f_f=0$
in \eqref{eq:araw} and \eqref{eq:A}, so $P_0=0$ and $G=e_j$.
Writing 
$$
V_\eps^{j,\rm raw}=\eps^{-2}a_\eps^{\rm raw}|_P \quad \text{ and } \quad
V_\eps^j=\eps^{-2}A_\eps|_P,
$$ we have
\begin{equation}\label{ms:13.2}
 (V_\eps^{j,\rm raw})_i=K_{ij}+\eps\partial_{x_k}\{\chi_\eps\Phi_{ki}^{j,\eps}\}
 \qquad\text{and}\qquad V_\eps^j=R_\eps V_\eps^{j,\rm raw}.
\end{equation}
Both fields are divergence free in $P$ and have trace $K^j=Ke_j$ on $\Gamma$.
Moreover, $V_\eps^j=0$ in $S_\eps$, and
\begin{equation}\label{ms:13.3}
 \|V_\eps^j\|_{L^\infty(P)}+\eps\|\nabla V_\eps^j\|_{L^\infty(P)}\le C,
 \qquad V_\eps^j=W^{j,\eps}\quad\text{in }P\setminus U_{\eps,R}
\end{equation}
for a sufficiently large fixed $R$. Indeed, by \eqref{eq:aexp},
\begin{equation}\label{V-1}
 (V_\eps^{j,\rm raw})_i
 =\chi_\eps W_i^{j,\eps}+(1-\chi_\eps)K_{ij}
 +\eps(\partial_{x_k}\chi_\eps)\Phi_{ki}^{j,\eps}.
\end{equation}
The bound in \eqref{ms:13.3} for $V_\eps^{j,\rm raw}$ follows from
the regularity of $W$ and $\Phi$ after \eqref{eq:potential} and the choice
of $\chi_\eps$. In the cell coordinates $x=\eps(k+y)$, the first term in \eqref{V-1}
vanishes on $B$, while the other two are uniformly bounded in
$C^{1,\alpha}(\overline B)$. Taking $p>d$ and $1-1/p<\alpha<1$, we
obtain uniform bounds for the cell correction and its first derivatives
in $y$ by \eqref{est-L1} and Sobolev embedding. For $R>2L+\sqrt d$,
$\chi_\eps\equiv1$ on every cell meeting $P\setminus U_{\eps,R}$.
On each such cell $V_\eps^{j,\rm raw}=W^{j,\eps}$, so the correction vanishes.

\begin{lemma}\label{ms:t13.1}
For $F\in H^1(P)^d$, there exists $\phi_\eps\in H^1_0(\Omega_\eps)^d$
with trace $KF$ on $\Gamma$ such that, upon extending $\phi_\eps$ by
zero in the solids, we have
\begin{equation}\label{ms:13.4}
 \begin{gathered}
 \|\phi_\eps\|_{H^1(D)}+\|\nabla(\phi_\eps-V_\eps^jF_j)\|_{L^2(P)}
 \le C\|F\|_{H^1(P)},\\
 \int_{P_\eps}r\diver\phi_\eps=\int_P\widetilde r\diver(KF)
 \qquad\text{for any }r\in L^2(P_\eps).
 \end{gathered}
\end{equation}
\end{lemma}

\begin{proof}
By \eqref{ms:13.3} and the uniform $L^2$ bound for the cell-average extension
$r\mapsto\widetilde r$, the Riesz representation theorem gives a unique
$h_\eps\in L^2(P_\eps)$ such that
\begin{equation}\label{H-0}
 \int_{P_\eps}rh_\eps=\int_P\widetilde r\,(K^j-V_\eps^j)\cdot\nabla F_j
\end{equation}
for all $r\in L^2(P_\eps)$. Extend $h_\eps$ by zero to $P$. We claim that
\begin{equation}\label{ms:13.5}
 \|h_\eps\|_{L^2(P)}+\eps^{-1}\|h_\eps\|_{(H^1(P))'}
 \le C\|\nabla F\|_{L^2(P)}.
\end{equation}
The first bound follows readily by taking $r=h_\eps|_{P_\eps}$ in \eqref{H-0}.
For $k\in I_\eps$, taking $r=\ind_{\eps(k+Y_f)}$ gives
$\widetilde r=\ind_{\eps(k+Y)}$ and hence
\[
 \int_{\eps(k+Y)}h_\eps=\int_{\eps(k+Y)}(K^j-V_\eps^j)\cdot\nabla F_j
 =\int_{\eps(k+Y)}(K^j-V_\eps^{j,\rm raw})\cdot\nabla F_j,
\]
where we have used the facts that
$V_\eps^{j,\rm raw}-V_\eps^j$ is solenoidal and vanishes
near the cell boundary. Hence $h_\eps-(K^j-V_\eps^{j,\rm raw})\cdot\nabla F_j$
has zero mean on each retained cell. It vanishes elsewhere by the
definition of $h_\eps$, and its $L^2(P)$ norm is bounded by
$C\|\nabla F\|_{L^2(P)}$. By subtracting the cell means of $\psi\in H^1(P)$
and applying Poincar\'e's inequality we obtain 
\begin{equation}\label{H-11}
 \left|\int_P\{h_\eps-(K^j-V_\eps^{j,\rm raw})\cdot\nabla F_j\}\psi\right|
 \le C\eps\|\nabla F\|_{L^2(P)}\|\nabla\psi\|_{L^2(P)}.
\end{equation}
Since $\chi_\eps$ vanishes near $\Gamma$, integration by parts in
\eqref{ms:13.2} and the skew symmetry in \eqref{eq:potential} give, for
$F\in C^\infty(\overline P)^d$,
\begin{equation}\label{H-12}
 \int_P(K^j-V_\eps^{j,\rm raw})\cdot\nabla F_j\,\psi
 =\eps\int_P\chi_\eps\Phi^{j,\eps}_{ki}\,\partial_{x_i}F_j\,\partial_{x_k}\psi.
\end{equation}
By a density argument  the identity holds for all $F\in H^1(P)^d$.
The second bound in  \eqref{ms:13.5} follows from \eqref{H-11}-\eqref{H-12}.
We also obtain  $\int_P h_\eps=0$ by letting $\psi=1$ in \eqref{H-11}-\eqref{H-12}.

Let $(v,q)\in H^1_0(P)^d\times L^2(P)$ solve
$-\Delta v+\nabla q=0$, $\diver v=h_\eps$ in $P$, with $\int_Pq=0$.
By the standard Stokes estimate and \eqref{ms:13.5},
$$
\|\nabla v\|_{L^2(P)}\le C\|h_\eps\|_{L^2(P)}\le C\|\nabla F\|_{L^2(P)}.
$$
For $f\in L^2(P)^d$, let $(z_f,q_f)$ solve
$-\Delta z_f+\nabla q_f=f$, $\diver z_f=0$ in $P$, with $z_f=0$ on
$\Gamma$ and $\int_Pq_f=0$. Testing the two systems with $z_f$ and $v$,
respectively, we obtain 
\begin{equation}\label{H-13}
\int_P v\cdot f=-\int_P h_\eps q_f.
\end{equation}
 Since
$\|q_f\|_{H^1(P)}\le C\|f\|_{L^2(P)}$ as in \eqref{H2}, it follows
from \eqref{H-13} and \eqref{ms:13.5} by duality that
\[
 \|v\|_{L^2(P)}\le C\|h_\eps\|_{(H^1(P))'}\le C\eps\|\nabla F\|_{L^2(P)}.
\]
Since $\diver v=0$ on $S_\eps$, the restriction of Lemma~\ref{lemma-L}
gives $v_\eps\in H^1_0(P)^d$ vanishing in $S_\eps$ with
$\diver v_\eps=h_\eps$. The factor $\eps$  compensates
for the cost of the cell liftings in \eqref{eq:physicalLift}, giving
\[
 \|\nabla v_\eps\|_{L^2(P)}
 \le C\big(\|\nabla v\|_{L^2(P)}+\eps^{-1}\|v\|_{L^2(P)}\big)
 \le C\|\nabla F\|_{L^2(P)}.
\]

Finally, let $\phi_\eps=V_\eps^j F_j+v_\eps$ in $P$ and extend its trace $KF$
to $D$ with zero outer trace and $\|\phi_\eps\|_{H^1(D)}\le C\|F\|_{H^1(P)}$.
Then $\phi_\eps\in H^1_0(\Omega_\eps)^d$. Since $V_\eps^j$ are
solenoidal and vanish in $S_\eps$, the definition of $h_\eps$ gives
\[
 \int_{P_\eps}r\diver\phi_\eps
 =\int_{P_\eps}r(V_\eps^j\cdot\nabla F_j+h_\eps)
 =\int_P\widetilde r\diver(KF).\qedhere
\]
\end{proof}

%%%%%%%%%%%%%%%%%%%

\subsection{The boundary functional}

\begin{proposition}\label{ms:t13.2}
Let $w_\eps$ and $\pi_\eps$ be given by \eqref{ms:12.4}.
For $F\in H^1(P)^d$, define
\begin{equation}\label{ms:13.6}
 \mathcal J_\eps(F)=\int_P\widetilde\pi_\eps\diver(KF)
 -\eps^{-2}\int_P w_\eps\cdot F\quad \text{ and } \quad
 \mathcal J(F)=\int_\Gamma t_Z\cdot\Mat(n)F\dd\sigma.
\end{equation}
Then $\mathcal J_\eps\to\mathcal J$ in the norm of $(H^1(P)^d)'$.
\end{proposition}

\begin{proof}
Suppose first that $F\in C^\infty(\overline P)^d$.
Let $\phi_\eps$ be as in Lemma~\ref{ms:t13.1}. Taking $r=\pi_\eps$ in
\eqref{ms:13.4} and using \eqref{ms:12.5}, we obtain
\begin{equation}\label{ms:13.7}
 \begin{aligned}
 \mathcal J_\eps(F)
 &=\int_\Gamma t_Z\cdot KF\dd\sigma+\int_P\nabla w_\eps:\nabla\phi_\eps
 -\eps^{-2}\int_P w_\eps\cdot F\\
 &\quad+\int_D\{\nabla w_\eps:\nabla\phi_\eps-\pi_\eps\diver\phi_\eps\}.
 \end{aligned}
\end{equation}
In $P$, write $\phi_\eps=V_\eps^jF_j+v_\eps$. Then
$\nabla\phi_\eps=F_j\nabla V_\eps^j+V_\eps^j\otimes\nabla F_j+\nabla v_\eps$.

Extend the cell stress $M^j$ by zero in $B$. Using \eqref{eq:cell-test}
with $G=F$, $\phi=w_\eps$ and $\diver w_\eps=0$ gives
\begin{equation}\label{ms:13.8}
 \begin{aligned}
 &\int_P F_j\nabla V_\eps^j:\nabla w_\eps-\eps^{-2}\int_P\chi_\eps w_\eps\cdot F\\
 &\qquad=\eps^{-1}\int_P F_j E_\eps^j:\nabla w_\eps
 -\eps^{-1}\int_P M^{j,\eps}:(w_\eps\otimes\nabla(\chi_\eps F_j)),
 \end{aligned}
\end{equation}
where $E_\eps^j=\eps\nabla V_\eps^j-\chi_\eps(\nabla_y W^j)^\eps$.
Fix $R>\max\{2L+\sqrt d,R_0\}$, where $R_0$ is given by \eqref{eq:qbound}.
By \eqref{ms:13.3}, $E_\eps^j$ is uniformly bounded and vanishes in
$P\setminus U_{\eps,R}$. The profiles $\ind_{\{t<0\}}$, $\nabla_y W^j$
and $M^j$ are bounded and continuous off sets of product measure zero.
Thus \eqref{eq:Arecovery} with $G=e_j$, Lemma~\ref{lem:equid} and the approximation
following Proposition~\ref{prop-c} give
\begin{equation}\label{ms:13.9}
 E_\eps^j\twostrong D_{n(s)}q_{n(s),e_j}-\chi\nabla_y W^j
 \qquad\text{on }P\cap U_{\eps,R}.
\end{equation}

Let $t=\rho(x)/\eps$ and $n=n(s(x))$. Substituting \eqref{ms:13.8}
into \eqref{ms:13.7} and using $\eps\nabla\chi_\eps=\chi'(t)n$,
$w_\eps=\eps z_\eps$ and $d\mu_\eps=\eps^{-1}dx$, we obtain
\begin{equation}\label{ms:13.10}
 \begin{aligned}
 \mathcal J_\eps(F)-\int_\Gamma t_Z\cdot KF\dd\sigma
 &=\int_{P\cap U_{\eps,R}}\Big\{-(1-\chi(t))z_\eps\cdot F
 -\chi'(t)F_jM^{j,\eps}:(z_\eps\otimes n)\\
 &\qquad\quad\qquad\qquad+F_jE_\eps^j:(\eps\nabla z_\eps)\Big\}\dd\mu_\eps
 +\mathcal E_\eps(F).
 \end{aligned}
\end{equation}
The remainder $\mathcal E_\eps(F)$ consists of the integral over $D$ in \eqref{ms:13.7}
and the terms involving $\nabla F_j$ or $\nabla v_\eps$ in $P$.
Since $M^j$ is bounded, \eqref{ms:12.6}, \eqref{ms:13.3} and
\eqref{ms:13.4} give
\[
 |\mathcal E_\eps(F)|\le C\sqrt\eps\|t_Z\|_{L^2(\Gamma)}\|F\|_{H^1(P)}.
\]
Integration along normals, as in the proof of Lemma~\ref{lem:Arecovery}, yields
\[
 \|F-F(s(\cdot))\|_{L^2(P\cap U_{\eps,R},\mu_\eps)}
 \le C_R\sqrt\eps\|\nabla F\|_{L^2(P)}.
\]
Thus, by \eqref{ms:12.8}, replacing $F(x)$ by $F(s(x))$ in
\eqref{ms:13.10} costs at most
$C\sqrt\eps\|t_Z\|_{L^2(\Gamma)}\|\nabla F\|_{L^2(P)}$.
By \eqref{c-1} we conclude that
\begin{equation}\label{ms:13.11}
 |\mathcal J_\eps(F)|\le C\|t_Z\|_{L^2(\Gamma)}
 \big(\|F\|_{L^2(\Gamma)}+\sqrt\eps\|F\|_{H^1(P)}\big).
\end{equation}

Write $n=n(s)$, $\xi=F(s)$ and $\tau=\tau(s)$. After this replacement,
the first two terms in the strip integral of \eqref{ms:13.10} pair
$z_\eps$ with the sample of $-f_{n,\xi}$ from \eqref{eq:loadcoeff}.
By \eqref{ms:13.9} the
coefficient of $\eps\nabla z_\eps$ converges strongly in the two-scale
sense to $-A_{n,\xi}$. Both limiting coefficients vanish outside
$-R<t<0$. Thus \eqref{ms:12.9} and \eqref{ms:12.11} give
\begin{equation}\label{ms:13.12}
 \begin{aligned}
 &\lim_{\eps\to0}\left\{\mathcal J_\eps(F)-\int_\Gamma t_Z\cdot KF\dd\sigma\right\}\\
 &\qquad=-\int_\Gamma\int_\Cyl \Big\{f_{n,\xi}\cdot\alpha_{n,\tau}
 +A_{n,\xi}:D_n\alpha_{n,\tau}\Big\}\dd y\dd t\dd\sigma(s)\\
 &\qquad=-\int_\Gamma\Fcal_{n,\xi}(\alpha_{n,\tau})\dd\sigma(s).
 \end{aligned}
\end{equation}
For any $\xi\in\R^d$, testing \eqref{eq:layerweak} with $\alpha_{n,\tau}$
and \eqref{ms:11.3} with $\beta_{n,\xi}$ gives
\begin{equation}\label{ms:13.13}
 \begin{aligned}
 \Fcal_{n,\xi}(\alpha_{n,\tau})
 &=\int_\Cyl D_n\beta_{n,\xi}:D_n\alpha_{n,\tau}
 =\tau\cdot\int_Y\beta_{n,\xi}(y,0)\dd y\\
 &=\tau\cdot(\Mat(n)-K)\xi=-t_Z\cdot(\Mat(n)-K)\xi,
 \end{aligned}
\end{equation}
where the last two equalities follow from \eqref{eq:Tdef},
\eqref{ms:11.2} and \eqref{eq:flux}. Combining \eqref{ms:13.12} and
\eqref{ms:13.13}, we obtain $\mathcal J_\eps(F)\to\mathcal J(F)$ for
$F\in C^\infty(\overline P)^d$. Since the bound in \eqref{ms:13.11}
is uniform in $\eps$, both \eqref{ms:13.11} and the convergence extend
by a density argument  to all $F\in H^1(P)^d$.

To see that convergence is uniform on the unit ball, take any
$\eps_i\to0$ and any $F_i$ in that ball. Along a subsequence
$F_i\weak F$ in $H^1(P)^d$ and $F_i\to F$ in $L^2(\Gamma)^d$.
Then \eqref{ms:13.11} gives $\mathcal J_{\eps_i}(F_i-F)\to0$.
Since $\mathcal J_{\eps_i}(F)\to\mathcal J(F)$ and
$\mathcal J(F_i)\to\mathcal J(F)$, the claim follows.
\end{proof}

%%%%%%%%%%%%%%%%%%%%%

\subsection{Pressure and normal flux}

Let $H$ be the $K$-harmonic function with Dirichlet data $P_\Gamma$
 in Lemma~\ref{lem:darcy-dirichlet}.
For $g\in L^2(P)$,  let $ \psi\in H^2(P)\cap H^1_0(P)$ solve
$\diver(K\nabla\psi)=g$, with $\|\psi\|_{H^2(P)}\le C\|g\|_{L^2(P)}$.
Since $\diver w_\eps=0$ in $P$ and $\nabla\psi=n\partial_n\psi$ on
$\Gamma$, \eqref{ms:13.6}, \eqref{eq:intro-zero-data} and
\eqref{eq:darcy-harmonic-green} yield
\begin{equation}\label{ms:13.14}
 \mathcal J_\eps(\nabla\psi)=\int_P\widetilde\pi_\eps g \qquad \text{ and } \qquad
 \mathcal J(\nabla\psi)
 =\int_\Gamma P_\Gamma\,n\cdot K\nabla\psi\dd\sigma=\int_P Hg.
\end{equation}
Taking the supremum over $\|g\|_{L^2(P)}\le1$ and using
\eqref{ms:13.11} and the $H^2$ estimate yields
\begin{equation}\label{eq:porous-shear-bound}
 \|\widetilde\pi_\eps\|_{L^2(P)}
 \le C\|t_Z\|_{L^2(\Gamma)}\le C\|f_f\|_{L^2(D)}.
\end{equation}
Applying the same argument to $\widetilde\pi_\eps -H$ and using
Proposition~\ref{ms:t13.2} gives
\begin{equation}\label{ms:13.15}
 \|\widetilde\pi_\eps-H\|_{L^2(P)}
 \le C\|\mathcal J_\eps-\mathcal J\|_{(H^1(P)^d)'}\longrightarrow0.
\end{equation}
By \eqref{ms:13.1} and \eqref{ms:13.15}, $\widetilde p_\eps\to P_0+H=P_*$
in $L^2(P)$, proving the first limit in \eqref{eq:intro-zero-local}.

For $F\in H^1(P)^d$, it follows from \eqref{ms:13.6}, \eqref{ms:13.15}
and Proposition~\ref{ms:t13.2} that
\begin{equation}\label{ms:13.16}
 \eps^{-2}\int_P w_\eps\cdot F\longrightarrow\int_P H\diver(KF)
 -\int_\Gamma t_Z\cdot\Mat(n)F\dd\sigma
\end{equation}
uniformly for $\|F\|_{H^1(P)}\le1$. By \eqref{ms:13.1} and periodic
averaging, $\eps^{-2}u_\eps^p\weak KG$ in $L^2(P)^d$, with convergence
in the norm of $(H^1(P)^d)'$ by compactness. Combining this with
\eqref{ms:13.16} and using \eqref{eq:intro-zero-data}, \eqref{ms:11.11} and
$P_*=P_0+H$, we obtain
\[
 \begin{aligned}
 \eps^{-2}\int_P u_\eps\cdot F
 &\longrightarrow\int_P f_p\cdot KF+\int_P P_*\diver(KF)
 -\int_\Gamma t_Z\cdot\Mat(n)F\dd\sigma\\
 &=\langle U_*,F\rangle+\int_\Gamma\lambda\cdot F\dd\sigma,
 \end{aligned}
\]
where $\lambda= R_\Gamma Kn -\Mat^{\top} t_Z$.
This gives the first limit in \eqref{eq:intro-zero-flux}.

For $\zeta\in H^{3/2}(\Gamma)$, choose $\psi\in H^2(P)$ such that
$\psi=\zeta$ on $\Gamma$ and $\|\psi\|_{H^2(P)}\le C\|\zeta\|_{H^{3/2}(\Gamma)}$.
Since $\diver u_\eps=0$ in $P$ and $\lambda\cdot n=0$, we have
\[
 \eps^{-2}\int_\Gamma(u_\eps\cdot n)\zeta\dd\sigma
 =\eps^{-2}\int_P u_\eps\cdot\nabla\psi
 \longrightarrow\langle U_*\cdot n,\zeta\rangle
 +\int_\Gamma\lambda\cdot\nabla_\Gamma\zeta\dd\sigma
\]
uniformly for $\|\zeta\|_{H^{3/2}(\Gamma)}\le1$. The second limit in
\eqref{eq:intro-zero-flux} follows.

%%%%%%%%%%%%%%%

\subsection{Interior correctors}

To prove \eqref{eq:intro-zero-correctors}, fix $P'\Subset P''\Subset P$ and let
$P''_\eps=P''\cap P_\eps$. Since $G_*=G-\nabla H$, it suffices by
\eqref{ms:12.4} and \eqref{ms:13.1} to estimate $w_\eps+\eps^2 W^\eps\nabla H$
and its gradient in $P'$. For sufficiently small $\eps$, every cell
intersecting $P''$ is retained. In $P''_\eps$, let
\begin{equation}\label{ms:13.17}
 v_\eps=w_\eps+\eps^2W^{j,\eps}\partial_j H,\quad \text{ and } \quad
 q_\eps=\pi_\eps-H+\eps\pi^{j,\eps}\partial_j H.
\end{equation}
It follows from \eqref{ms:12.5} and \eqref{eq:cell} that
\begin{equation}\label{ms:13.18}
\left\{
 \begin{aligned}
 -\Delta v_\eps+\nabla q_\eps
 &=-2\eps(\partial_{y_k}W^j)^\eps\partial_{kj}H
 -\eps^2W^{j,\eps}\Delta\partial_jH+\eps\pi^{j,\eps}\nabla\partial_jH,\\
 \diver v_\eps&=\eps^2W^{j,\eps}\cdot\nabla\partial_j H
 \end{aligned}
 \qquad\text{in }P''_\eps.
 \right.
\end{equation}
By \eqref{ms:12.6} and \eqref{ms:13.15},
\begin{equation}\label{ms:13.19}
 \|v_\eps\|_{L^2(P''_\eps)}\le C\eps^{3/2} \quad \text{ and } \quad
 \|q_\eps\|_{L^2(P''_\eps)}\le\|\widetilde\pi_\eps-H\|_{L^2(P)}+C\eps
 \longrightarrow0.
\end{equation}
Choose $\theta\in C_c^\infty(P'')$ with $\theta=1$ on $P'$.
Testing the momentum equation with $\theta^2 v_\eps$ and using
\eqref{ms:13.18} and \eqref{ms:13.19}, we obtain by a Caccioppoli-type argument that 
\[
 \|\nabla(\theta v_\eps)\|_{L^2(P''_\eps)}^2
 \le C\big(\eps+\|q_\eps\|_{L^2(P''_\eps)}\big)
 \big(\eps^2+\|\theta v_\eps\|_{L^2(P''_\eps)}\big).
\]
Since $\theta v_\eps$ vanishes on the obstacle boundaries, \eqref{eq:pore}
and Young's inequality give
\begin{equation}\label{ms:13.20}
 \eps^{-4}\|v_\eps\|_{L^2(P'\cap P_\eps)}^2
 +\eps^{-2}\|\nabla v_\eps\|_{L^2(P'\cap P_\eps)}^2
 \le C\big(\eps+\|q_\eps\|_{L^2(P''_\eps)}\big)\longrightarrow0.
\end{equation}
After extension by zero, it follows from \eqref{ms:13.17} and
\eqref{ms:13.20} that
\[
 \eps^{-1}\nabla w_\eps+(\nabla_y W^j)^\eps\partial_jH
 =\eps^{-1}\nabla v_\eps-\eps W^{j,\eps}\otimes\nabla\partial_jH
 \longrightarrow0\quad\text{in }L^2(P')^{d\times d}.
\]
Together with \eqref{ms:13.1}, this proves \eqref{eq:intro-zero-correctors}. The weak
convergence in \eqref{eq:intro-zero-local} follows by periodic averaging.
This completes the proof of Theorem~\ref{thm:intro-porous-zero}.

%%%%%%%%%%%%%%%%%%%%%%

\section{Quantitative estimates for general forcing}\label{ms:s14}

In this section we consider the general case $\gamma \ge 0$ and establish quantitative estimates for convergence rates.
Under the assumptions of Corollary~\ref{cor:intro-general}, we use
\eqref{eq:intro-split} to estimate each contribution separately.
%Note that by \eqref{ms:12.4},  the solution for the free force alone is
%$(u_\eps^f,p_\eps^f)=(Z+w_\eps,q_Z+\pi_\eps)$.

\subsection{Free region}\label{ms:s14.1}

It follows from Theorems \ref{thm:hom}, \ref{thm:pressure}, and  \ref{thm:intro-free-zero}
that
$$
\left\{
\aligned
u_\eps &=\eps^\gamma Z + \eps^{\gamma+1} U_1 + \eps^2 (U_0-Z) + o(\eps^{\gamma+1}) + o(\eps^2) &\quad& \text{ in } L^2(D)^d,\\
p_\eps &= \eps^\gamma q_Z + \eps^{\gamma+1} Q_1 + \eps^2 (Q_0-q_Z) + o(\eps^{\gamma+1}) +o(\eps^2)& \quad& \text{ in }  H^{-1}(D) \text{ and in } L^2_{\rm loc} (D).
\endaligned
\right.
$$
%The  correction in \eqref{gamma-e} changes at $\gamma=1$, where the
%two traces add. Its pressure is $Q_1$ for $\gamma<1$, $Q_0-q_Z+Q_1$
%for $\gamma=1$ and $Q_0-q_Z$ for $\gamma>1$, since $\Sop(h)=U_0-Z$.
%For the full solution the two leading terms balance at $\gamma=2$.
In $L^2(D)^d\times H^{-1}(D)$, with pressure convergence also in
$L^2_{\rm loc}(D)$, we obtain
\[
 \eps^{-\min\{\gamma,2\}}(u_\eps,p_\eps)\longrightarrow
 \begin{cases}
 (Z,q_Z)&\text{if }0\le\gamma<2,\\
 (U_0,Q_0)&\text{if }\gamma=2,\\
 (U_0-Z,Q_0-q_Z)&\text{if }\gamma>2.
 \end{cases}
\]

Let $Z_K$ and $A_\eps$ be given by \eqref{eq:Z} and \eqref{eq:A},
respectively, with $f_f=0$. Since $A_\eps=\eps^2 Z_K$ in $D$,
\eqref{eq:Bbounds}, \eqref{eq:rbounds} and \eqref{eq:pressure-physical} give
\[
 \|u_\eps^p\|_{L^2(\Gamma)}+\sqrt\eps\big(\|u_\eps^p\|_{H^1(D)}
 +\|p_\eps^p\|_{L^2(D)}\big)\le C\eps^2\|G\|_{W^{2,\infty}(P)}.
\]
Combining this estimate with \eqref{eq:intro-zero-rates} for $f_p=0$ and
\eqref{eq:intro-split}, we obtain
\begin{equation}\label{ms:14.4}
\begin{aligned}
 &\|u_\eps-\eps^\gamma Z\|_{H^{1/2}(D)}+\|u_\eps\|_{L^2(\Gamma)}
 +\|p_\eps-\eps^\gamma q_Z\|_{H^{-1}(D)}\\
 &\qquad\le C\big(\eps^2\|G\|_{W^{2,\infty}(P)}
 +\eps^{1+\gamma}\|f_f\|_{L^2(D)}\big),\\
 &\|u_\eps-\eps^\gamma Z\|_{H^1(D)}
 +\|p_\eps-\eps^\gamma q_Z\|_{L^2(D)}\\
 &\qquad\le C\big(\eps^{3/2}\|G\|_{W^{2,\infty}(P)}
 +\eps^{1/2+\gamma}\|f_f\|_{L^2(D)}\big).
\end{aligned}
\end{equation}
For the first inequality we used \eqref{eq:Sbound-1} and \eqref{C}
for the homogeneous Stokes pair
$(u_\eps-\eps^\gamma Z,p_\eps-\eps^\gamma q_Z)$ in $D$.

Dividing \eqref{ms:14.4} by $\eps^\gamma$ shows that
$\eps^{-\gamma}(u_\eps,p_\eps)$ converges strongly to $(Z,q_Z)$ in
$H^{1/2}(D)^d\times H^{-1}(D)$ for $0\le\gamma<2$ at rate
$O(\eps^{2-\gamma}+\eps)$. In $H^1(D)^d\times L^2(D)$ the convergence
is strong for $0\le\gamma\le 3/2$ and  at rate
$O(\eps^{3/2-\gamma}+\sqrt\eps)$ for $0\le \gamma< 3/2$. Indeed, at $\gamma=3/2$,
one may use the second estimate in \eqref{ms:14.4} to establish 
the weak compactness in this last space and then  the first to identify
the weak limit as $(Z,q_Z)$.

\subsection{Porous region}\label{ms:s14.2}

By Lemma~\ref{lem:darcy-dirichlet}, the solution of
\eqref{eq:intro-zero-darcy} with boundary datum $\eps^\gamma P_\Gamma$
is $P_0+\eps^\gamma H$. Only the $K$-harmonic term is rescaled.
For $P'\Subset P$, we have
\begin{equation}\label{ms:14.5}
\begin{aligned}
 &\|\widetilde p_\eps-P_0-\eps^\gamma H\|_{L^2(P)}
 +\|\eps^{-2}u_\eps-W^\eps(G-\eps^\gamma\nabla H)\|_{L^2(P')}\\
 &\qquad+\|\eps^{-1}\nabla u_\eps-(\nabla_y W^j)^\eps
                 (G_j-\eps^\gamma\partial_j H)\|_{L^2(P')}\\
 &\quad\le C\big(\sqrt\eps\|G\|_{W^{2,\infty}(P)}
            +\eps\|\nabla P_0\|_{L^\infty(P)}\big)+o(\eps^\gamma).
\end{aligned}
\end{equation}
Indeed, for $(u_\eps^p,p_\eps^p)$ the estimates follow from
\eqref{eq:porousrate}, \eqref{eq:pressure-filled} and the proof of
\eqref{ms:13.1}. For $f_p=0$, we have $P_*=H$ and $G_*=-\nabla H$.
Thus \eqref{eq:intro-zero-local}, \eqref{eq:intro-zero-correctors} and \eqref{eq:intro-split} give the
$o(\eps^\gamma)$ term in \eqref{ms:14.5}.

Combining \eqref{eq:porous-shear-bound} with
\eqref{eq:pressure-physical}--\eqref{eq:pressure-filled} in
\eqref{eq:intro-split} gives
\begin{equation}\label{ms:14.6}
\begin{aligned}
 \|p_\eps-P_0\|_{L^2(P_\eps)}
 &\le C\big(\sqrt\eps\|G\|_{W^{2,\infty}(P)}+\eps^\gamma\|f_f\|_{L^2(D)}\big),\\
 \|\widetilde p_\eps-P_0\|_{L^2(P)}
 &\le C\big(\sqrt\eps\|G\|_{W^{2,\infty}(P)}+\eps\|\nabla P_0\|_{L^\infty(P)}
 +\eps^\gamma\|f_f\|_{L^2(D)}\big).
\end{aligned}
\end{equation}
For $\gamma>0$ this recovers the pressure limit in
\eqref{eq:intro-general-porous}. If $0<\gamma<1/2$, the error in
\eqref{ms:14.5} is $o(\eps^\gamma)$, so
$\eps^{-\gamma}(\widetilde p_\eps-P_0)\to H$ in $L^2(P)$.

By \eqref{eq:intro-split}, $u_\eps=u_\eps^p+\eps^\gamma w_\eps$ in $P$.
It follows from \eqref{eq:porousrate}, \eqref{ms:12.6} and the proof of
\eqref{ms:13.1} that
\begin{equation}\label{ms:14.7}
\begin{aligned}
 &\|\eps^{-2}u_\eps-W^\eps G\|_{L^2(P)}
 +\|\eps^{-1}\nabla u_\eps-(\nabla_y W^j)^\eps G_j\|_{L^2(P)}\\
 &\qquad\le C\big(\sqrt\eps\|G\|_{W^{2,\infty}(P)}
       +\eps^{\gamma-1/2}\|f_f\|_{L^2(D)}\big).
\end{aligned}
\end{equation}
The constants in \eqref{ms:14.4}--\eqref{ms:14.7} are independent
of $\gamma\ge0$.

\subsection{Global convergence and sharpness}
For $\gamma\ge1/2$, \eqref{ms:14.7} and the weak
convergence in $L^2_{\rm loc}(P)^d$ give $\eps^{-2}u_\eps\weak KG$ in
$L^2(P)^d$.

If $\tau=0$, Remark~\ref{ms:t12.3} allows us to take $P'=P$ in
\eqref{ms:14.5}. Since $P_\Gamma=q_Z|_\Gamma$, Stokes regularity in
\eqref{ms:11.1} and Lemma~\ref{lem:darcy-dirichlet} give
$\|\nabla H\|_{L^2(P)}\le C\|q_Z\|_{H^1(D)}\le C\|f_f\|_{L^2(D)}$.
Applying the first line of \eqref{ms:12.3} to $w_\eps$ with force
$-\nabla H$, as in Remark~\ref{ms:t12.3}, we may replace
$\eps^{\gamma-1/2}$ in \eqref{ms:14.7} by $\eps^\gamma$.
In particular, the weak convergence in $L^2(P)^d$ also holds for
$0<\gamma<1/2$.

Suppose now that $\tau\not\equiv0$. Applying Remark~\ref{ms:t12.3} with
$f_p=0$ and using \eqref{eq:pore} and \eqref{ms:12.6}, we obtain
\[
 0<c\le\eps^{-3/2}\|w_\eps\|_{L^2(P)}
 \le C_1\eps^{-1/2}\|\nabla w_\eps\|_{L^2(P)}\le C_2
\]
for small $\eps$. The porous force alone contributes $O(\sqrt\eps)$
to each error in \eqref{ms:14.7}. For $0\le\gamma<1$ this is
$o(\eps^{\gamma-1/2})$, so both errors are of order $\eps^{\gamma-1/2}$
by the triangle inequality. At $\gamma=1/2$ both stay bounded away
from zero. For $0\le\gamma<1/2$, boundedness of $W^\eps G$ yields
$\|\eps^{-2}u_\eps\|_{L^2(P)}\to\infty$.

% \appendixpage

%%%%%%%%%%%%%%%%%%%%%%
% \appendixpage

\bigskip

\noindent\textbf{AI Statement.} During the preparation of this work, the authors used 
OpenAI's ChatGPT to assist with literature searches, exploration of possible proof
strategies, examination of mathematical arguments, language editing, and generating figures.
The authors take full responsibility for the manuscript.

\begingroup
\fontsize{9.5}{11.2}\selectfont

\endgroup

\noindent\begin{minipage}{\linewidth}
\small
Institute for Theoretical Sciences, Westlake University\\
No. 600 Dunyu Road, Xihu District, Hangzhou, Zhejiang 310030, P.R. China\\[2pt]
Qingqing Mi \quad \texttt{miqingqing@westlake.edu.cn}\\
Zhongwei Shen \quad \texttt{shenzhongwei@westlake.edu.cn}
\end{minipage}

\end{document}